\documentclass[11pt,a4paper,reqno]{amsart}
\usepackage[english]{babel}
\usepackage[T1]{fontenc}
\usepackage{verbatim}
\usepackage[shortlabels]{enumitem}
\usepackage{palatino}
\usepackage{amsmath}
\usepackage{mathabx}
\usepackage{amssymb}
\usepackage{mathrsfs}
\usepackage{amsthm}
\usepackage{amsfonts}
\usepackage{graphicx}
\usepackage{esint}
\usepackage{color}
\usepackage{mathtools}
\usepackage{booktabs,array}
\usepackage{overpic}
\usepackage{tikz}

\DeclareMathOperator{\diag}{diag}
\usepackage[colorlinks = true, citecolor = black]{hyperref}
\author{Guangzeng Yi}
\title[Mixed norms of line projections]{A full characterization of finite mixed-norm ranges of orthogonal line projections in $\R^d$}
\address{Department of Mathematics and Statistics\\ University of Jyv\"askyl\"a,
	P.O. Box 35 (MaD)\\
	FI-40014 University of Jyv\"askyl\"a\\
	Finland}
\email{gzyimath@gmail.com}
\date{\today}
\thanks{G.Y. is supported by the Research Council of Finland via Tuomas Orponen's project Approximate incidence geometry, grant no. 355453.}

\newcommand{\R}{\mathbb{R}}

\newcommand{\N}{\mathbb{N}}

\newcommand{\Z}{\mathbb{Z}}

\newcommand{\supp}{\operatorname{spt}}

\newcommand{\diam}{\operatorname{diam}}

\newcommand{\dist}{\operatorname{dist}}

\newcommand{\Sph}{\mathbb S}
\newcommand{\Gr}{\mathrm{Gr}}
\newcommand{\CF}{C_F}
\newcommand{\dd}{\,\mathrm d}
\newcommand{\eps}{\varepsilon}
\DeclareMathOperator{\spanop}{span}

\newcommand{\ind}{\mathbf 1}

\allowdisplaybreaks[2]

\def\Barint_#1{\mathchoice
	{\mathop{\vrule width 6pt height 3 pt depth -2.5pt
			\kern -8pt \intop}\nolimits_{#1}}%
	{\mathop{\vrule width 5pt height 3 pt depth -2.6pt
			\kern -6pt \intop}\nolimits_{#1}}%
	{\mathop{\vrule width 5pt height 3 pt depth -2.6pt
			\kern -6pt \intop}\nolimits_{#1}}%
	{\mathop{\vrule width 5pt height 3 pt depth -2.6pt
			\kern -6pt \intop}\nolimits_{#1}}}

\numberwithin{equation}{section}

\theoremstyle{plain}
\newtheorem{thm}[equation]{Theorem}
\newtheorem{theorem}[equation]{Theorem}
\newtheorem{conjecture}[equation]{Conjecture}
\newtheorem{lemma}[equation]{Lemma}

\newtheorem{ex}[equation]{Example}

\newtheorem{proposition}[equation]{Proposition}

\newtheorem{problem}{Problem}

\theoremstyle{definition}

\newtheorem{definition}[equation]{Definition}

\newtheorem{notation}[equation]{Notation}

\theoremstyle{remark}
\newtheorem{remark}[equation]{Remark}

\newcommand{\nref}[1]{(\hyperref[#1]{#1})}

\DeclareMathSymbol{\intop} {\mathop}{mathx}{"B3}

\begin{document}
	
\begin{abstract}
We study mixed spatial--directional norms of orthogonal line
projections of positive $s$-Frostman measures supported in a fixed
ball of $\R^d$, where $d\ge3$ and $1<s<d$.
We establish sharp diagonal projection estimates and give a
complete characterization of the exponent pairs $(p,q)$ for
which uniform mixed-norm bounds hold in terms of the Frostman
constant. The main ingredients are angular decompositions on
$\Gr(d,1)$, summable decay estimates for the projections of
dyadic frequency pieces, and a rich-hyperplane incidence estimate.
Explicit counterexamples show that the resulting ranges are sharp.
\end{abstract}
	
\maketitle
	
\tableofcontents

\section{Introduction}\label{sec:introduction}
	
We start with some notations. Let $\Gr(d,\ell)$ be the Grassmannian of $\ell$-dimensional linear
subspaces of $\R^d$ where $d\geq2$, $\ell\geq1$, equipped with invariant probability measure $\gamma_{d,\ell}$. We use $\mathbb M(\R^d)$ to denote the space of positive Radon measures on $\R^d$ with compact support, and $\mathbb M_s(\R^d)$ is the set of $\mu\in\mathbb M(\R^d)$ which satisfy an $s$-dimensional Frostman condition:
there is $C_F>0$ such that $\mu(B(x,r))\le C_Fr^s$ for all $x\in\mathbb R^d$ and $r>0$.

For $\mu\in\mathbb{M}(\R^d)$ and $V\in\Gr(d,\ell)$, write $\mu_V:=(P_V)_\#\mu$ for its orthogonal projection onto $V$. Let $\ell\in[1,d-1]$ be an integer and $s\in (\ell,d)$. We consider the
mixed-norm problem posed in \cite{DOV}--namely, to identify all $(p,q)\in [1,\infty]^2$ such that
\begin{equation}\label{eeq-101}\mathcal{M}_{p,q}^{d,\ell}(\mu):=\left(\int_{\Gr(d,\ell)}\|\mu_V\|_{L^p(V)}^q\dd \gamma_{d,\ell}(V)\right)^{1/q}<\infty\end{equation}
for all $\mu\in\mathbb{M}_s(\R^d)$. Here if $p=\infty$ or $q=\infty$, we use $L^\infty$-norm to define $\mathcal{M}_{p,q}^{d,\ell}(\mu)$. When $p=q$, we call $\mathcal{M}_{p,p}^{d,\ell}(\mu)$ the diagonal projection norm and write $\mathcal{P}_{p,\ell}^{d}(\mu):=(\mathcal{M}_{p,p}^{d,\ell}(\mu))^p$. Also, $(p,q)$ is \emph{admissable} if \eqref{eeq-101} holds for all $\mu\in\mathbb{M}_s(\R^d)$.
	
In this paper, we focus on line projections ($\ell=1$) of $s$-Frostman measures with $1<s<d$. Identifying line projections with the maps $\pi_e(x)=x\cdot e$, where $e\in S^{d-1}$, we observe that if $s=d$, then $\|\pi_e\mu\|_{L^\infty(\mathbb R)}\lesssim_d C_F$ uniformly in $e$. Consequently, all pairs $(p,q)\in[1,\infty]^2$ are admissible. When $s=1$, it is known that there exist $1$-Frostman measures whose line projections are singular for almost every direction. Hence we only consider $s\in (1,d)$.

Our main results are as follows.

\subsection{Main results}

\begin{theorem}[Characterization of finite mixed projection norms]\label{thm-main2}
Let $d\ge3$, $1<s< d$, and write $x=1/p$ and $y=1/q$ with $1/\infty=0$. Then the uniform estimate \begin{equation}\label{eq-332}\mathcal M^{d,1}_{p,q}(\mu)\lesssim_{d,s,p,q}\CF\end{equation}
holds for all $\mu\in\mathbb{M}_s(\R^d)$ with Frostman constant $C_F>0$ and support in $B(0,1)$ if and only if either $(p,q)=(1,\infty)$ or one of the following conditions holds.
		
\begin{itemize}
\item {\bf Condition (i).} If $1<s<2$ and $c=2-s$, then\[x>\frac c2,\quad cx+y>c,\quad x+cy>c,\quad x+2y>1.\]
			
\item {\bf Condition (ii).} If $s=2$, then\[p<\infty,\quad x+2y>1.\]
			
\item {\bf Condition (iii).} If $2<s<d-1$ is noninteger and
\[k=\lfloor s\rfloor,\quad\alpha=s-k,\quad\beta=1-\alpha,\]
then
\[\beta x+ky>\beta,\quad x+(k-\alpha)y>\beta,\quad x+(k+1)y>1.\]
If $s=j$ is an integer with $3\le j\le d-1$, then $x+jy>1$.
			\medskip	
\item {\bf Condition (iv).} If $d-1<s<d$ and $b=d-s$, then
\[bx+(d-1)y>b,\quad x+(d-2+b)y>b.\]	
\end{itemize}
\end{theorem}

For sufficiency part, we will use these conditions to prove the estimate \eqref{eq-332}; while for the necessity part we will construct $s$-Frostman measures such that $M^{d,1}_{p,q}(\mu)=\infty$ when $(p,q)\neq (1,\infty)$ and none of {\bf Condition (i)-(iv)} holds. Before Theorem \ref{thm-main2}, there were only some partial results for the mixed-norm problem. Namely, in \cite[Theorem~1.2]{DOV}, D\k{a}browski--Orponen--Villa  established the diagonal range
\begin{equation}\label{eq-340}\mathcal P^d_{u,\ell}(\mu)<\infty,\quad\text{whenever~~} 1\le u<\frac{2d-\ell-s}{d-s},\quad \ell<s<d.\end{equation}
In particular, their result is only sharp for $0<\ell<d$ and $s\in (d-1,d)$. We note that \eqref{eq-340} will be used in our proof of the sufficiency of {\bf Condition (iv)}. Moreover, Liu \cite[Proposition 10.1]{Liu}
proved that
\begin{equation}\label{eq-341}\mathcal{M}_{p,q}^{d,\ell}(\mu)<\infty, \quad\text{whenever~~} 2\leq q\leq p\leq\infty, ~~\frac{\ell}{p}+\frac{2d-2\ell-s}{q}>d-s.\end{equation}
It is clear that this inequality is exactly the last one appearing in {\bf Condition (iv)}, and \eqref{eq-341} will also be used in the sufficiency proof of {\bf Condition (i)}. Hence a considerable gap remains between the known results and Theorem \ref{thm-main2}, and new tools and ideas are needed to obtain the sharp result; we continue discussing the proofs in Subsection \ref{sub1.2}.

When $p=q$, Theorem \ref{thm-main2} gives all the sharp finite ranges for the diagonal norm of line projections. However, we can actually get the following much stronger result for all $\ell\in [1,s)$. Note that the case $\ell=d-1$ is given by \eqref{eq-340}.

\begin{thm}\label{thm-tool1}
Let $d\geq3$, $s\in (1,d-1]$ and let $\ell\in [1,s)$ be an integer. Write $s=k+\alpha$ with $k\geq1$ the integer part of $s$ and $\alpha\in [0,1)$. Write 
\[M_\ell:=\min\left\{k-\ell+3,\,1+\frac{k-\ell+1}{1-\alpha}\right\}.\]
Then, for any $\mu\in\mathbb{M}_s(\R^d)$ with constant $C_F>0$ and support in $B(0,1)$,  we have
\begin{equation}\label{eq-344}
	\mathcal{P}_{u,\ell}^d(\mu)\lesssim_{d,s,\ell,u} \|\mu\|C_F^{u-1} \iff 1\leq u< M_\ell.
\end{equation}
\end{thm}

When $s$ is an integer, the range of $u$ becomes $[1,s-\ell+2)$. In fact, we only need to prove when $\alpha\in (0,1)$ because the integer case follows by lowering $s$ a bit so that the non-integer case can be applied, see Section \ref{sec:positive-tools} for the details. We also note that when $\ell<s<d-1$ our upper bound $M_\ell$ in \eqref{eq-344} is strictly larger than that in \eqref{eq-340}.

Mixed-norm regularity of orthogonal projections has connections with many other problems. For example, in \cite{DOV}, the authors gave applications to incidence estimates and the Furstenberg set problem in general dimensions. In \cite{Liu}, Liu considered a different mixed-norm problem, obtaining an improvement on Orponen's result \cite{Orponen2019} for radial projections and giving applications to the higher-dimensional visibility problem. Moreover, Li--Liu \cite{LiLiu24} further studied $L^p$ estimates for orthogonal projections and gave applications such as to discretized sum-product problems. One more possible application is to study the exceptional set (with the convention $\pi_e(x):=x\cdot e$)
\[E_p(\mu)=\{e\in\mathbb{S}^{d-1}:\pi_e\mu\notin L^p\}.\]
To keep the paper at a reasonable length, we will not include any application results in this paper, and instead will investigate applications in future work.

Our third main result is the following rich-hyperplane estimate. Together with Theorem \ref{thm-tool1}, it is one of the two main tools in our sufficiency proof of Theorem \ref{thm-main2}. Before the statement, we refer the reader to Definition \ref{def:affinemetric}.
	
\begin{theorem}[Rich hyperplane estimate]\label{thm-tool2}
	Let $\delta\in (0,1/2)$. Let $k\ge1$ and $d\ge k+1$ be integers, and assume that
	\begin{equation}\label{eq-346}t=k-1+\alpha,\quad 0<\alpha<1/k,\quad r=1+1/\alpha.\end{equation}
	Let $\eta\in \mathbb{M}_t(\R^d)$ with
	Frostman constant $C_F>0$ and support in $B(0,1)$.
	For $b>0$, let
	\[\mathbb H_b\subset\{H\in\mathcal A(d,d-1):\eta(T_\delta(H))\ge b\}\]
	be a $\delta$-separated family of affine hyperplanes. Then for any $\epsilon\in (0,1)$,
	\begin{equation}\label{eq-345}
		\#\mathbb H_b\lesssim_{d,k,\alpha,\epsilon} C_F^{r-1} \|\eta\| \frac{\delta^{k+1-d-\epsilon}}{b^r}. 
	\end{equation}
\end{theorem}
	
The following example shows that neither the power of $b$ or $\delta$ can be improved up to an $O(\delta^{-\epsilon})$ factor. We refer the reader to Definition \ref{def:frostman}.
\begin{ex}
	Let $\nu_\alpha$ be an $\alpha$-Ahlfors regular probability measure supported on an $\alpha$-Ahlfors regular set $K\subset [0,1]$. For $k\geq1$ and $d\geq k+1$, we define
	\[\eta=\mathcal{L}^{k-1}|_{[0,1]^{k-1}}\otimes \nu_\alpha\otimes\delta_0^{\otimes d-k}, \quad t=k-1+\alpha,\]
	where $\delta_0$ denotes the Dirac measure at the origin. Clearly, $\eta$ is $t$-Ahlfors regular. Let $b\sim a^\alpha$ with $\delta\lesssim a<1$. We claim that there exists a $\delta$-separated $b$-rich hyperplane family $\mathbb H^\ast$ such that
	\begin{equation}\label{eq-194}
		\# \mathbb{H}_\ast\gtrsim \delta^{k+1-d}b^{-r}.
	\end{equation}
	Write $x=(u,z,w)\in\R^{k-1}\times\R\times\R^{d-k}$. We choose $D\subset\mathbb{S}^{d-1}$ such that each $e\in D$ satisfies
	\[e=(0,\cdots,0,v,\sqrt{1-|v|^2}\omega), \quad v\in[2\delta/a,4\delta/a],~~\omega\in\mathbb{S}^{d-k-1}.\]
	Since $\supp(\eta)=[0,1]^{k-1}\times K\times \{0\}^{d-k}$, we have $x\cdot e=vz$ for each $e\in D$ and $x=(u,z,w)\in\supp(\eta)$. Now define
	\[H(e,vz_0)=\{x:x\cdot e=vz_0\}, \quad (e,v,z_0)\in D \times [2\delta/a,4\delta/a]\times K.\]
	It is easy to see such hyperplane satisfies
	\[\eta(T_\delta(H))=\nu_\alpha(\{z\in K:|z-z_0|\leq \delta/v\})\sim a^{\alpha}.\]
	Let $V_\delta\subset [2\delta/a,4\delta/a]$ and $\Omega_\delta\subset \mathcal{S}^{d-k-1}$ be maximal $\delta$-separated subsets. Let $Z_a\subset K$ be a maximal $a$-separated subset.
	Define $\mathbb H^\ast=\{H(e,vz_0):(e,v,z_0)\in \Omega_\delta\times V_\delta\times Z_a\}$, then $\mathbb{H}^\ast$ is a $\delta$-separated $b$-rich family. But we have
	\[\#\mathbb{H}^\ast\gtrsim \frac{\delta/a}{\delta}a^{-\alpha}\delta^{k+1-d}\sim b^{-r} \delta^{k+1-d},\]
	which means neither the power of $b$ or $\delta$ can be improved.
\end{ex}

Incidences between points and hyperplanes have been studied by many authors. For example, Elekes and Toth \cite{ET05} established bounds for exact point--hyperplane incidences under suitable non-degeneracy assumptions. Milojevi{\'c}, Sudakov and Tomon \cite{MST24} developed an extremal graph-theoretic approach to point--hyperplane incidences also under the non-degeneracy conditions, obtaining sharp bounds in several parameter ranges. More closely related to our setting, Dabrowski, Orponen and Villa \cite{DOV} proved a discretized incidence estimate between Frostman point sets and families of affine planes in arbitrary dimensions. Pham, Shen and Tri \cite{PST23} subsequently obtained further point--hyperplane incidence bounds under non-concentration conditions on both families. Recently, Csörnyei and Stull \cite{CSs2026} extended the Ren--Wang Furstenberg set estimate \cite{RenWan23} to a hyperplane case in higher dimensions.

Our rich-hyperplane estimate can also imply (approximate) point-hyperplane incidence estimates which we put in Appendix \ref{appendix1}. The most important application of Theorem \ref{thm-tool2} in this paper is a fractional projection estimate which plays a cucial role for the intermediate case of Theorem \ref{thm-main2} when $s\in (2,d-1)$, see Proposition \ref{ambinc-child}. Our motivation for the rich-hyperplane estimate is the so-called nondegeracy condition in \cite{ET05,MST24}. While they avoid the degeneracy case when $k$ points are contained in $k$ hyperplanes, our starting point is to estimate the number of $\delta$-slabs (Definition \ref{def:affinemetric}) which contains the given $k$-points. The method is totally analytic, see Section \ref{sec:full-incidence} for all the details.

\subsection{Proof outline of Theorem \ref{thm-main2} and structure of the paper}\label{sub1.2}
We sketch most of the proof strategies of Theorem \ref{thm-main2} here. The endpoint $(p,q)=(1,\infty)$ follows immediately from $\|\pi_e\mu\|_1=\|\mu\|$ for almost every $e\in\mathbb S^{d-1}$. We therefore focus on the remaining cases. In the seqeul, we write $x=1/p$ and $y=1/q$ with the convention $1/\infty=0$.

{\bf I: The upper case when $s\in (d-1,d)$.} This case is relatively straightforward. Indeed,
the estimate \eqref{eq-340} in \cite{DOV}, together with Liu's estimates \eqref{eq-341} in
\cite{Liu} and interpolation, yield the desired finiteness region, see Section \ref{sec:upper-case}.

{\bf II: The lower case when $1<s<2$.} We only discuss the case $d=3$ which originally motivated our approach, since the higher-dimensions do not show any essential difference. By the same example as in \cite[Remark 1.4]{DOV}, we define the product measure
\[\mu=\mathcal L^1|_{[0,1]}\times\nu_{s-1}\times\delta_0,\]
where $\nu_{s-1}$ is an $(s-1)$-Ahlfors regular measure supported on an $(s-1)$-Ahlfors regular Cantor set $K\subset [0,1]$. Straightforward computation with \cite[Remark 1.4]{DOV} shows that 
\begin{equation}\label{eq-351}\mathcal{P}_{u,1}^3(\mu)<\infty \quad \iff \quad 1\leq u<\min \Big\{3, \frac{3-s}{2-s}\Big\}.\end{equation}
This upper bound is obviously larger than $(5-s)/(3-s)$ provided by estimate \eqref{eq-340}. Note that \eqref{eq-351} is exactly the three-dimensional case of Theorem \ref{thm-tool1} which is the first main tool in this paper.

For convenience, we assume that $\mu$ is smooth. The range $u\in [1,2]$ is trivial by interpolating $\mathcal{P}^3_{1,1}(\mu)=\|\mu\|$ with $\mathcal{P}^3_{2,1}(\mu)\lesssim \|\mu\|C_F$. It remains to consider $u>2$. A key observation is that we can rewrite
\[\mathcal P_{3,1}^3(\mu)=c\int_{(\R^3)^3}
\frac{\dd\mu(z_0)\dd\mu(z_1)\dd\mu(z_2)}{|(z_1-z_0)\wedge(z_2-z_0)|}=c\int_{(\R^3)^3}
\frac{\dd\mu(z_0)\dd\mu(z_1)\dd\mu(z_2)}{|z_1-z_0||z_2-z_0|\sin \theta_{z_1,z_2}}.\]
The first identity uses the affine Blaschke--Petkantschin formula which can be found in \cite[Corollary 3.2]{Rubin} (or our Lemma \ref{lem:BP} (ii)), while the second identity uses 
\[|(z_1-z_0)\wedge(z_2-z_0)|=|z_1-z_0||z_2-z_0|\sin \theta_{z_1,z_2}\]
where $\theta_{z_1,z_2}\in [0,\pi/2]$ is the angle between lines $[z_1-z_0]$ and $[z_2-z_0]$. Here we use the notation $[x]=\spanop(x)$. For each $z\in\R^3$, define a weighted
measure on $\Gr(3,1)$ by
\[\lambda_z(A)=\int_{w\neq z}\mathbf 1_{\{[w-z]\in A\}}
|w-z|^{-1}\dd \mu(w), \quad A\subset \Gr(3,1).\]
A dyadic decomposition according to the angle $\theta_{z_1,z_2}$ then yields
\begin{equation}\label{eq-358}
\mathcal P^3_{3,1}(\mu)
\lesssim
\sum_{\theta\text{ dyadic}}
\theta^{-1}
\int_{\R^3}\int_{\Gr(3,1)}
\lambda_z(B(\ell,\theta))
\dd\lambda_z(\ell)\dd\mu(z),
\end{equation}
where $B(\ell,\theta)$ denotes a ball of radius $\theta$ in $(\Gr(3,1),d_{\mathrm{ang}})$ (Definition \ref{def:angular-cells}). Therefore, we will mainly seek ways to get good angular-cap estimates in \eqref{eq-358}. Then, we will pass the estimate of $\mathcal P^3_{3,1}(\mu)$ to the annular piece $\Delta_\delta\mu$ (Definition \ref{def:annular}) and interpolate with $\mathcal P^3_{2,1}(\Delta_\delta\mu)$. Finally, summing the estimates of all annular pieces gives \eqref{eq-344}, see Section \ref{sec:positive-tools}.  

Now we sketch the sufficiency proof of {\bf Condition (i)} in Theorem \ref{thm-main2} for three-dimensional case. Since the range $p\le q$ and $1\leq q\le2$ are relatively easier, we only dicuss the nontrvial range $p\ge q>2$ here. Our strategy is to project $\mu$ to two-planes $H\in\Gr(3,2)$ and call it $\mu_H$, but $\mu_H$ generally need not have an $s$-Frostman constant independent of $H$. To save this, we spend many pages to derive a potential estimate for each $\mu_H$ (see Lemma \ref{lem:planar-projected-potentials}), which follows from combining an angular-cell estimate (Lemma \ref{lem:angular-cell-moments}) and Theorem \ref{thm-tool1}. Next, we further decompose $\mu_H$ into pieces according to their potentials and apply Liu's estimate \eqref{eq-341} at $d=2$ to these pieces. Finally, summing all the estimates gives the desired uniform estimate for $\mathcal{M}_{p,q}^{3,1}(\mu)$. Although projecting $\mu$ to two-planes is natural in three-dimensional case, it is actually essential also in $\R^d$. Indeed, if we project $\mu\in\mathbb{M}_s(\R^d)$ onto $m$-planes with $m\geq3$, then at last we need to apply \eqref{eq-341} with $(\ell,d)=(1,m)$. This gives the range $x+(2m-2-s)y>m-s$ while when $m=2$ we get the much weaker inequality $x+(2-s)y>2-s$. We leave all the details in Section \ref{sec:lifting}.

{\bf III: Intermediate case when $2<s<d-1$.} Let $\alpha=s-2$. We only discuss in $\R^4$ as the higher-dimensional case does not show essential diffrence, so $s\in (2,3)$. We also begin with geometric examples. Let $\nu_\alpha$ be $\alpha$-Ahlfors regular with support in an $\alpha$-Ahlfors regular Cantor set $K\subset[0,1]$. The following measures will be discussed in Section \ref{sec:sharpness}.
\begin{itemize}
\item Let $\mu=\mathcal{L}^3|_{[0,1]^3}\times\delta_0$. By lemma \ref{lem:supporting}, $\mathcal{M}_{p,q}^{4,1}(\mu)=\infty$ if $x+3y\leq1$ and $(p,q)\neq (1,\infty)$.

\item Let $\mu=\mathcal{L}^2|_{[0,1]^2}\times\nu_\alpha\times\delta_0$. By Example \ref{ex-product}, $\mathcal{M}_{p,q}^{4,1}(\mu)=\infty$ if 
\[(1-\alpha)x+2y\leq 1-\alpha, \quad (p,q)\neq (1,\infty).\]

\item Let $\mu=\mathbf{C}_\#(\mathcal{L}^1|_{[1,2]} \otimes \nu_\alpha \otimes \mathcal{L}^2|_{[0,1]^2})$, where $\mathbf{C}(r,\phi,z)=(r\cos\phi,r\sin\phi,z)$. By Example \ref{ex-cylinder}, $\mathcal{M}_{p,q}^{4,1}(\mu)=\infty$ if 
\begin{equation*}x+(2-\alpha)y\leq 1-\alpha, \quad 1\leq q<\infty.\end{equation*}
\end{itemize}
The three examples naturally predict the region in {\bf Condition (iii)} of Theorem \ref{thm-main2}: 
\begin{equation}\label{eq-360}(1-\alpha) x+2y>(1-\alpha),\quad x+(2-\alpha)y>(1-\alpha),\quad x+3y>1.\end{equation}
The sharp diagonal estimates in Theorem~\ref{thm-tool1} are insufficient, on their own, to establish the sufficiency of \eqref{eq-360}. We focus on the non-trivial range $\alpha\in(1/3,1/2)$, where an additional "fractional" estimate is required. In this range, the admissible region in \eqref{eq-360} is determined by the last two inequalities,
whose boundary lines intersect at
\[(x^\ast,y^\ast)=\left(\frac{1-2\alpha}{1+\alpha},\frac{\alpha}{1+\alpha}\right)=(1/p^\ast,1/q^\ast).\]
Consequently,
\[p^\ast=\frac{1+\alpha}{1-2\alpha}>4>r:=q^\ast=1+\frac1\alpha>3.\]
The fractional exponent $r$ plays a central role in our proof. To explain why this exponent is critical, we use Littlewood--Paley decomposition (Definition~\ref{def:annular}). By
Lemma~\ref{lem:annular-reduction}, it suffices to establish a positive power decay for
$\mathcal M_{p,q}^{4,1}(\Delta_\delta\mu)$
at the nontrivial admissible pairs.
Write
$g_\delta(e,t):=\pi_e(\Delta_\delta\mu)(t)$.
By the one-dimensional Bernstein inequality, for
$1\le q\le p\le\infty$ with $q<\infty$,
\begin{equation}\label{eq-370}
\mathcal M_{p,q}^{4,1}(\Delta_\delta\mu)^q=\int_{\mathbb S^3}
\|g_\delta(e,\cdot)\|_p^q\dd e\lesssim
\delta^{-1+q/p}\mathcal P_{q,1}^4(\Delta_\delta\mu).
\end{equation}
We only discuss the case when $2<q<4$ and $p\ge q$, while other cases will be handled separately and comparatively easier. Here the restriction
$q<4$ follows from $x+3y>1$ and $x\le y$. Precisely, we seek a diagonal decay estimate of the form
\[\mathcal P_{q,1}^4(\Delta_\delta\mu)\lessapprox \delta^{\Gamma(q)}\]
such that $\Gamma(q)-1+q/p>0$ throughout the admissible region. Since the two
active inequalities in \eqref{eq-360} are equivalent to the condition
\[q/p>\max\left\{(1-\alpha)q-(2-\alpha),\,q-3\right\},\]
the natural decay profile is $\Gamma(q)=\min\left\{3-\alpha-(1-\alpha)q,\,4-q\right\}$. 
The two affine functions defining $\Gamma$
intersect precisely at $q=r=1+1/\alpha$ and $\Gamma(r)=4-r$. The estimates at $q=2$ and $q=4$ are already available:
\[\mathcal P_{2,1}^4(\Delta_\delta\mu)
\lesssim \delta^{1+\alpha},
\quad
\mathcal P_{4,1}^4(\Delta_\delta\mu)
\lesssim_\epsilon\delta^{-\epsilon},\]
where the mass and Frostman constants are suppressed.
The first follows from \eqref{eqq-702} 
while the second follows from Theorem~\ref{thm-tool1}
for exponents below $4$, together with the elementary
annular $L^\infty$ bound $\|\pi_e(\Delta_\delta\mu)\|_\infty\lesssim C_F\delta^{-1}$.

Thus, the only missing estimate is the fractional corner bound
\begin{equation}\label{eq-371}\mathcal P_{r,1}^4(\Delta_\delta\mu)\lessapprox \delta^{4-r}, \quad r=1+1/\alpha.\end{equation}
Once this estimate is established, interpolation between the exponents $2$ and $r$,
and between $r$ and $4$, recovers the desired
decay profile $\Gamma(q)$ for $2\le q\le4$.
In particular, \eqref{eq-370} then yields positive
power decay for every strictly admissible pair
with $2\le q\le p$. The fractional corner estimate \eqref{eq-371} is therefore the main technical challenge of the case $s\in (2,d-1)$. Our approach begins with a rich-hyperplane estimate (Theorem~\ref{thm-tool2}), which we establish in Section~\ref{sec:full-incidence}. This provides the key ingredient for proving the fractional estimate in Section~\ref{sec:intermediate}. Once this estimate is available, the sufficiency of \eqref{eq-360} follows by combining it with the existing diagonal bounds and interpolation.

The outline above explains what happens in Sections \ref{sec:positive-tools}-\ref{sec:upper-case}. Additionally, Section \ref{sec2} contains preliminaries, Section \ref{sec:sharpness} contains the necessity proof of Theorem \ref{thm-main2}, and Appendix \ref{appendix1} includes two approximate point-hyperplane incidence estimates.

\subsection{Open problem and connections with Kakeya maximal conjecture}\label{sec:open-problems}

This paper provides a complete characterization of the finite mixed-norm
exponents for orthogonal line projections, corresponding to
$\ell=1$. A natural question is whether a classification
can be obtained for projections onto higher-dimensional
subspaces.

\begin{problem}[Finite mixed-norm classification of projections in $\R^d$]\label{pro1}
Let $d\ge3$ and $2\le\ell<d$ be integers, and let $\ell<s<d$. Determine all pairs $(p,q)\in[1,\infty]^2$ for which $\mathcal M_{p,q}^{d,\ell}(\mu)<\infty$ holds for all $\mu\in \mathbb{M}_s(\R^d)$.
\end{problem}

Although some of our diagonal projection estimates in Theorem \ref{thm-tool1} extend to $\ell\ge2$, a complete characterization of the admissible mixed-norm range for higher-dimensional
projections remains far from being solved. Here we mainly talk about the case $\ell=d-1$ since it turns out to be connected with Kakeya maximal conjecture which we recall below.

\begin{definition}[X-ray transform and Kakeya maximal operator]\label{def:xray-kakeya}
Let $d\geq2$. For a nonnegative $f\in L^1(\R^d)$, the \emph{x-ray transform} is given by
	\[Xf(e,y)=\int_{\mathbb R}f(y+te)\dd t=\pi_{e^\perp}f(y).\]
	The integral is well-defined and finite for almost every $y\in e^\perp$, for each fixed $e\in S^{d-1}$. For $0<\delta<1$ and $\omega\in S^{d-1}$, define the unit tube
	\[
	T_\delta(a,\omega)
	:=\{x\in\mathbb R^d:
	\operatorname{dist}(x,a+[0,1]\omega)<\delta\},
	\]
	and the \emph{Kakeya maximal operator}
	\[
	K_\delta f(\omega)
	:=\sup_{a\in\mathbb R^d}
	\frac{1}{|T_\delta(a,\omega)|}
	\int_{T_\delta(a,\omega)} |f(x)|\dd x.
	\]
\end{definition}

\begin{conjecture}[Kakeya maximal conjecture in $\R^d$]\label{conj1}
Let $\delta\in(0,1)$. For every $\epsilon>0$, there exists a constant
$C_{d,\epsilon}<\infty$ such that
\[
\|K_\delta f\|_{L^d(S^{d-1})}
\le C_{d,\epsilon}\delta^{-\epsilon}
\|f\|_{L^d(\mathbb R^d)},\quad f\in L^d(\mathbb R^d).
\]
\end{conjecture}

{\bf I: Direct consequence of Conjecture \ref{conj1}. } Under the assumptions of Problem \ref{pro1}, let
$\mu_\delta=\mu*\phi_\delta$, where $0\leq\phi\in C_c^\infty(\R^d)$ is a 
radial mollifier supported in $B(0,1)$.
We identify $P_V\mu_\delta$ with its density, and a key observition is that
\[
P_V\mu_\delta(x)=X\mu_\delta(e,x),
\qquad V\in\mathrm{Gr}(d,d-1),~~ x\in V, ~~V^\perp=[e].
\]
For $\omega\in S^{d-1}$, the support and size of the
projected mollifier give
\begin{equation}\label{eq-766}
\|P_{\omega^\perp}\mu_\delta\|_{L^\infty(\omega^\perp)}
\lesssim
\delta^{1-d}\sup_{x}\mu(\{y:|P_{\omega^\perp}(y-x)|\leq \delta\})
\lesssim K_{2\delta}\mu_\delta(\omega).
\end{equation}
Moreover, we have
\[
\|\mu_\delta\|_{L^d}^d
\le
\|\mu_\delta\|_{L^\infty}^{d-1}
\|\mu_\delta\|_{L^1}
\lesssim
\|\mu\|C_F^{d-1}\delta^{-(d-s)(d-1)}.
\]
Consequently, Conjecture \ref{conj1} gives
\begin{equation}\label{eq-4499}
\mathcal M_{\infty,d}^{d,d-1}(\mu_\delta)\lesssim\|K_{2\delta}\mu_\delta\|_{L^d(S^{d-1})}
\lesssim_\epsilon\delta^{-\epsilon}\|\mu_\delta\|_{L^d(\mathbb R^d)}
\lesssim_\epsilon\delta^{-(d-s)(1-1/d)-\epsilon}\|\mu\|^{1/d}C_F^{1-1/d}.\end{equation}
Recall Definition \ref{def:annular}. By choosing the multiplier $\Delta_\delta$ appropriately, \eqref{eq-4499} passes to $\Delta_\delta\mu$
\[\mathcal M_{\infty,d}^{d,d-1}(\Delta_\delta\mu)\lesssim \mathcal M_{\infty,d}^{d,d-1}(\mu_\delta)
\lesssim_\epsilon\|\mu\|^{1/d}C_F^{1-1/d}\delta^{-(d-s)(1-1/d)-\epsilon}.\]
This estimate is very useful when interpolating with other estimates. For example,  by the same argument leading to \eqref{eqq-702}, we have
\[\mathcal M_{2,2}^{d,d-1}(\Delta_\delta\mu)^2\lesssim\|\mu\|C_F\delta^{s-d+1}. \]
Interpolation between the two estimates above therefore yields
\[\mathcal M_{p,q}^{d,d-1}(\Delta_\delta\mu)
\lesssim_\epsilon\|\mu\|^{1/q_0}C_F^{1-1/q_0}
\delta^{g_d(p)-\epsilon},
\quad2\le p\leq \infty,~~2\le q\le d,\]
where
\[g_d(p)=\frac{d+(d-2)b}{dp}-\frac{(d-1)b}{d},
~~q_0=\frac{dp}{p+d-2},~~ b=d-s.\]
By Lemma \ref{lem:annular-reduction}, the requirement $g_d(p)>0$ gives the partial finite range
\begin{equation}\label{eq-383}2\le p<\frac{d+(d-2)b}{(d-1)b},\quad
2\le q\le q_0.\end{equation}

{\bf II: Possible reduction for general $1\leq \ell< d-1$. } A natural approach is to factor the projection through an
intermediate $(\ell+1)$-dimensional subspace. Let $\mu_\delta$
be the regularization of $\mu$ defined above. For
$W\in\mathrm{Gr}(d,\ell+1)$ and $V\in\mathrm{Gr}(W,\ell)$, $P_V\mu_\delta=P_V^W(P_W\mu_\delta)$, where $P_V^W$ denotes orthogonal projection from $W$ onto $V$.
Writing $V=W\cap\omega^\perp$ with $\omega\in S(W)$ gives (using $V^\perp=W^\perp\oplus \R\omega$)
\[
P_V\mu_\delta(x)
=\int_{\mathbb R}P_W\mu_\delta(x+t\omega)\dd t=XP_W\mu_\delta(\omega,x),
\quad x\in V.
\]
The same trick has already been used in \cite{Bourgain1991,Oberlin2007}. For each $W\in\operatorname{Gr}(d,\ell+1)$, we identify $W$ with $\mathbb R^{\ell+1}$ and apply the Kakeya maximal conjecture in dimension $\ell+1$. Together with Lemma \ref{lem:invariant-flag} and the second inequality of \eqref{eq-4499} with $d$ replaced by $\ell+1$, this yields
\[\mathcal M_{\infty,\ell+1}^{d,\ell}(\mu_\delta)
\lesssim_\epsilon\delta^{-\epsilon}
	\left(\int_{\mathrm{Gr}(d,\ell+1)}
	\|P_W\mu_\delta\|_{L^{\ell+1}(W)}^{\ell+1}\dd\gamma_{d,\ell+1}(W)
	\right)^{1/(\ell+1)}=\delta^{-\epsilon}\mathcal M_{\ell+1,\ell+1}^{d,\ell+1}(\mu_\delta).\]
We can then use the $k$-plane transform estimate in \cite{Drouot2014} to control the right-hand side. This provides a possible way to get some finite mixed-norm ranges for general
$\ell$. Since the local smoothing conjecture implies the Kakeya
maximal conjecture, verification of the proposed AI-generated proof
of the former would remove the conjectural assumption. We leave
a systematic analysis of the resulting exponent ranges, including
whether they suffice to resolve Problem~\ref{pro1}, to future work.

\subsection*{AI usage statement}
The conceptual ideas--using angular decomposition in Section \ref{sec:positive-tools}-\ref{sec:lifting}, using rich-hyperplane estimate to study the fractional diagonal estimate in Section \ref{sec:full-incidence} and proving positive decay of annular pieces given by Littlewood-Paley decomposition belong to the author. The paper was also fully written by the author. All mathematical statements and proofs were independently checked by the author.

However, ChatGPT contributed to the paper in several important ways:
(1) It suggested Example~\ref{ex-cylinder} and
Example~\ref{ex-8.10} (ii), which were crucial in predicting the
sharp ranges of $(p,q)$.
(2) The author initially worked in
$\mathbb{R}^3$ and $\mathbb{R}^4$,  
then ChatGPT assisted with extension to
$\mathbb{R}^d$ for the intermediate case $s\in(2,d-1)$. (3) The current proof of Proposition \ref{prop-aee} was due to ChatGPT, which simplifies the author's initial proof.
(4) It assisted with the interpolation arguments in the
lower and intermediate cases.
(5) It also helped locate references, check typos,
and improve the language and presentation of the manuscript.

\subsection*{Acknowledgements}
The author thanks Tuomas Orponen for his support and guidance in the past several years. The three-dimensional case had been solved when the author was visiting the University of Helsinki, and he would like to thank Pertti Mattila and Tuomas Sahlsten for their invitation.

\section{Preliminary}\label{sec2}
	In this part, we give all the definitions and auxiliary results needed in this paper.
	
	\subsection*{Notations} We adopt the standard notation $\lesssim$, $\gtrsim$, $\sim$. For example, $A\lesssim B$ means $A\leq CB$ for some constant $C>0$, while $A\lesssim_rB$ means $A\leq C(r)B$ for a positive function $C(r)$. 
	
	The notation $\# A$ always denotes the cardinality while $|A|$ is the Lebesgue measure.
	
	For $\delta \in 2^{-\N}$, dyadic $\delta$-cubes in $\R^d$ are denoted $\mathcal{D}_{\delta}(\R^d)$. For $P \subset \R^d$, we write $\mathcal{D}_{\delta}(P) := \{p \in \mathcal{D}_{\delta}(\R^d) : P \cap p \neq \emptyset\}$.

	For $1\leq k\leq d$, if $V$ is a linear subspace of
	$\mathbb R^d$ with $\dim V\geq k$, we denote by
	$\Gr(V,k)$ the Grassmannian of all $k$-dimensional
	linear subspaces of $V$, and by $\gamma_{V,k}$
	the rotation-invariant probability measure on $\Gr(V,k)$.
	In particular,
	\[\Gr(\mathbb R^d,k)=\Gr(d,k) \quad \text{and} \quad \gamma_{\mathbb R^d,k}=\gamma_{d,k}.\]

\subsection{Basic definitions and results}
\begin{definition}[Frostman and Ahlfors regular measures]\label{def:frostman}
A positive measure $\mu\in \mathbb M(\R^d)$ is $s$-Frostman with constant $\CF>0$ if
\begin{equation}\label{eq:frostman}
\mu(B(x,\rho))\le\CF\rho^s, \quad x\in\R^d,\ \rho>0.
\end{equation}
It is $s$-Ahlfors regular if, in addition, there is $c>0$ such that \[\mu(B(x,\rho))\ge c\rho^s,  \quad x\in\supp\mu, ~0<\rho\le\diam(\supp\mu).\]
In this paper, we use $\mathbb{M}_s(\R^d)$ to denote the subset of $s$-Frostman measures in $\mathbb{M}(\R^d)$. 
\end{definition}

\begin{definition}[Riesz energy and potential]\label{def:moments}
For $0<t<d$, let $\mu\in \mathbb{M}(\R^d)$. Define
\[U_t\mu(z)=\int|z-w|^{-t}\dd\mu(w), \quad I_t(\mu)=\int U_t\mu\dd\mu, \quad z\in\R^d.\]

\end{definition}
	
We record the following easy but useful lemma.
\begin{lemma}
Let $s\in (0,d)$. Let $\mu\in \mathbb{M}_s(\R^d)$ with constant $C_F>0$. If $t<s$, we have $\sup_z U_t\mu(z)\lesssim_{s,t}\CF$ and $I_t(\mu)\lesssim_{s,t} \|\mu\|\CF$.
\end{lemma}

We identify the densities of orthogonal projections.

\begin{lemma}\label{lem:projection-density}
	Let $1\leq k\leq d-1$, let $V\in\operatorname{Gr}(d,k)$,
	and let $\mu=f\,\mathcal L^d$, where
	$f\in L^1(\mathbb R^d)$ may be signed.
	Let $\mathcal H_V^k$ be the Hausdorff measure $\mathcal H^k$ restricted to $V$. Then the density
	\[\frac{d(P_V\mu)}{d\mathcal H_V^k}(u)=\int_{V^\perp} f(u+v)\dd\mathcal{H}^{d-k}(v)
	\quad\text{for }\mathcal H_V^k\text{-almost every }u\in V,\]
	In particular, identifying $P_V\mu$ with its density, we have
	$\|P_V\mu\|_{L^1(V)}\leq \|f\|_{L^1(\mathbb R^d)}$.
\end{lemma}

\begin{proof}
	For every Borel set $A\subset V$, the orthogonal decomposition
	$\mathbb R^d=V\oplus V^\perp$ and Fubini's theorem give
	\[P_V\mu(A)=\mu(P_V^{-1}(A))=\int_{P_V^{-1}(A)}f(x)\dd x=\int_A\left(\int_{V^\perp}f(u+v)\dd v\right)du.\]
	This proves the density formula. The $L^1$ estimate follows from
	$$
	\int_V
	\left|\int_{V^\perp}f(u+v)\,dv\right|du
	\leq
	\int_V\int_{V^\perp}|f(u+v)|\,dv\,du
	=
	\|f\|_{L^1(\mathbb R^d)}.
	$$
\end{proof}

\begin{definition}[Mixed projection norms]\label{def:mixed}
	Let $1\leq p,q\leq\infty$ and let $1\leq\ell<d$ be an integer. For each finite signed Borel measure $\mu$ on $\mathbb R^d$, set
	\[\mathcal M^{d,\ell}_{p,q}(\mu)=\big\|V\mapsto\|\mu_V\|_{L^p(V)}
	\big\|_{L^q(\Gr(d,\ell))}.\]
	More generally, if $V$ is a linear subspace of $\mathbb R^d$ with $\dim V\geq\ell$, we define
	\begin{equation}\label{eq-linearspacenorm}\mathcal M^{V,\ell}_{p,q}(\mu)=
	\big\|W\mapsto\|\mu_W\|_{L^p(W)}\big\|_{L^q(\Gr(V,\ell))}.\end{equation}
	When $p=\infty$ or $q=\infty$, the corresponding norm denotes the essential supremum. For line projections, we will also frequently use the notations
	\[\pi_e\mu=(\pi_e)_\#\mu,
	\qquad \pi_e(x)=x\cdot e.\]
	When $d$ is clear, we may write $\mathcal M_{p,q}(\mu)=\mathcal M^{d,1}_{p,q}(\mu)$ for simplicity.
\end{definition}

\begin{definition}[Diagonal projection norm]\label{def:diagonal-projections}
Let $1\le\ell\le d$ and $1\le u<\infty$. For any $\eta\in \mathbb{M}(\R^d)$, set
\[\mathcal P_{u,\ell}^{d}(\eta):=\int_{\Gr(d,\ell)}\|P_V\eta\|_{L^u(V)}^u\dd\gamma_{d,\ell}(V).\]
The superscript $d$ will be omitted when the ambient space is specified. For a function $f\in C_c^\infty(\R^d)$ we use the same notation by identifying $f$ with the measure $f\dd x$. In particular,
\[\mathcal P_{u,1}^{d}(\eta)=\mathcal M_{u,u}^{d,1}(\eta)^u.\]
\end{definition}

\begin{lemma}[Isometric invariance of mixed norms]\label{lem:isometry}
	Let $V$ and $W$ be Euclidean subspaces of the same
	dimension $k$, and let $T:V\to W$ be a linear isometry.
	Then, for every finite (signed) Borel measure $\mu$ on $V$,
	every $1\leq m\leq k$, and every $1\leq p,q\leq\infty$,
	we have
	$$
	\mathcal M^{V,m}_{p,q}(\mu)
	=
	\mathcal M^{W,m}_{p,q}(T_\#\mu).
	$$
\end{lemma}

\begin{proof}
	For every $H\in \Gr(V,m)$, we have
	$P_{T(H)}\circ T=T\circ P_H$, hence
	\[P_{T(H)}(T_\#\mu)=T_\#(P_H\mu).\]
	Since $T|_H:H\to T(H)$ is an isometry,
	\[\|P_H\mu\|_{L^p(H)}=\|P_{T(H)}(T_\#\mu)\|_{L^p(T(H))}.\]
	Moreover, by the uniqueness of the rotation-invariant
	probability measure on $\Gr(W,m)$, the map $H\mapsto T(H)$ pushes forward 
	$\gamma_{V,m}$ to $\gamma_{W,m}$.
	Consequently, for $q<\infty$,
	\begin{align*}
		\mathcal M^{V,m}_{p,q}(\mu)^q
		&=\int_{\Gr(V,m)}
		\|P_H\mu\|_{L^p(H)}^q\,d\gamma_{V,m}(H)\\
		&=\int_{\Gr(W,m)}
		\|P_H(T_\#\mu)\|_{L^p(H)}^q\,d\gamma_{W,m}(H)
		=\mathcal M^{W,m}_{p,q}(T_\#\mu)^q.
	\end{align*}
	The case $q=\infty$ follows similarly by taking
	the essential supremum.
\end{proof}

We will frequently use the following interpolation lemma.
	
\begin{lemma}[Interpolation]\label{lem:interpolation}
Let $d\geq 2$ and $\ell\geq1$. Let $1\le p_0,p_1,q_0,q_1\le\infty$ and $0\le\vartheta\le1$. Let
$p,q\in[1,\infty]$ satisfy
\[\frac1p=\frac{1-\vartheta}{p_0}+\frac{\vartheta}{p_1},\quad
\frac1q=\frac{1-\vartheta}{q_0}+\frac{\vartheta}{q_1},\]
with the convention $1/\infty=0$. Then, for every $\mu\in \mathbb{M}(\R^d)$,
\[\mathcal M^{d,\ell}_{p,q}(\mu)\le\mathcal M^{d,\ell}_{p_0,q_0}(\mu)^{1-\vartheta}
\mathcal M^{d,\ell}_{p_1,q_1}(\mu)^{\vartheta}.\]
\end{lemma}

We will study affine hyperplanes in Section \ref{sec:full-incidence} which we recall here.

\begin{definition}[Affine metric]\label{def:affinemetric}
The space of affine hyperplanes is defined as \[\mathcal{A}(d,d-1)=\{H(e,t):e\in\mathbb{S}^{d-1}, t\in\R\},\] where $H(e,t)=\{z\in\R^d: z\cdot e=t\}$. The \emph{affine metric} on $\mathcal{A}(d,d-1)$ is defined by
\[d_{\mathrm{aff}}((e,t),(e',t'))=\min\{|e-e'|+|t-t'|,\ |e+e'|+|t+t'|\}.\]
For fixed $C_0>0$, a $\delta$-slab is written as $T_\delta(e,t)=\{z:|z\cdot e-t|\le C_0\delta\}.$
\end{definition}

The following angular cell decomposition for $\Gr(d,1)$ will be used mainly in Section \ref{sec:positive-tools} and Section \ref{sec:lifting}.

\begin{definition}[Angular decomposition]\label{def:angular-cells}
Let $d\ge2$ and $\delta\in(0,1]$. Equip the space $\mathrm{Gr}(d,1)$ with the angular metric
	\[d_{\mathrm{ang}}(\ell_1,\ell_2)=\arccos|e_1\cdot e_2|\in [0,\pi/2],\]
where $e_i\in S^{d-1}$ and $\ell_i=\spanop(e_i)$ denotes the unoriented line spanned by $e_i$, $i=1,2$. We note that the definition of $d_{\mathrm{ang}}$ is independent of the sign of $e_i$.
		
Fix any ordered maximal $\delta$-separated subset $\{\ell_1,\ell_2,\ldots,\ell_N\}$ in $(\Gr(d,1),d_{\mathrm{ang}})$, its associated \emph{angular $\delta$-cells} denoted by $\mathcal{Q}_\delta=\{Q_j: 1\leq j\leq N\}$ are 
\[Q_j=\big\{\ell\in\Gr(d,1):j=\min\operatorname*{arg\,min}_{1\le i\le N}d_{\mathrm{ang}}(\ell,\ell_i)\big\},\quad 1\le j\le N\sim \delta^{1-d}.\]
This means if $\ell\in Q_j$, then $j$ is the minimal index such that
\[d_{\mathrm{ang}}(\ell,\ell_j)=\min_{1\leq i \leq N}d_{\mathrm{ang}}(\ell,\ell_i).\]
We call $\ell_j$ the \emph{center} of $Q_j$.  Hence the decomposition $\Gr(d,1)=\bigsqcup_{j=1}^{N}Q_j$ is disjoint.
		
\end{definition}
	
\begin{remark}
For $e,e'\in S^{d-1}$, we note that $d_{\mathrm{ang}}([e],[e'])\sim\min\{|e-e'|,\ |e+e'|\}$.
\end{remark}

We close this subsection by the following invariant "flag averaging" lemma.	

\begin{lemma}\label{lem:invariant-flag}
Let $1\le \ell\le k\le d$, and let $F:\Gr(d,\ell)\to[0,\infty]$ be measurable.
Then
\begin{equation}\label{eq:invariant-flag-averaging}
\int_{\Gr(d,k)}\int_{\Gr(V,\ell)}F(L)\dd \gamma_{V,\ell}(L)\dd \gamma_{d,k}(V)\\
=\int_{\Gr(d,\ell)}F(L)\dd \gamma_{d,\ell}(L).
\end{equation}
Here $\gamma_{V,\ell}$ denotes the rotation-invariant probability measure on $\Gr(V,\ell)$.
\end{lemma}

\begin{proof}
Define a probability measure $\lambda$ on $\Gr(d,\ell)$ by
\[\lambda(E):=\int_{\Gr(d,k)}\gamma_{V,\ell}(E\cap\Gr(V,\ell))\dd\gamma_{d,k}(V), \quad E\subset\Gr(d,\ell) \text{ Borel}.\]
We claim that $\lambda$ is $O(d)$-invariant. Indeed, for every $R\in O(d)$, the invariance of the Grassmannian probability measures gives
\[\begin{aligned}
\lambda(RE)&=\int_{\Gr(d,k)}\gamma_{V,\ell}(RE\cap\Gr(V,\ell))\dd\gamma_{d,k}(V)\\
&=\int_{\Gr(d,k)}\gamma_{R^{-1}V,\ell}(E\cap\Gr(R^{-1}V,\ell))
\dd\gamma_{d,k}(V)=\lambda(E).
\end{aligned}\]
In the last equality, we used the change of variables $V\mapsto R^{-1}V$ and the rotation invariance of $\gamma_{d,k}$. By uniqueness of the invariant probability measure on $\Gr(d,\ell)$,
$\lambda=\gamma_{d,\ell}$. Consequently, by the definition of $\lambda$,
\[\begin{aligned}
\int_{\Gr(d,\ell)}F(L)\dd\gamma_{d,\ell}(L)=\int_{\Gr(d,\ell)}F(L)\dd\lambda(L)
=\int_{\Gr(d,k)}\int_{\Gr(V,\ell)}F(L)\dd \gamma_{V,\ell}(L)\dd\gamma_{d,k}(V).
\end{aligned}\]
\end{proof}

\subsection{Littlewood--Paley decomposition}\label{subsec2.2}
We recall the following standard definition.
	
	\begin{definition}[Annular pieces]\label{def:annular}
		Fix smooth radial functions $\chi_0\in C_c^\infty(\R^d)$ with $\supp(\chi_0)\subset\{|\xi|\le2\}$ and $\chi\in C_c^\infty(\R^d\setminus\{0\})$ with
		$\supp(\chi)\subset\{1/2\le|\xi|\le2\}$ 
		\begin{equation}\label{eq:lp-partition}
		\chi_0(\xi)+\sum_{j\ge0}\chi(2^{-j}\xi)=1,\quad \xi\in\R^d.
		\end{equation}
		For $\delta>0$, define the Fourier multiplier $\Delta_\delta$ by
		\[\widehat{\Delta_\delta f}(\xi)=
		\chi(\delta\xi)\widehat f(\xi),
		\quad f\in\mathcal S(\R^d),\]
		and
		\[\widehat{S_0f}(\xi)=\chi_0(\xi)\widehat f(\xi).\]
		We call $\Delta_\delta f$ the \emph{annular piece} of $f$ at scale
		$\delta$. It is localized to frequencies $|\xi|\sim\delta^{-1}$.
		
		The same notation is used for $\mu\in\mathbb{M}(\R^d)$. Thus $\Delta_\delta\mu=\mu*\check\chi_\delta$ where
		$\check\chi_\delta(x)=\delta^{-d}\check\chi(x/\delta)$,
		and similarly for $S_0\mu$. In particular,
		\begin{equation}\label{eq:lp-reconstruction}
		\mu=S_0\mu+\sum_{j\ge0}\Delta_{2^{-j}}\mu \quad \text{in} \quad \mathcal S'(\R^d).
		\end{equation}

		The particular support choices above are only for convenience.
		More generally, $\chi$ may be supported in any fixed compact
		annulus bounded away from the origin, with the corresponding
		low-frequency cutoff chosen so that \eqref{eq:lp-partition} holds.
	\end{definition}
	
	The reason for using Littlewood--Paley decomposition is the following.
	
	\begin{lemma}[Annular reduction]\label{lem:annular-reduction}
		Let $1\le p,q\le\infty$ and let $\mu\in\mathbb{M}(\R^d)$. Suppose that 
		\begin{equation}\label{eq-320}
		\mathcal M^{d,1}_{p,q}(\Delta_\delta\mu)
		\lesssim A\delta^\gamma
		\end{equation}
		for some $\gamma>0$ and every dyadic $0<\delta<1/2$, where $A>0$. Then $\mathcal M^{d,1}_{p,q}(\mu)\lesssim_{p,\gamma} \|\mu\|+A$.
	\end{lemma}
	
	\begin{proof}
		Note that $S_0$ is a smooth low-frequency multiplier, thus Young's
		inequality gives
		\[
		\mathcal M^{d,1}_{p,q}(S_0\mu)\lesssim_p \|\mu\|.
		\]
		Since for every $e\in\mathbb{S}^{d-1}$,
		\[\pi_e\mu=\pi_e(S_0\mu)+\sum_{j\ge0}\pi_e(\Delta_{2^{-j}}\mu) \quad \text{in} \quad \mathcal S'(\R),\]
		we infer by using the assumption \eqref{eq-320}
		\[\sum_{j\ge0}\mathcal M^{d,1}_{p,q}(\Delta_{2^{-j}}\mu)\le A\sum_{j\ge0}2^{-j\gamma}\lesssim_\gamma A.\]
		This means the annular series $\sum_{j\geq0} \pi_e(\Delta_{2^{-j}}\mu)$ converges absolutely in the mixed-norm space $L_e^qL_t^p$. Moreover, writing
		$a_j(e):=\|\pi_e(\Delta_{2^{-j}}\mu)\|_{L^p(\R)}$,
		we have
		\[\left\|\sum_{j\ge0}a_j\right\|_{L_e^q}\le\sum_{j\ge0}\|a_j\|_{L_e^q}<\infty.\]
		Hence for $\mathcal{H}^{d-1}$ almost every $e$ the annular series $\sum_j \pi_e(\Delta_{2^{-j}}\mu)$ converges in $L^p(\R)$, and its $L^p$ limit agrees, by the distributional identity above, with $\pi_e\mu-\pi_e(S_0\mu)$.
		Therefore $\pi_e\mu$ has an $L^p$ density for almost every $e$, and
		\[\mathcal M^{d,1}_{p,q}(\mu)\lesssim_p\|\mu\|+\sum_{j\ge0}\mathcal M_{p,q}(\Delta_{2^{-j}}\mu)\lesssim_{p,\gamma}\|\mu\|+A.\]
	\end{proof}
	
In the following lemma, we record some trvial estimates for later use.

\begin{lemma}[Elementary estimates for line projections]\label{lem:elementary-line}
Let $\delta\in (0,1/2)$, $d\geq 3$ and $1<s<d$. Let $\mu\in\mathbb{M}_s(\R^d)$ with constant $C_F$ and
support in $B(0,1)$. Then
	\begin{align}
		\mathcal M_{1,\infty}^{d,1}(\Delta_\delta\mu)
		&\lesssim \|\mu\|,                                      \label{eqq-701}\\
		\mathcal M_{2,2}^{d,1}(\Delta_\delta\mu)
		&\lesssim
		(\|\mu\|C_F)^{1/2}\delta^{(s-1)/2},                      \label{eqq-702}\\
		\mathcal M_{\infty,2}^{d,1}(\Delta_\delta\mu)
		&\lesssim
		(\|\mu\|C_F)^{1/2}\delta^{(s-2)/2},                      \label{eqq-703}
	\end{align}
	The implicit constants depend only on $d,s,\chi$. Moreover, the mixed-norms of $\mu$ satisfy
	\begin{align}
		\mathcal M_{1,\infty}^{d,1}(\mu)&=\|\mu\|, \label{eqq-705}\\
		\mathcal M_{2,2}^{d,1}(\mu)
		&\lesssim_{d,s}(\|\mu\|C_F)^{1/2} \label{eqq-706}\\
		\mathcal M_{\infty,2}^{d,1}(\mu),
		 &\lesssim_{d,s}(\|\mu\|C_F)^{1/2}, \quad \text{if~~} s>2.      \label{eqq-707}
	\end{align}
\end{lemma}

\begin{proof}
For every $e\in\mathbb S^{d-1}$, since $\pi_e(\Delta_\delta\mu)=\pi_e(\check\chi_\delta)*\pi_e\mu$, Young's convolution inequality gives \eqref{eqq-701}. Note that \eqref{eqq-705} is trivial since $\|\pi_e\mu\|_1=\|\mu\|$ for alomost every $e\in\mathbb S^{d-1}$.
	
By Plancherel, polar coordinate and Lemma \ref{lem:fourier}, we infer
\begin{align*}
\mathcal M_{2,2}^{d,1}(\Delta_\delta\mu)^2=c_d\int_{\mathbb R^d}
|\chi(\delta\xi)|^2|\widehat\mu(\xi)|^2|\xi|^{1-d}\dd\xi
\lesssim\delta^{d-1}\int_{|\xi|\leq2\delta^{-1}}
|\widehat\mu(\xi)|^2\dd\xi\lesssim\|\mu\|C_F\delta^{s-1}.
\end{align*}
	This proves \eqref{eqq-702}.
	Since $\pi_e(\Delta_\delta\mu)$ has Fourier support in
	$\{|\xi|\leq2\delta^{-1}\}\subset V$, one-dimensional
	Bernstein inequality gives
	\[
	\|\pi_e(\Delta_\delta\mu)\|_{L^\infty}
	\lesssim
	\delta^{-1/2}
	\|\pi_e(\Delta_\delta\mu)\|_{L^2}.
	\]
	Taking the $L^2$ norm over $\mathbb{S}^{d-1}$ proves
	\eqref{eqq-703}.
	
	Finally, \eqref{eqq-706} and \eqref{eqq-707} follow from Lemma \ref{lem:annular-reduction} by summing the corresponding estimates for annular pieces.
\end{proof}

	\subsection{Regularization and Fourier estimates}
	
	Fix a nonnegative radial $\phi\in C_c^\infty(\R^d)$ with $\int\phi=1$ and
	$\phi>0$ on a small ball centered at zero. We write $\phi_h(x)=h^{-d}\phi(x/h)$.
	For any $\nu\in\mathbb{M}_s(\R^d)$ with constant $C_F$, where
	$0<s<d$, the smoothing $\nu_h=\nu*\phi_h$ has the same
	mass, a Frostman constant at most $O(C_F)$, and
	\begin{equation}\label{eq:density-smoothing}
		\|\nu_h\|_\infty\lesssim C_Fh^{s-d}, \quad h\in (0,1/2).
	\end{equation}
	The Frostman condition also implies the following Fourier estimate.
	
	\begin{lemma}\label{lem:fourier}
		Let $\nu\in\mathbb{M}_s(\R^d)$ with constant $C_F$ and support in a
		fixed ball of $\R^d$, where $0<s<d$. Then
		\begin{equation}\label{eq:fourier-ball}
			\int_{|\xi|\le R}|\widehat\nu(\xi)|^2\dd\xi
			\lesssim \|\nu\| C_F R^{d-s}, \quad R\geq1.
		\end{equation}
		Moreover, for any $f\in\mathcal S(\R^d)$, if $\ell\in [1,d-1]$ and $d\ge3$, then
		\begin{equation}\label{eq:fourier-slice}
			\int_{\Gr(d,\ell)}\|(P_V)_\#f\|_2^2\dd \gamma_{d,\ell}(V)
			=c_{d,\ell}\int_{\R^d}|\widehat f(\xi)|^2
			|\xi|^{\ell-d}\dd\xi.
		\end{equation}
	\end{lemma}
	\begin{proof}
	The ball average estimate \eqref{eq:fourier-ball} can be found in \cite[Subsection 3.8]{Mattila2015}. Write $f_V=(P_V)_\#f$.
	Since $\widehat{f_V}(\xi)=\hat{f}(\xi)$ for every $\xi\in V$,
	we use Plancherel on $V$ to get \[\|f_V\|_{L^2(V)}^2=\int_V|\widehat f(\xi)|^2\dd\xi.\]
	To proceed, we define a finite measure on $\mathbb{S}^{d-1}$ by
	\[\lambda(A)=\int_{\Gr(d,\ell)}\mathcal{H}^{\ell-1}(A\cap V)\dd\gamma_{d,\ell}(V), \quad A\subset \mathcal{S}^{d-1}.\]
	It can be verified that $\lambda$ is $O(d)$-invariant, hence we obtain $\lambda\sim_{d,\ell} \mathcal{H}^{d-1}|_{\mathbb{S}^{d-1}}$ by the uniqueness of $O(d)$-invariant measure on $\mathbb{S}^{d-1}$. Now using polar coordinates on each $V$, integrating over $\Gr(d,\ell)$ and using definition of $\lambda$, we infer
	\[\begin{split}
	\int_{\Gr(d,\ell)}\|(P_V)_\#f\|_2^2\dd \gamma_{d,\ell}(V)&=\int_0^\infty \int_{\Gr(d,\ell)}\int_{V\cap \mathbb S^{d-1}}|\widehat{f}(r\xi)|^2r^{\ell-1}\dd\mathcal{H}^{\ell-1}(\xi)\dd\gamma_{d,\ell}(V)\dd r\\&\sim_{d,\ell}\int_0^\infty \int_{\mathbb{S}^{d-1}}|\widehat{f}(r\xi)|^2r^{\ell-1}\dd\mathcal{H}^{d-1}(\xi)\dd r
	\sim_d \int_{\R^d}|\widehat f(\xi)|^2
	|\xi|^{\ell-d}\dd\xi.
	\end{split}\]
	When $d=\ell=1$, this is Plancherel. This completes the proof of \eqref{eq:fourier-slice}. 
	\end{proof}

\section{Sharp diagonal projection estimates}\label{sec:positive-tools}
	
	In this section, we establish sharp diagonal projection estimates which will be used both in
	Section~\ref{sec:lifting}-\ref{sec:intermediate}.
	
	\begin{thm}\label{ambsc-positive}
		Let $1\leq \ell\leq k$ be integers, $d\ge k+2$, and $s=k+\alpha$ with $0<\alpha<1$.
		Let $\mu\in\mathbb{M}_s(\R^d)$ with constant $C_F>0$ and support in $B(0,1)\subset\R^d$.
		Then, for every 
		\begin{equation}\label{ambsc-threshold}
			1\le u<M_\ell:=\min\left\{
			k-\ell+3,\,
			1+\frac{k-\ell+1}{1-\alpha}
			\right\},
		\end{equation}
		we have
		\begin{equation}\label{ambsc-positive-estimate}
			\mathcal P^d_{u,\ell}(\mu)
			\lesssim_{d,k,\alpha,u}\|\mu\|\CF^{u-1}.
		\end{equation}
	\end{thm}

	Theorem \ref{ambsc-positive} actually gives the sharp ranges of diagonal projection norm for all $s\in [1,d-1]$ and integer $1\leq \ell<s$. We note that \cite[Theorem 1.2]{DOV} has given the sharp range when $s\in [d-1,d]$. We state our result in the following theorem.
	
	\begin{thm}
		Let $d\geq3$, $s\in (1,d-1]$ and let $\ell\in [1,s)$ be an integer. Let $M_\ell$ be the number in Theorem \ref{ambsc-positive}. Then, for any $\mu\in\mathbb{M}_s(\R^d)$ with constant $C_F\geq1$ and support in $B(0,1)\subset \R^d$, 
		\begin{equation}\label{eq-uniformdiagonal}
			\mathcal{P}_{u,\ell}^d(\mu)\lesssim_{d,s,\ell,u} \|\mu\|C_F^{u-1}\iff 1\leq u<M_\ell.
		\end{equation}

	\end{thm}
	
	\begin{proof}
		{\bf Step 1: sufficiency part. } The non-integer part follows directly from Theorem \ref{ambsc-positive}. Next, we assume $s\in [2,d-1]$ is an integer. Choose $\alpha\in (0,1)$ such that
		\[\frac{1}{m-\ell+1}<\alpha<1\]
		and set $s'=s-1+\alpha<s$. Then $\mu$ is an $s'$-Frostman measure with constant $O(C_F)$.
		Therefore, we are able to apply Theorem~\ref{ambsc-positive} with $k=s-1$, which gives
		\[\mathcal P_{u,\ell}^d(\mu)\lesssim \|\mu\|C_F^{u-1}\]
		whenever
		\[u<\min\left\{s-\ell+2,\,1+\frac{s-\ell}{1-\alpha}\right\}=m-\ell+2.\]
		where the equality follows from the choice of $\alpha$.

		\medskip
		{\bf Step 2: necessity part via sharp examples. }
		
		We use the product example and the supporting-plane obstruction (Lemma \ref{lem:supporting})
		from Section~\ref{sec:sharpness}. No new examples are needed, but we need to
		consider projections onto general $\ell$-planes with $1\leq\ell<s$.
		
		Suppose first that $s=k+\alpha$ is non-integer. Let $\mu_P=\mathcal{L}^k|_{[0,1]^k}\times \nu_\alpha$ be the product measure from Example~\ref{ex-product}, where $\nu_\alpha$ is an $\alpha$-Ahlfors regular measure on an $\alpha$-Ahlfors regular Cantor set $K\subset [0,1]$. Let $e_{k+1}=(0,\cdots,0,1)\in \R^{k+1}$. Consider
		\[\mathcal{G}_\rho:=\{V\in\Gr(k+1,\ell):|P_{V^\perp}e_{k+1}|\in [\rho,2\rho]\}, \quad\rho\in (0,1].\]
		It can be verified that $\gamma_{k+1,\ell}(\mathcal{G}_\rho)\sim \rho^{k+1-\ell}$, see also \cite[Lemma 3.11]{MattilaBook}. Moreover, take $v\in V$ so that $|v-e_{k+1}|\sim\rho$, then for each $V\in \mathcal{G}_\rho$ there is $C_0\geq1$ such that
		\[\supp(P_V\mu_P)\subset \{y\in V\cap B(0,C_0): |y\cdot v|\in K_{C_0\rho}\},\]
		where $K_{C_0\rho}$ is the $C_0\rho$-neighborhood of $K$. Hence $\mathcal{H}^\ell(\supp(P_V\mu_P))\lesssim \rho^{1-\alpha}$ by Fubini theorem. H\"older's inequality then gives
		\[\mathcal P_{u,\ell}^{k+1}(\mu_P)\gtrsim\sum_{\rho\text{ dyadic}}\rho^{k+1-\ell-(1-\alpha)(u-1)}.
		\]
		This diverges whenever $u\geq1+(k-\ell+1)/(1-\alpha)$.

		Next, consider $\nu=\mu_P\times \delta_0$ where $\delta_0$ is the Dirac measure at zero. Now
		$\nu$ is supported on $\mathbb R^{k+1}\times \{0\}$. With the same argument as above except that we replace $e_{k+1}$ by $e_{k+2}$, then get
		\[\gamma_{k+2,\ell}(\mathcal{G}_\rho)\sim \rho^{k+2-\ell}, \quad \mathcal{H}^\ell(\supp(P_V\mu_P))\lesssim \rho^{1}.\]
		H\"older's inequality then gives
		\[
		\mathcal P_{u,\ell}^{k+2}(\mu_P)
		\gtrsim
		\sum_{\rho\text{ dyadic}}
		\rho^{k+2-\ell-(u-1)},
		\]
		which diverges whenever $u\ge k-\ell+3$.

		For integer $s=m$, take $\mu=\mathcal{L}^m|_{[0,1]^m}\times\delta_0$. The same argument as the two examples above gives
		\[
		\mathcal P_{u,\ell}^{m+1}(\mu)
		\gtrsim
		\sum_{\rho\text{ dyadic}}
		\rho^{m+1-\ell-(u-1)}
		=\infty
		\]
		whenever $u\ge m-\ell+2$.
		
		Finally, these counterexamples remain valid in $\mathbb R^d$, since diagonal projection norms
		do not decrease when the supporting ambient space is isometrically embedded into a higher-dimensional space. This proves the necessity.
		
	\end{proof}

	\subsection{The key tool: angular-cap estimates}
	
	We prove the key tool--Lemma \ref{ambsc-weighted-cap} in this part. Before that, we record the following "projection coarea formulas", or more precisely the linear Blaschke--Petkantschin formula which can be found in \cite{Rubin}. We also introduce some symbols for simplicity. 
	
	\begin{notation}\label{notaion1}
		Let $d\geq 2$ and $1\leq m,k \leq d$. We use $\mathbf{x}$ to denote a tuple $(x_1,\cdots,x_m)\in (\R^d)^m$.
		Moreover, for $\mathbf{x}\in (\R^d)^{m}$ and $z\in\R^d$, write the volume \[\mathcal{V}_m(z,\mathbf{x})=|(x_1-z)\wedge\cdots\wedge(x_{m}-z)|.\]
	\end{notation}

	\begin{lemma}\label{lem:BP}
		\textup{(i)} Let $d=j+\ell$ where $j, \ell$ are positive integers, and let $F:(\R^d)^j\to[0,\infty]$ be a Borel function. Then
		\begin{equation}\label{eq-lem4.6}
			\int_{(\R^d)^j}\frac{F(\mathbf{x})\prod_{i=1}^j\dd x_i}{|\mathcal{V}_j(0,\mathbf{x})|^\ell}
			=c_{j,\ell}\int_{\Gr(d,j)}\int_{V^j}F(\mathbf{x})\prod_{i=1}^j\dd \mathcal{H}^j(x_i)\,
			\dd\gamma_{d,j}(V).
		\end{equation}
		
		\textup{(ii)} Let $m,\ell\ge1$ and $d\ge m+\ell$. If $f:\R^d\to[0,\infty]$ is Borel, then
		\begin{equation}\label{eq-lem4.7}
			\mathcal P_{m+1,\ell}^{d}(f)=c_{d,m,\ell}\int_{(\R^d)^{m+1}}\frac{\prod_{i=0}^{m}f(z_i)\dd z_i}
			{\left|\mathcal{V}_m(z_0,\mathbf{z})\right|^\ell}.
		\end{equation}
	\end{lemma}
	
	\begin{proof}
		Part \textup{(i)} follows directly from \cite[Corollary~3.2, (3.5)]{Rubin}, with $(n,k,q)=(d,j,j)$. 
		For part \textup{(ii)}, we first rewrite $\mathcal{P}_{m+1,\ell}^d(f)$ (using Lemma \ref{lem:projection-density}) as
		\[\begin{split}
			\mathcal{P}_{m+1,\ell}^d(f)&=\int_{\Gr(d,\ell)}\int_{V}|P_V(f)(x)|^{m+1} \dd\mathcal{H}^{\ell}(x)\dd\gamma_{d,\ell}\\
			&=\int_{\Gr(d,\ell)}\int_{V}\left(\int_{x+V^\perp} f(y) \dd\mathcal{H}^{d-\ell}(y)\right)^{m+1} \dd\mathcal{H}^{\ell}(x)\dd\gamma_{d,\ell}(V)\\
			&=\int_{\mathcal{A}(d,d-\ell)}\left(\int_{W} f(y) \dd\mathcal{H}^{d-\ell}(y)\right)^{m+1} \dd\tilde{\gamma}_{d,d-\ell}(W),
		\end{split}\]
		where we use the identification of the standard rotation- and translation-invariant measure $\tilde{\gamma}_{d,d-\ell}$ on $\mathcal{A}(d,d-\ell)$, see \cite[Theorem~13.2.12]{SchneiderWeil}. Then, we apply \cite[Corollary~3.2, (3.6)]{Rubin} with $(n,k,q)=(d,d-\ell,m)$ and
		\begin{displaymath}
			F(z_0,\ldots,z_m)=\prod_{i=0}^m f(z_i),
		\end{displaymath}
		which gives exactly \eqref{eq-lem4.7}.
	\end{proof}

	The following weighted measures on Grassmannians arise naturally from the representation of projection norms above. They encode distribution of subspaces spanned by tuples of points, weighted by the negative powers of the corresponding volume factors.

	\begin{definition}\label{def:angularmeasure}
		Let $m,\ell\in\N$ such that $d\geq m+\ell$. Let $\sigma=f\dd x$, where
		$f\in C_c^\infty(\R^d)$ is nonnegative.
		Denote an $m$-tuple by $\mathbf{x}=(x_1,\cdots,x_m)\in (\R^d)^m$. For $z\in\R^d$, set
		\[\Omega_{z,m}:=\left\{\mathbf{x}\in(\R^d)^m:\left|\mathcal{V}_m(z,\mathbf{x})\right|\neq 0\right\}.\]
		Then define the map $\mathbf S_{z,m}:\Omega_{z,m}\to\operatorname{Gr}(d,m)$ by $\mathbf S_{z,m}(\mathbf{x}):=\spanop(x_1-z,\ldots,x_m-z)$.
		
		Moreover, define the measure $\lambda^{\sigma,\ell}_{z,m}$ on
		$\operatorname{Gr}(d,m)$ by
		\[\lambda_{z,m}^{\sigma,\ell}:=(\mathbf S_{z,m})_\#
		\left(\frac{\prod_{i=1}^m\dd\sigma(x_i)}
		{\left|\mathcal{V}_m(z,\mathbf{x})\right|^\ell}\right),\]
		where the measure inside the pushforward is understood to be restricted to $\Omega_{z,m}$. When $\sigma$ and $\ell$ are clear in the proof, we use the notation $\lambda_{z,m}$ for simplicity. 
		
	\end{definition}

	Before proving any result, we give a remark to help the reader understand the pushforward measures defined above.
	
	\begin{remark}\label{rmk22}
		\textup{(i)} By formula \eqref{eq-lem4.7}, for any $m\geq1$ we have
		\[\mathcal{P}_{m+1,\ell}^d(\sigma)\sim \int_{\R^d}\lambda_{z,m}(\Gr(d,m))\dd\sigma(z).\]
		
		\textup{(ii)} Let $d\ge j+\ell+1$. Suppose now we want to estimate $\mathcal{P}_{j+2,\ell}(\mu)$. For $z\in\mathbb R^d$ and
		$\mathbf y=(y_1,\ldots,y_j)\in\Omega_{z,j}$, write
		\[
		V_{\mathbf y}:=\mathbf{S}_{z,j}(\mathbf y)
		=\spanop(y_1-z,\ldots,y_j-z).
		\]
		By Blaschke--Petkantschin formula \eqref{eq-lem4.7},
		\begin{equation}\label{eq-12344}
			\mathcal P_{j+2,\ell}^d(\sigma)
			\sim
			\int_{\mathbb R^d}
			\int_{(\mathbb R^d)^j}
			\int_{\mathbb R^d}
			\frac{\dd\sigma(x)\prod_{i=1}^j \dd\sigma(y_i)}
			{|\mathcal V_{j+1}(z,\mathbf y,x)|^\ell}
			\dd\sigma(z).\end{equation}
		Since for $\mathbf{y}\in \Omega_{z,j}$ there holds
		\[
		|\mathcal V_{j+1}(z,\mathbf y,x)|
		=
		|\mathcal V_j(z,\mathbf y)|
		\,|P_{V_{\mathbf y}^\perp}(x-z)|,\]
		we obtain
		\[
		\begin{aligned}
			\mathcal P_{j+2,\ell}^d(\sigma)
			\sim
			\int_{\mathbb R^d}
			\int_{(\mathbb R^d)^j}
			\frac{\prod_{i=1}^j \dd\sigma(y_i)}
			{|\mathcal V_j(z,\mathbf y)|^\ell}
			\int_{\mathbb R^d}
			\frac{\dd\sigma(x)}
			{|P_{V_{\mathbf y}^\perp}(x-z)|^\ell}
			\dd\sigma(z).
		\end{aligned}
		\]
		Next, for $x\ne z$, we decompose the domain of $x$ according to 
		\[\frac{|P_{V^\perp}(x-z)|}{|x-z|}\in(0,1].\]
		For $V\in \Gr(d,j)$ and $\theta\in [0,1]$, define 
		\[N_\theta(V)=\{[w]\in \Gr(d,1): |P_{V^\perp}w|\leq \theta|w|\}.\]
		If $\ell\in N_\theta(V)$, this definition means the angle between $\ell$ and $V$ is at most $ \theta$. Using the dyadic decomposition, we obtain
		\[
		\begin{aligned}
			\frac{1}{|P_{V^\perp}(x-z)|^\ell}
			&\sim
			\sum_{\theta\text{ dyadic}}
			\theta^{-\ell}
			\frac{
				\mathbf 1_{\{[x-z]\in N_\theta(V)\}}
			}{|x-z|^\ell}.
		\end{aligned}
		\]
		Consequently, by Fubini theorem and the definition of
		$\lambda_{z,1}$,
		\[\int_{\mathbb R^d}
		\frac{\dd\sigma(x)}
		{|P_{V^\perp}(x-z)|^\ell}
		\sim
		\sum_{\theta\text{ dyadic}}
		\theta^{-\ell}
		\int_{\{x:[x-z]\in N_\theta(V)\}}
		\frac{\dd\sigma(x)}{|x-z|^\ell}
		=
		\sum_{\theta\text{ dyadic}}
		\theta^{-\ell}
		\lambda_{z,1}(N_\theta(V)).\]
		Substituting this into the preceding expression \eqref{eq-12344} and recalling the definition of $\lambda_{z,j}$, we conclude that
		\[\mathcal P_{j+2,\ell}^d(\sigma)\sim\sum_{\theta\text{ dyadic}}\theta^{-\ell}
		\int_{\mathbb R^d}\int_{\operatorname{Gr}(d,j)}
		\lambda_{z,1}(N_\theta(V))\dd\lambda_{z,j}(V)\dd\sigma(z).\]
		Thus the higher-order projection norm is reduced to weighted angular-cap integrals, which motivates the angular-cap estimate in the sequel.

	\end{remark}

	We first identify the density of $\lambda_{z,j}^{\sigma,\ell}$ with respect to $\gamma_{d,\ell}$ when $d=j+\ell$.
	
	\begin{lemma}\label{lem-identifydensitylambda}
		Let $j,\ell\in\N$ such that $d= j+\ell$. Then there exists a constant $c_{j,\ell}>0$ such that
		\begin{equation}\label{ambsc-cap-bp}
			\dd\lambda^{\sigma,\ell}_{z,j}(V)
			=c_{j,\ell}h_z(V^\perp)^j\,\dd \gamma_{d,j}(V),
			\quad V\in\Gr(d,j),
		\end{equation}
		where $\sigma=f\dd x$ with $0\leq f\in C_c^\infty(\R^d)$ and $h_z$ is defined by \[h_z(W):=P_W(f)(P_Wz)=\int_{W^\perp}f(z+w)\dd \mathcal{H}^j(w), \quad W\in\Gr(d,\ell).\]
	\end{lemma}
	\begin{proof}
		For any nonnegative Borel function
		$\Phi$ on $\Gr(d,j)$, the definition of $\lambda^{\sigma,\ell}_{z,j}$ gives
		\[
		\begin{aligned}
			\int_{\Gr(d,j)}\Phi(V)\,\dd\lambda_{z,j}^{\sigma,\ell}(V)
			=
			\int_{(\R^d)^j}
			\Phi\bigl(\mathbf{S}_{z,j}(\mathbf{x})\bigr)
			\frac{\prod_{i=1}^j f(x_i)\,\dd x_i}
			{|\mathcal{V}_j(z,\mathbf{x})|^\ell}.
		\end{aligned}
		\]
		After change of variables, applying \eqref{eq-lem4.6} gives
		\[
		\begin{aligned}
			\int_{\Gr(d,j)}\Phi(V)\,\dd\lambda_{z,j}^{\sigma,\ell}(V)
			&=
			c_{j,\ell}
			\int_{\Gr(d,j)}
			\Phi(V)
			\left(
			\int_V f(z+w)\,\dd \mathcal{H}^j(w)
			\right)^j
			\dd \gamma_{d,j}(V)\\
			&=
			c_{j,\ell}
			\int_{\Gr(d,j)}
			\Phi(V)h_z(V^\perp)^j\,\dd \gamma_{d,j} (V),
		\end{aligned}
		\]
		where we also use the fact
		\[\spanop(w_1,w_2,\cdots, w_j)=V \quad \text{for} \quad (\mathcal{H}^{j})^{\otimes j} ~\text{almost every}~(w_1,\cdots,w_j)\in V^j.\]
		
	\end{proof}

	The following lemma serves as the main tool in the proof of Theorem \ref{ambsc-positive}.
	
	\begin{lemma}[Weighted angular-cap estimate]\label{ambsc-weighted-cap}
		Let $j,\ell\ge1$ be integers, and let $d\ge j+\ell$. Let $\sigma=f\dd x$, where
		$f\in C_c^\infty(\R^d)$ is nonnegative. For $V\in\operatorname{Gr}(d,j)$ and $0<\theta\leq 1$, write
		\[N_\theta(V):=\left\{[u]\in\operatorname{Gr}(d,1):|P_{V^\perp}u|\leq\theta|u|\right\}.\]
		Then, for every $0<v<1$ and $0<\theta\leq 1$,
		\begin{equation}\label{ambsc-cap}
			I_d(\sigma,\theta):=\int_{\R^d}\int_{\operatorname{Gr}(d,j)}
			\left[\lambda_{z,1}^{\sigma,\ell}\bigl(N_\theta(V)\bigr)\right]^v
			\dd\lambda_{z,j}^{\sigma,\ell}(V)\dd\sigma(z)\lesssim_{d,j,\ell,v}\theta^{\ell v}
			\mathcal P_{j+v+1,\ell}(\sigma).
		\end{equation}
	\end{lemma}
	
	\begin{proof}
		{\bf Case I: $d=j+\ell$.} We write $\lambda_{z,j}=\lambda_{z,j}^{\sigma,\ell}$ in this proof. From Lemma \ref{lem-identifydensitylambda} we know
		\begin{equation}\label{ambsc-cap-bp}
		\dd\lambda_{z,j}(V)=c_{j,\ell}h_z(V^\perp)^j\,\dd \gamma_{d,j}(V),
		\quad V\in\Gr(d,j).
		\end{equation}
		For any $h\in L^1(\Gr(d,\ell))$, define $\mathcal A_r(h):\Gr(d,\ell)\to \R$ by
		\[\mathcal A_r(h)(W):=\frac{1}{\gamma_{d,\ell}(B(W,r))}\int_{B(W,r)}h(W')\dd \gamma_{d,\ell}(W'), \quad W\in \Gr(d,\ell).\]
		Here $\gamma_{d,\ell}(B(W,r))$ is independent of $W$. We claim that there exist constants $C_0,C_1>0$ and $\theta_0>0$, depending only
		on $j$ and $\ell$, such that for any $\theta\in (0,\theta_0)$
		\begin{equation}\label{eq-maximal}
			\lambda_{z,1}\bigl(N_\theta(W^\perp)\bigr)\le C_0\theta^\ell\mathcal A_{C_1\theta}(h_z)(W),
			\quad W\in\Gr(d,\ell).
		\end{equation}
		To see this, we first use polar coordinates on $W'^{\perp}$ to rewrite $A_{C_1\theta}(h_z)(W)$ as
		\begin{equation}\label{eq-260}
			\begin{split}
				\frac{1}{\gamma_{d,\ell}(B(C_1\theta))}\int_0^\infty r^{j-1}\int_{B(W,C_1\theta)}
				\int_{S(W'^{\perp})}f(z+rw)\dd\sigma_{W'^{\perp}}(w)\dd\gamma_{d,\ell}(W')\dd r,
		\end{split}\end{equation}
		where $S(W'^{\perp})=W'^{\perp}\cap \mathbb S^{d-1}$ and $\sigma_{W'^{\perp}}$ is the normalized surface measure on $S(W'^{\perp})$. Now define the compact set
		\begin{displaymath}
			F_{j,1}=\{(w,V):V\in \Gr(d,j), w\in S(V) \}.
		\end{displaymath}
		By the uniqueness of rotation-invariant probability measure on $F_{j,1}$, 
		\begin{equation}\label{eq-invariant}
			\begin{split}
				\int_{\Gr(d,\ell)}\int_{S(W'^\perp)}&F(w,W'^\perp)\dd\sigma_{W'^\perp}(w)\dd\gamma_{d,\ell}(W')\\
				&=\int_{\mathbb{S}^{d-1}}\int_{\Gr_w(d,j)}F(w,V)\dd\gamma^w_{d,j}(V)\dd\sigma_{d-1}(w),
			\end{split}
		\end{equation}
		where $F$ is non-negative and $\gamma^w_{d,j}$ is the rotation-invariant probability measure on
		\[\Gr_w(d,j)=\{V\in \Gr(d,j):w\in S(V)\}.\]
		Take $F(w,V)=f(z+rw)1_{B(W,C_1\theta)}(V^\perp)$ in \eqref{eq-invariant}, then by \eqref{eq-260} we infer
		\begin{equation}\label{eq-ACtheta}
			\begin{split}
				\mathcal{A}_{C_1\theta}(h_z)(W)&=\frac{1}{\gamma_{d,\ell}(B(C_1\theta))}\int_0^\infty r^{j-1}\int_{\mathbb S^{d-1}}f(z+rw)E([w],W^\perp)d\sigma_{d-1}(w)dr\\
				&\sim\frac{1}{\gamma_{d,\ell}(B(C_1\theta))}\int_{\R^d} |u|^{j-d}f(z+u)E([u],W^\perp)du,
			\end{split}
		\end{equation}
		where
		\[E([w],W^\perp)=\gamma^w_{d,j}(\Gr_w(d,j)\cap B(W^\perp,C_1\theta)), \quad w\in\mathbb S^{d-1}.\]
		If $w\in W^\perp$, $W^\perp\in \Gr_w(d,j)\cong \Gr(d-1,j-1)$. Since $d=j+\ell$, $E([w],W^\perp)\sim \theta^{\ell(j-1)}$. Now we show that this is also true when $[w]\in N_\theta(W^\perp)$ (assume $w\in \mathbb S^{d-1}$). Indeed, take $w'\in W^\perp\cap \mathbb S^{d-1}$ such that $|w-w'|\lesssim \theta$, then define
		\begin{displaymath}
			W'=\{w\}\oplus U, \quad \text{where} ~ U=(w')^\perp\cap W^\perp.
		\end{displaymath} 
		Since $W^\perp=\{w'\}\oplus U$, we have $W'\in \Gr_w(d,j)\cap B(W^\perp, C'\theta)$.
		Choose $C_1$ large enough, then there is a small $c>0$ such that
		\begin{displaymath}
		\Gr_w(d,j)\cap B(W',c\theta)\subset \Gr_w(d,j)\cap B(W^\perp, C_1\theta),
		\end{displaymath}
		which implies that
		\begin{equation}\label{eq-j1l}
			E([w],W^\perp)\sim \theta^{\ell(j-1)}, \quad [w]\in N_\theta(W^\perp).
		\end{equation}
		Substituting \eqref{eq-j1l} into \eqref{eq-ACtheta}, we obtain
		\begin{displaymath}
			\mathcal{A}_{C_1\theta}(h_z)(W)\gtrsim \theta^{-\ell(d-l)+\ell(j-1)}\int_{\{u:[u]\in N_{\theta}(W^\perp)\}}f(z+u)|u|^{j-d}du.
		\end{displaymath}
		Since $d=j+\ell$ and by the definition of $\lambda_{z,1}$, this implies
		\begin{displaymath}
			\mathcal{A}_{C_1\theta}(h_z)(W)\gtrsim \theta^{-\ell}\lambda_{z,1}^{\sigma,\ell}(N_\theta(W^\perp)), 
		\end{displaymath}
		which proves \eqref{eq-maximal}.

		We are ready to estimate the left-hand side of \eqref{ambsc-cap}. By using \eqref{ambsc-cap-bp}, change of variable $V=W^\perp$, and \eqref{eq-maximal}, we obtain
		\begin{equation}\label{eq-100}
			\begin{split}
				I_d(\sigma,\theta)
				\lesssim\theta^{\ell v}\int_{\R^d}\int_{\Gr(d,\ell)}h_z(W)^j[\mathcal A_{C_1\theta} (h_z)(W)]^v
				\dd \gamma_{d,\ell}(W)\dd\sigma(z).
			\end{split}
		\end{equation}
		Let $p=j+v$. By H\"older's inequality,
		\begin{equation}\label{eq-101}
			\begin{split}
				\int_{\Gr(d,\ell)}h_z(W)^j
				\bigl(\mathcal A_{C_1\theta} (h_z)(W)\bigr)^v&\le
				\left(\int h_z(W)^p\right)^{j/p}
				\left(\int(\mathcal A_{C_1\theta} (h_z)(W))^p\right)^{v/p}.
			\end{split}
		\end{equation}
		By H\"older's inequality, Fubini theorem and rotation invariance, we also have
		\begin{equation}\label{eq-271}
			\|\mathcal{A}_r(h)\|_{L^p(\Gr(d,\ell))}\leq \|h\|_{L^p(\Gr(d,\ell))}, \quad p\geq1.
		\end{equation}
		Combining \eqref{eq-100}, \eqref{eq-101} and \eqref{eq-271} gives
		\begin{equation}\label{eq-272}
			I_d(\sigma,\theta)\lesssim \theta^{\ell v}\int_{\R^d}\int_{\Gr(d,\ell)}h_z(W)^p\dd \gamma_{d,\ell}(W)\dd\sigma(z).
		\end{equation}
		Finally, for fixed $W\in\Gr(d,\ell)$, using the integral formula
		\[\int_{\R^d}F(z)dz=\int_W\int_{W^\perp}F(y+w)dydw,\]
		we infer
		\[\begin{aligned}
			\int_{\R^d}h_z(W)^p\dd\sigma(z)
			&=\int_W\int_{W^\perp}P_W(f)(y)^pdw f(y+w)\dd y\\
			&=\int_W P_W(f)(y)^p\left(\int_{W^\perp}f(y+w)\dd w\right)\dd y
			=\int_W P_W(f)(y)^{p+1}\dd y.
		\end{aligned}\]
		Since $p+1=j+v+1$, substituting this formula into \eqref{eq-272} gives
		\[I_d(\sigma,\theta)\lesssim \theta^{\ell v}\mathcal P_{p+1,\ell}^{d}(\sigma)=\theta^{\ell v}\mathcal P_{j+v+1,\ell}^{d}(\sigma).\]
		This proves \eqref{ambsc-cap} when $d=j+\ell$.
		
		\medskip
		{\bf Case II: $d>j+\ell$.} 
		For $V\in\Gr(d,j)$, define
		\[\mathcal G(V):=\big\{W\in\Gr(d,j+\ell):|P_W(v)|\ge\tfrac12 |v| \text{ for any } v\in V
		\big\}.\]
		By rotational invariance, $\gamma_{d,j+\ell}(\mathcal G(V))=c_{d,j,\ell}$ is independently of $V$. For $W\in\Gr(d,j+\ell)$, denote the projected measure by
		\[\nu_W:=(P_W)_\#(\sigma).\]
		Fix $V\in\Gr(d,j)$ and $W\in\mathcal G(V)$. We claim that there exists $C>1$ such that
		\begin{equation}\label{eq-110}
			[u]\in N_\theta(V)\Longrightarrow[P_Wu]\in N_{C\theta}(P_WV).
		\end{equation}
		To see this, take any $v_0\in V$ such that
		\[|u-v_0|=\dist(u,V)=|P_{V^\perp}u|\le\theta|u|.\]
		Hence $|v_0|\ge(1-\theta)|u|$. For sufficiently small fixed $\theta$, we infer
		\[|P_Wu|\ge|P_Wv_0|-|P_W(u-v_0)|\ge\frac12|v_0|-\theta|u|\gtrsim|u|.\]
		Then
		\[
		\dist(P_Wu,P_WV)
		\le
		\dist(u,V)
		\le
		\theta|u|
		\lesssim
		\theta|P_Wu|.
		\]
		This implies \eqref{eq-110}. Using \eqref{eq-110} and $|u|^{-\ell}\le|P_Wu|^{-\ell}$, 
		we get
		\begin{equation}\label{eq-111}
			\lambda_{z,1}^{\sigma,\ell}(N_\theta(V))
			\leq
			\lambda_{P_Wz,1}^{\nu_W,\ell}
			\bigl(N_{C\theta}(P_WV)\bigr), \quad W\in\mathcal G(V).
		\end{equation}
		
		Now we estimate $I_d(\sigma,\theta)$. Expanding the definition of $\lambda_{z,j}^{\sigma,\ell}$ and using \eqref{eq-111}, 
		\begin{displaymath}
			\begin{split}
				I_d(\sigma,\theta)&\lesssim \int_{\R^d} \int_{(\R^d)^j} \int 1_{\mathcal{G}(V)}(W)\bigl(\lambda_{P_Wz,1}^{\nu_W,\ell}
				\bigl(N_{C\theta}(P_WV)\bigr)
				\bigr)^v \frac{\prod_{i=1}^j\dd\sigma(x_i)}{|\mathcal{V}_j(z,\mathbf{x})|^\ell} \dd W \dd\sigma(z)\\
				&\lesssim \int_{\Gr(d,j+\ell)} \int_{(\R^d)^j} \int_{\R^d} \bigl(\lambda_{P_Wz,1}^{\nu_W,\ell}
				\bigl(N_{C\theta}(V_W)\bigr)
				\bigr)^v \frac{\prod_{i=1}^j\dd\sigma(x_i)}{|\mathcal{V}_j(P_Wz,P_W\mathbf{x})|^\ell}  \dd\sigma(z)\dd W,
			\end{split}
		\end{displaymath}
		where $\mathbf{x}=(x_1,\cdots,x_j)$, $P_W(\mathbf{x})=(P_Wx_1,\cdots,P_Wx_j)$ and
		\[V=\mathbf{S}_{z,j}(\mathbf{x}), \quad V_W=P_WV=\mathbf S_{P_Wz,j}(P_W\mathbf{x}).\]
		For $W\in\Gr(d,j+\ell)$, since $\nu_W \ll \mathcal{H}^{j+\ell}\big|_W$, $V_W\in\Gr(d,j)$ for $\sigma^{\otimes (j+1)}$-a.e. $(z,\mathbf{x})$.

		Set $z'=P_Wz$ and $y_j=P_Wx_j$ in the above, then
		\begin{displaymath}
			I_d(\sigma,\theta)\lesssim \int_{\Gr(d,j+\ell)} \int_{W^{j+1}} \bigl(\lambda_{z',1}^{\nu_W,\ell}
			\bigl(N_{C\theta}(V_W)\bigr)
			\bigr)^v \frac{\prod_{i=1}^j\dd\nu_W(y_i)\dd\nu_W(z')}{|\mathcal{V}_j(z',\mathbf{y})|^\ell}  \dd\gamma_{d,j+\ell}(W).
		\end{displaymath}
		Let $T_W$ be the isometry taking $W$ into $\R^{j+\ell}$ and $\widetilde{\nu}_W=T_W^{-1}\#(\nu_W)$, then we have
		\begin{displaymath}
			I_d(\sigma,\theta)\lesssim \int_{\Gr(d,j+\ell)} I_{j+\ell}(\widetilde{\nu}_W,C\theta) \dd\gamma_{d,j+\ell}(W).
		\end{displaymath}
		The estimate established in {\bf Case I} now yields 
		\begin{displaymath}
			I_d(\sigma,\theta)\lesssim \theta^{\ell v} \int_{\Gr(d,j+\ell)} \mathcal P_{j+v+1,\ell}^{j+\ell}(\widetilde{\nu}_W) \dd\gamma_{d,j+\ell}(W).
		\end{displaymath}
		Since $T_W$ is an isometry, direct calculation shows that
		\begin{displaymath}
			\mathcal{P}_{j+v+1,\ell}^{j+\ell}(\widetilde{\nu}_W)=\mathcal{P}_{j+v+1,\ell}^{W}({\nu}_W):=\int_{\Gr(W,\ell)} \|P_V\nu_W\|_{L^{j+v+1}(V)}^{j+v+1} \dd \gamma_{W,\ell}(V).
		\end{displaymath}
		Note that if $V\in\Gr(d,\ell)$ with $V\subset W$, we have
		\[P_VP_W=P_V, \quad (P_V)_\#\nu_W=(P_V)_\#\sigma.\]
		Therefore, we conclude that
		\[I_d(\sigma,\theta)\lesssim\int_{\Gr(d,j+\ell)}
		\int_{\Gr(W,\ell)} \|P_V\nu_W\|_{L^{j+v+1}(V)}^{j+v+1} \dd \gamma_{W,\ell}(V)\dd\gamma_{d,j+\ell}(W)
		=
		\mathcal P_{j+v+1,\ell}^{d}(\sigma).
		\]
		This completes the proof of Lemma \ref{ambsc-weighted-cap}.
	\end{proof}

	\subsection{Proof of Theorem \ref{ambsc-positive}}
	
	In the sequel, we use Lemma \ref{ambsc-weighted-cap} to prove Theorem \ref{ambsc-positive}.

	\begin{proof}[Proof of Theorem \ref{ambsc-positive}]
	By considering the smoothing of $\mu$, we may assume that $\mu$ is smooth. 
	
		\medskip
		{\bf Step 1: pointwise angular-cap estimate.}
		
		Write $j=k+1-\ell$. For $V\in\Gr(d,j)$ and $\theta>0$, recall
		\begin{displaymath}
			N_\theta(V)=\{[u]\in\Gr(d,1):|P_{V^\perp}u|\leq \theta |u|\}.
		\end{displaymath}
		We claim that
		\begin{equation}\label{eq-114}
			\lambda_{z,1}^{\mu,\ell}(N_\theta V)\lesssim\min\{\CF\theta^{s-j},\|\mu\|_\infty\theta^{d-j}\}.
		\end{equation}
		Indeed, by definition of $\lambda_{z,1}^{\mu,\ell}$ and dyadic decomposition of the domain,
		\begin{displaymath}
		\lambda_{z,1}^{\mu,\ell}(N_\theta V)=\int_{\{x\in\R^d:[x-z]\in N_\theta(V)\}}\frac{\dd\mu(x)}{|x-z|^\ell}\sim\sum_{r~\text{dyadic}}r^{-\ell}\mu(A_r),
		\end{displaymath}
		where
		\begin{displaymath}
			A_r=\{x: r\leq |x-z|<2r,~[x-z]\in N_\theta (V)\}, \quad r\lesssim1.
		\end{displaymath}
		Since it is clear that
		\begin{displaymath}
			A_r\subset \{x\in\R^d: |P_V(x-z)|\lesssim r,~|P_{V^\perp}(x-z)|\lesssim r\theta\},
		\end{displaymath}
		we can cover $A_r$ with $O(\theta^{-j})$ balls of radius $\sim r\theta$. By Frostman condition of $\mu$, we infer
		\begin{displaymath}
			\lambda_{z,1}^{\mu,\ell}(N_\theta V)\lesssim C_F\sum_{r~\text{dyadic}}r^{-\ell}\theta^{-j} (r\theta)^s\lesssim C_F\theta^{s-j},
		\end{displaymath}
		recalling that $\ell\leq k<s$. On the other hand, the Lebesgue measure 
		\begin{displaymath}
			|A_r|\lesssim r^{j}(r\theta)^{d-j}=r^d\theta^{d-j},
		\end{displaymath}
		which implies
		\begin{displaymath}
			\lambda_{z,1}^{\mu,\ell}(N_\theta V)\lesssim \|\mu\|_\infty\sum_r r^{-\ell}|A_r|\lesssim \|\mu\|_\infty \theta^{d-j}.
		\end{displaymath}
		Combining the two estimates gives \eqref{eq-114}.

		\medskip
		{\bf Step 2: getting a higher-to-lower diagonal estimate.}
		
		Let $n=k+3-\ell=j+2$, which is the first number in \eqref{ambsc-threshold}. Take $u\in (n-1,n)$, then
		\[v=u-(n-1)\in(0,1), \quad (n-u)+v=1.\]
		Since $j+1+\ell=k+2\leq d$, by the formula \eqref{eq-lem4.7},
		\begin{displaymath}
			\begin{split}
				\mathcal P_{n,\ell}^{d}(\mu)&=c_{d,n,\ell}\int_{\R^d}\int_{(\R^d)^{j+1}}\frac{\prod_{i=1}^{j+1}\dd \mu(x_i) }{\left|\mathcal{V}_{j+1}(z,\mathbf{x})\right|^\ell}\dd\mu(z)\\
				&=c_{d,n,\ell}\int_{\R^d}\int_{(\R^d)^j}\frac{\prod_{i=1}^{j}\dd \mu(y_i) }{\left|\mathcal{V}_j(z,\mathbf{y})\right|^\ell}\int_{\R^d}\frac{\dd\mu(x)}{|P_{V_\mathbf{y}^\perp}(x-z)|^\ell}\dd\mu(z),
			\end{split}
		\end{displaymath}
		where we write $V_\mathbf{y}=\spanop(y_1-z,\cdots,y_j-z)$. To proceed, we decompose the domain of $x$ into dyadic angular shell
		\begin{displaymath}
			B_\theta(V_\mathbf{y})=\{x\in\R^d: \theta/2|x-z|\leq |P_{V_\mathbf{y}^\perp}(x-z)|<\theta|x-z|\}.
		\end{displaymath}
		Recalling the definition of $\lambda_{z,j}^{\mu,\ell}$, we infer (same as Remark \ref{rmk22} (ii))
		\begin{equation}\label{eq-116}
			\begin{split}
				\mathcal P_{n,\ell}^{d}(\mu)&\lesssim \sum_{\theta~\text{dyadic}} \theta^{-\ell}\int_{\R^d}\int_{(\R^d)^j}\frac{\prod_{i=1}^{j}\dd \mu(y_i) }{\left|\mathcal{V}_j(z,\mathbf{y})\right|^\ell}\int_{B_\theta(V_\mathbf{y})}\frac{\dd\mu(x)}{|x-z|^\ell}\dd\mu(z)\\
				&\leq \sum_{\theta~\text{dyadic}} \theta^{-\ell}\int_{\R^d}\int_{\Gr(d,j)}\lambda_{z,1}^{\mu,\ell}(N_\theta(V))\dd\lambda_{z,j}^{\mu,\ell}(V)\dd\mu(z).
			\end{split}
		\end{equation}
		Since $n-u+v=1$ and $u=j+v+1$, applying both \eqref{eq-114} and Lemma~\ref{ambsc-weighted-cap} gives
		\begin{equation}\label{eq-117}
			\begin{split}
				\mathcal P_{n,\ell}^{d}(\mu)&\lesssim\CF^{n-u}\mathcal P^d_{u,\ell}(\mu)
				\sum_{\theta\ {\rm dyadic}}\left(\min\big\{\theta^{s-j-\ell},\frac{\|\mu\|_\infty}{C_F}\theta^{d-j-\ell}\big\}\right)^{n-u}\\
				&\lesssim\CF^{n-u}\mathcal P^d_{u,\ell}(\mu) \max\bigg\{1,\Big(\frac{\|\mu\|_\infty}{C_F}\Big)^{\tfrac{(1-\alpha)(n-u)}{d-s}}\bigg\}.
			\end{split}
		\end{equation}

		{\bf Step 3: completing the diagonal estimate via bootstrap. }
		
		Write $X=\mathcal P^d_{u,\ell}(\mu)^{1/u}$ and $K=(\|\mu\|\CF^{u-1})^{1/u}$, where we take $u$ so that
		\begin{displaymath}
			n-1< u<M_\ell=\min\left\{n,\,1+\frac{j}{1-\alpha}\right\}.
		\end{displaymath}
		Note that such $u$ exists since $1+j/(1-\alpha)>j+1=n-1$. Our remaining task is to prove
		\begin{equation}\label{eq-118}
			X\lesssim K+K^{1-a}X^a,\quad \text{where } a=(u-2)/(n-2)<1.
		\end{equation}
		Choose a radial probability kernel $0\leq\phi\in C_c^\infty(\R^d)$ and an integer $N$ with $4N>s-\ell$. Define a signed approximate identity by
		\[\widehat\Phi(\xi)=1-(1-\widehat\phi(\xi))^{N},\quad
		\Phi=\sum_{m=1}^N(-1)^{m+1}\binom Nm\phi^{*m}.
		\]
		Here $\phi^{*m}$ is the $m$-fold self convolution. In particular, we also have
		\begin{displaymath}
			\int \Phi=1 \quad \text{and} \quad \widehat{\Phi}(\xi)=1+O(|\xi|^{2N}) ~\text{as }~|\xi|\to 0.
		\end{displaymath}
		Then we can write $\mu=g_0+\sum_i g_i$, where
		\[g_0=\mu\ast\Phi_1, \quad g_i=\mu\ast\Phi_{2^{-i}}-\mu\ast\Phi_{2^{-i+1}},~ i\geq1.\]
		Each $g_i$ is a finite linear combination of smooth and $s$-Frostman measures $\mu\ast \phi_i^{\ast m}$, where $\phi_i^{\ast m}(x)=2^{id}\phi^{\ast m}(2^ix)$. By \eqref{eq-117} and Young's convolution inequality,
		\[\begin{split}\mathcal{P}^d_{n,\ell}(\mu\ast \phi_i^{\ast m})&\lesssim\CF^{n-u}\mathcal P^d_{u,\ell}(\mu\ast \phi_i^{\ast m}) \max\bigg\{1,\Big(\frac{\|\mu\ast \phi_i^{\ast m}\|_\infty}{C_F}\Big)^{\tfrac{(1-\alpha)(n-u)}{d-s}}\bigg\}\\
			&\lesssim \CF^{n-u} X^u2^{i(1-\alpha)(n-u)},\end{split}\]
		where we use $\|\mu\ast \phi_i^{\ast m}\|_\infty\lesssim C_F2^{i(d-s)}$. This implies our first estimate
		\begin{equation}\label{eq-121}
			\mathcal{P}^d_{n,\ell}(g_i)\lesssim \CF^{n-u} X^u2^{i(1-\alpha)(n-u)}.
		\end{equation}
		On the other hand, we have from \eqref{eq:fourier-slice} that
		\begin{equation*}
			\mathcal P^d_{2,\ell}(g_i)\sim\int|\widehat g_i(\xi)|^2|\xi|^{\ell-d}=\int_{|\xi|\le2^i}|\widehat g_i(\xi)|^2|\xi|^{\ell-d}+\int_{|\xi|> 2^i}|\widehat g_i(\xi)|^2|\xi|^{\ell-d}.
		\end{equation*}
		Write $\psi_i=\widehat{\Phi}_{2^{-i}}-\widehat{\Phi}_{2^{-i+1}}$. For the first integral,  we decompose the frequency and use
		\[|\psi_i(\xi)|\lesssim (2^{-i}|\xi|)^{2N}, \quad 4N>s-\ell.\]
		For the second integral, we also decompose the frequency, then use $|{\psi}|\lesssim1$ and $s>\ell$. Both integrals give the estimate
		\begin{equation}\label{eq-122}
			\mathcal P^d_{2,\ell}(g_i)\lesssim \|\mu\|\CF2^{-i(s-\ell)}.
		\end{equation}
		Finally, interpolation of \eqref{eq-121} and \eqref{eq-122} gives
		\begin{equation}\label{eq-280}
			\mathcal P^d_{u,\ell}(g_i)^{1/u}\lesssim K^{(n-u)/(n-2)}X^{(u-2)/(n-2)}2^{-iM_\ell(u)},
		\end{equation}
		where
		\[M_\ell(u)=\frac{(n-u)[s-\ell-(1-\alpha)(u-2)]}{u(n-2)}.\]
		Since $s-\ell=j+\alpha-1$, positivity of this exponent is precisely $u<1+j/(1-\alpha)$. For $g_0$, we infer by Young's convolution inequality
		\begin{equation}\label{eq-123}
			\mathcal{P}^d_{u,\ell}(g_0)^{1/u}\leq \bigg(\int \|P_V(\mu)\|^u_{L^1(V)}\|P_V(\Phi_1)\|^u_{L^u(V)}\bigg)^{1/u}
			\lesssim \|\mu\|\lesssim K.
		\end{equation}
		Using Minkowski inequality, summing \eqref{eq-280} over all $i\geq1$ and \eqref{eq-123} gives
		\[X\lesssim K+K^{1-a}X^a,  \quad a=(u-2)/(n-2)<1.\] 
		This implies $X\lesssim K$. Interpolation with the mass identity $\mathcal P^d_{1,\ell}(\mu)=\|\mu\|$ proves \eqref{ambsc-positive-estimate}.
		
	\end{proof}

	\section{Lower case $s\in (1,2]$}\label{sec:lifting}
	This section aims to establish the sufficiency of {\bf Condition (i)} in Theorem \ref{thm-main2}. 
	Our main tools for this case are Theorem \ref{ambsc-positive} and the following lemma. Before the statement, we refer the reader to Definition \ref{def:angular-cells} and Definition \ref{def:angularmeasure}.

	\begin{lemma}[Angular-cell estimate]\label{lem:angular-cell-moments}
		Let $r\ge1$ and $\theta\in (0,1]$. Let $\mathcal Q_\theta$ be the angular partition of $\Gr(3,1)$ at scale $\theta$. Let $\sigma$ be any positive smooth measure on $\R^3$ with compactly support. 
		Then
		\begin{equation}\label{eq:angular-cell-moments}
			\int\sum_{Q\in\mathcal Q_\theta}\lambda_{z,1}^{\sigma,1}(Q)^r\dd\sigma(z)\lesssim_{d,r}\theta^{r-1}\mathcal P^3_{r+1,1}(\sigma).
		\end{equation}
		Here $\lambda_{z,1}^{\sigma,1}$ is a special case of the measures in Definition \ref{def:angularmeasure} when $(j,\ell)=(1,1)$.
	\end{lemma}
	
	\begin{proof}
		We first assume \(0<\theta\le\theta_0:=1/8\). For simplicity, we write $\lambda_{\sigma,z}=\lambda_{z,1}^{\sigma,1}$.
		
		\medskip
		\noindent\textbf{Step 1: reduction to planar angular measures.}
		For each $H\in G(3,2)$, define
		\[\mathcal Q_\theta(H)=\{Q\in\mathcal Q_\theta:|P_H\omega_Q|\ge1/2\}.\]
		Here $\omega_Q\in \mathbb{S}^2$ and $[\omega_Q]$ is the center of $Q$. Moreover, for each fixed cell $Q$, write
		\[\mathbf H_Q=\{H\in G(3,2):|P_H\omega_Q|\ge1/2\}.\]
		By \cite[Lemma 3.11]{MattilaBook}, $\gamma_{3,2}(\mathcal{H}_Q)=c>0$. 
		Consider the map
		\[F_H:G(3,1)\setminus H^\perp\longrightarrow G(H,1),\quad F_H([\omega])
		=[P_H\omega].\]
		Since $|P_H\omega|\ge1/4$ for all $[\omega]\in Q$, $F_H$ is uniformly Lipschitz on $Q$. Hence
		\begin{equation}\label{am:image-diameter}
			\diam F_H(Q)\le C\theta, \quad Q\in\mathcal Q_\theta(H).
		\end{equation}
		Fix $H\in\Gr(3,2)$, $z\in\R^3$ and write
		\[\nu_H=(P_H)_\#\sigma=\rho_H\dd \mathcal H_H^2,\quad a=P_Hz.\]
		Write $\eta_{H,a}:=\lambda_{a,1}^{\nu_H,1}$ (Definition \ref{def:angularmeasure}), which is a measure on $\Gr(H,1)$ defined by
		\begin{equation}\label{eq-288}
			\eta_{H,a}(\mathcal{L})=\int_{H\setminus\{a\}}
			\mathbf 1_{\mathcal{L}}\bigl(\operatorname{span}(v-a)\bigr)\frac{\dd\nu_H(v)}{|v-a|}, \quad \mathcal{L}\subset \Gr(H,1).\end{equation}
		The exceptional set $\{x:P_Hx=a\}=z+H^{\perp}$ has
		$\sigma$-measure zero, so 
		$\lambda_{\sigma,z}(H^\perp)=0$
		and $F_H$ may be extended arbitrarily to
		$H^\perp$ when defining the pushforward $F_H(\lambda_{\sigma,z})$.
		For every Borel $\mathcal{L}\subset G(H,1)$, since projection does not increase distance,
		\begin{equation}\label{eq-130}
				(F_H)_\#\lambda_{\sigma,z}(\mathcal{L})\leq\eta_{H,a}(\mathcal{L}).
		\end{equation}

		For $[e]\in \Gr(H,1)$ with $|e|=1$, define a function
		\begin{equation}\label{am:def-g}
			g_{H,a}([e])=\int_{\mathbb R}\rho_H(a+te)\dd t.
		\end{equation}
		We aim to identify the density of $\eta_{H,a}$. Choose an orthonormal
		basis of $H$, write $e_\varphi=(\cos\varphi,\sin\varphi)$ in
		that basis, and use the coordinate
		\[v=a+t e_\varphi,\qquad t\in\mathbb R,\quad 0\le\varphi<\pi.\]
		The area factor is $|t|\dd t\dd \varphi$, so the factor
		$|v-a|^{-1}=|t|^{-1}$ in \eqref{eq-288} cancels the Jacobian. Since
		$d\gamma_{H,1}=\Psi_\#(d\varphi/\pi)$, where $\Psi:[0,\pi)\mapsto \Gr(H,1)$ and $\Psi(\varphi)=[e_\varphi]$, we obtain
		\begin{equation}\label{am:angular-density}
			\eta_{H,a}(\mathcal{L})
			=\int_0^\pi
			\mathbf 1_\mathcal{L}([e_\varphi])
			g_{H,a}([e_\varphi])\dd \varphi
			=\pi\int_\mathcal{L} g_{H,a}([e])\dd \gamma_{H,1}([e]).
		\end{equation}
		This means that $\pi g_{H,a}$ is the density of $\eta_{H,a}$ with respect to $\gamma_{H,1}$.

		\medskip
		\noindent\textbf{Step 2: getting the angular-cell estimate.}
		Identify $\Gr(H,1)$ with $\R/\pi\Z$ through the map $\varphi\mapsto [e_\varphi]$. Now we partition $[0,\pi)$ into $N_\theta\sim \theta^{-1}$ disjoint intervals of length $\sim\theta$, and denote their images in $\Gr(H,1)$ by $\mathcal I_\theta(H)$.
		Hence
		$\gamma_{H,1}(\mathcal{L})\lesssim\theta$ for any $\mathcal{L}\in \mathcal I_\theta(H)$.
		By \eqref{am:image-diameter}, each $F_H(Q)$, with
		$Q\in\mathcal Q_\theta(H)$, meets $O(1)$ elements in $\mathcal I_\theta(H)$.
		
		For $Q\in\mathcal Q_\theta(H)$ and $\mathcal{L}\in\mathcal I_\theta(H)$, put
		\[m_{Q,\mathcal{L}}=\lambda_{\sigma,z}\bigl(Q\cap F_H^{-1}(\mathcal{L})\bigr).\]
		For each $Q$, at most $O(1)$ many $m_{Q,\mathcal{L}}$ are nonzero and note that
		$\lambda_{\sigma,z}(Q)=\sum_\mathcal{L} m_{Q,\mathcal{L}}$.
		Moreover, for each $\mathcal{L}$, disjointness of the cells in $\mathcal{Q}_\theta$ and \eqref{eq-130} give
		\[\sum_{Q\in\mathcal Q_\theta(H)}m_{Q,\mathcal{L}}
		\le (F_H)_\#\lambda_{\sigma,z}(\mathcal{L})
		\le\eta_{H,a}(\mathcal{L}).\]
		Therefore, using H\"older's inequality and $r\ge1$,
		\begin{equation}\label{eq-131}
			\sum_{Q\in\mathcal Q_\theta(H)}\lambda_{\sigma,z}(Q)^r
			\lesssim \sum_\mathcal{L}\sum_{Q\in\mathcal Q_\theta(H)}m_{Q,\mathcal{L}}^r
			\lesssim \sum_\mathcal{L}
			\bigg(\sum_{Q\in\mathcal Q_\theta(H)}m_{Q,\mathcal{L}}\bigg)^r
			\lesssim \sum_\mathcal{L}\eta_{H,a}(\mathcal{L})^r.
		\end{equation}
		By \eqref{am:angular-density} and H\"older's inequality, we infer
		\[
		\eta_{H,a}(\mathcal{L})^r
		\le\pi^r\gamma_{H,1}(\mathcal{L})^{r-1}
		\int_\mathcal{L} g_{H,a}(L)^r\dd \gamma_{H,1}(L)
		\lesssim_r\theta^{r-1}
		\int_\mathcal{L} g_{H,a}(L)^r\dd \gamma_{H,1}(L).
		\]
		Summing over the disjoint line set $\mathcal{L}$ in \eqref{eq-131},
		we conclude that
		\begin{equation}\label{am:fixed-H-z}
			\sum_{Q\in\mathcal Q_\theta(H)}\lambda_{\sigma,z}(Q)^r
			\lesssim_r\theta^{r-1}
			\int_{G(H,1)}g_{H,P_Hz}(L)^r\dd \gamma_{H,1}(L).
		\end{equation}
		
		To proceed, for $[e]\in G(H,1)$ with $|e|=1$, let $L=H\cap e^\perp$.
		The map $e\mapsto L$ is a rotation by a right angle
		in $H$. Write $(P_L)_\#\sigma=h_L\dd \mathcal H_L^1$.
		Because $L\subset H$, we have $P_LP_H=P_L$. Consequently,
		\begin{equation}\label{eq-885}(P_L)_\#\nu_H=(P_L)_\#(P_H)_\#\sigma=(P_L)_\#\sigma=h_L\dd \mathcal H_L^1.\end{equation}
		Recall $\nu_H=\rho_H\dd\mathcal{H}^2_H$, hence we have
		\[h_L(x)=\int_{H\cap L^\perp} \rho_H(x+y)\dd \mathcal{H}^1(y), \quad x\in L.\]
		The fiber of $P_L:H\to L$ containing $a$ is $P_L^{-1}(P_L(a))=a+\mathbb R e$.
		It follows that
		\begin{equation}\label{eq-134}
			h_L(P_La)=\int_{P_L^{-1}(P_L(a))}\rho_H(v)\dd \mathcal{H}^1(v)
			=\int_{\R}\rho_H(a+te)dt=g_{H,a}([e]).
		\end{equation}
		Now applying \eqref{eq-134} gives
		\begin{equation}\label{eq-133}
			\begin{split}
				\int_H g_{H,a}([e])^r\dd \nu_H(a)
				&=\int_H h_L(P_La)^r\dd \nu_H(a)
				=\int_L h_L(u)^r\dd \bigl((P_L)_\#\nu_H\bigr)(u) \\
				&=\int_L h_L(u)^{r+1}\dd \mathcal H_L^1(u), \quad \text{where }  L=H\cap e^\perp.
			\end{split}
		\end{equation}
		The extra factor $h_L$ comes from \eqref{eq-885}.
		Integrate \eqref{am:fixed-H-z} with respect to $\dd\sigma(z)$, then using $\nu_H=(P_H)_\#\sigma$, the fact that $[e]\mapsto H\cap e^\perp$ preserves the Haar
		measure on $\Gr(H,1)$ and finally \eqref{eq-133} yield
		\begin{equation}\label{eq-135}
			\int_{\R^3}\sum_{Q\in\mathcal Q_\theta(H)}
			\lambda_{\sigma,z}(Q)^r\dd \sigma(z)
			\lesssim_r\theta^{r-1}\int_{G(H,1)}\int_L h_L(u)^{r+1}\,
			d\mathcal H_L^1(u)\dd \gamma_{H,1}(L).
		\end{equation}
		Since
		$\lambda_{\sigma,z}(Q)$ is independent of $H$, Fubini's theorem
		and $\gamma_{3,2}(\mathcal{H}_Q)=c$ give
		\begin{align}
			&\int_{G(3,2)}\int_{\mathbb R^3}
			\sum_{Q\in\mathcal Q_\theta(H)}
			\lambda_{\sigma,z}(Q)^r\dd\sigma(z)\dd\gamma_{3,2}(H)
			\notag\\
			&=\sum_{Q\in\mathcal Q_\theta}
			\left(\int_{G(3,2)}
			\mathbf 1_{\mathbf H_Q}(H)\dd\gamma_{3,2}(H)\right)
			\left(\int_{\mathbb R^3}
			\lambda_{\sigma,z}(Q)^r\dd\sigma(z)\right)
			\notag\\
			&=c\int_{\mathbb R^3}
			\sum_{Q\in\mathcal Q_\theta}
			\lambda_{\sigma,z}(Q)^r\dd\sigma(z).
			\label{am:average-left}
		\end{align}
		Averaging \eqref{eq-135}, using Lemma \ref{lem:invariant-flag} and \eqref{am:average-left}, we find
		\[\int_{\mathbb R^3}
		\sum_{Q\in\mathcal Q_\theta}
		\lambda_{\sigma,z}(Q)^r\dd\sigma(z)
		\lesssim_r\theta^{r-1}\mathcal P_{r+1,1}^3(\sigma).\]
		This proves \eqref{eq:angular-cell-moments} for $0<\theta\le\theta_0$.

		Finally, we consider large scale $\theta\in (\theta_0,1]$. Write
		$\mathcal Q_{\theta_0}=\{R_1,\ldots,R_{N_0}\}$, then
		\begin{equation}\label{eq-136}
			\sum_{Q\in\mathcal Q_\theta}\lambda_{\sigma,z}(Q)^r\le \lambda_{\sigma,z}(G(3,1))^r
			=\left(\sum_{j=1}^{N_0}\lambda_{\sigma,z}(R_j)\right)^r\le N_0^{r-1}\sum_{j=1}^{N_0}\lambda_{\sigma,z}(R_j)^r.
		\end{equation}
		Integrating and using the estimate already proved at scale $\theta_0$,
		we obtain
		\[
		\int_{\mathbb R^3}\sum_{Q\in\mathcal Q_\theta}
		\lambda_{\sigma,z}(Q)^r\dd\sigma(z)
		\lesssim_r N_0^{r-1}\theta_0^{r-1}\mathcal P_{r+1,1}^3(\sigma)
		\lesssim_r\theta^{r-1}\mathcal P_{r+1,1}^3(\sigma).
		\]
		This completes the proof of Lemma \ref{lem:angular-cell-moments}.
	\end{proof}

	\subsection{The three-dimensional base case} \label{subsec4.1}
	
	We reduce the mixed-norm estimates in $\R^3$ to Liu's planar
	mixed-norm estimate \cite[Proposition 10.1]{LiLiu24} by projecting $\mu$ onto two-dimensional
	planes. Namely, for $H\in\Gr(3,2)$, let $\nu_H=(P_H)_\#\mu$.
	Although $\mu$ is $s$-Frostman, its projections $\nu_H$ need not satisfy a $t$-Frostman bound uniformly in $H$ for $1<t<s$. Therefore, we cannot directly apply Liu's estimate and average over $H$.
	Instead, we first establish an
	averaged estimate for the Riesz potentials of
	$\nu_H$ by combining Lemma~\ref{lem:angular-cell-moments}
	with Theorem~\ref{ambsc-positive}.
	We then decompose $\nu_H$ according to its potential
	levels. Each piece has a controlled Frostman
	constant, then applying Liu's estimate to these pieces
	and summing their contributions completes the argument.
	
	For any positive finite measure $\nu$ on $H$, recall that the $t$-potential is defined by
	\[U_t\nu(a)=\int_H|a-v|^{-t}\dd\nu(v),\quad a\in H.\]

	\begin{lemma}[Projected potential estimates]\label{lem:planar-projected-potentials}
		Let $1<s<2$, and let $\mu\in \mathbb{M}_s(\R^3)$ with constant $\CF>0$ and support in a fixed ball of~ $\R^3$. Let
		\[u_*(s)=\min\Big\{3,\frac{3-s}{2-s}\Big\}\quad \text{and}\quad \nu_H=(P_H)_\#\mu,~~H\in\Gr(3,2).\]
		If $1<t<s$ and $1<r<\min\{u_*(s)-1,1/(t-1)\}$, 
		then
		\begin{equation}\label{eq-137}
			\int_{\Gr(3,2)}\int(U_t\nu_H(a))^r\dd\nu_H(a)\dd \gamma_{3,2}(H)
			\lesssim_{s,t,r}\|\mu\|\CF^r.
		\end{equation}
	\end{lemma}
	
	\begin{proof}
		Up to regularization, we may assume that $\mu$ is smooth. For fixed $z\in\R^3$, recall the weighted angular measure in Definition \ref{def:angularmeasure}
		\[\lambda_{z,t}^\mu(\mathcal{L}):=\lambda^{\mu,t}_{z,1}(\mathcal{L})=\int 1_\mathcal{L}(\spanop(w-z))|w-z|^{-t}\dd\mu(w), \quad \mathcal{L}\subset \Gr(3,1).\]
		For $0<R\le1$, we also write
		\[\lambda_{z,t}^{(R)}(\mathcal L):=\int_{R/2<|w-z|\le R}
		\mathbf1_{\mathcal L}(\spanop(w-z))|w-z|^{-t}\dd\mu(w).\]
		
		\medskip
		\noindent\textbf{Step 1: estimating the interal of a weighted angular sum.}
		Let $\mathcal{Q}_\theta$ be the decomposition of $\Gr(3,1)$ at scale $\theta$ in Definition \ref{def:angular-cells}. 
		We claim that, for every $0<\theta\le1$,
		\begin{equation}\label{eq:weighted-angular}
			\int\sum_{Q\in\mathcal Q_\theta}
			\lambda^{\mu}_{z,t}(Q)^r\dd\mu(z)
			\lesssim \|\mu\|C_F^r \theta^{r-1}.
		\end{equation}
		For any $p\in\mathcal{D}_R(\R^3)$, 
		choose a smooth cutoff $\chi_p$ such that $1_{3p}\leq \chi_p\leq 1_{5p}$. 
		Set $\mu_p=\chi_p\mu$.
		If $z\in p$ and $|w-z|\le R$, then $w\in3p$; hence
		\[\lambda^{(R)}_{z,t}(Q)\lesssim_t R^{1-t}\lambda^{\mu_p}_{z,1}(Q).\]
		Let $a_p$ be the center of $p$, set $T_p(\cdot)=(\cdot-a_p)/R$, and define
		$\widetilde\mu_p=R^{-s}(T_p)_\#\mu_p$.
		Then $\widetilde\mu_p$ has fixed bounded support with $s$-Frostman constant
		$O(C_F)$, and mass $R^{-s}\|{\mu_p}\|$.
		Consequently, Lemma~\ref{lem:angular-cell-moments} apllied to $\widetilde{\mu}_p$ and
		Theorem~\ref{ambsc-positive} at exponent $r+1<u_*(s)$ give
		\begin{equation*}\label{eq-140}
			\begin{split}
				\int_p\sum_Q\lambda^{(R)}_{z,t}(Q)^r\dd\mu(z)
				&\lesssim R^{r(1-t)+r(s-1)+s}
				\int\sum_Q\lambda^{\widetilde\mu_p}_{\zeta,1}(Q)^r\dd\widetilde\mu_p(\zeta)\\
				&\lesssim R^{r(s-t)+s}\theta^{r-1}
				\mathcal{P}^3_{r+1,1}(\widetilde\mu_p)\lesssim C_F^r\theta^{r-1}R^{r(s-t)}\|{\mu_p}\|.
			\end{split}
		\end{equation*}
		The enlarged cubes $5p$ have bounded overlap, so
		$\sum_p\|{\mu_p}\|\lesssim \|\mu\|$.
		After summing in $p$, we take the $r$-th root and apply Minkowski's inequality
		in $L^r(d\mu(z);\ell^r(\mathcal Q_\theta))$ over dyadic $R$.
		Since $t<s$, this proves \eqref{eq:weighted-angular}.
		
		\medskip
		\noindent\textbf{Step 2: getting the averged potential estimate.}
		Let $[v]=H^\perp\in G(3,1)$ be the normal line to $H\in\Gr(3,2)$.
		For $w\ne z$,
		\[
		|P_H(w-z)|
		=|w-z|\sin \angle([w-z],[v]).
		\]
		Therefore, by the definition of $\lambda^\mu_{z,t}$,
		\begin{equation}\label{eq:potential-angular-kernel}
			U_t\nu_H(P_Hz)
			=\int_{G(3,1)}
			(\sin \angle(\ell,[v]))^{-t}\dd\lambda^\mu_{z,t}(\ell).
		\end{equation}
		Let $B_{d_\mathrm{ang}}([v],\theta)$ be the ball with center $[v]$
		and radius $\theta$ in $(\Gr(3,1),d_{\mathrm{ang}})$. It meets a bounded number of cells in
		$\mathcal Q_\theta$. For a fixed cell $Q$, the set of centers $[v]$ for which $Q$
		meets $B_{d_\mathrm{ang}}([v],\theta)$ has $\gamma_{3,1}$-measure
		$O(\theta^2)$.
		Using \eqref{eq:weighted-angular}, we obtain
		\begin{equation}\label{eq-141}
			\begin{split}
				\int_{G(3,1)}\int
				\lambda^\mu_{z,t}(B_{d_\mathrm{ang}}([v],\theta))^r\dd\mu(z)\dd\gamma_{3,1}([v])\lesssim
				\theta^2\int\sum_Q\lambda^\mu_{z,t}(Q)^r\dd\mu(z)\lesssim C_F^r \|\mu\|\theta^{r+1}.
			\end{split}
		\end{equation}
		We decompose the kernel in \eqref{eq:potential-angular-kernel} according to $\sin \angle(\ell,[v])$ and write
		\[U_t\nu_H(P_Hz)\lesssim\sum_{\theta \text{ dyadic}}\theta^{-t}\lambda_{z,t}^\mu(B_{d_{\mathrm{ang}}}([v],\theta)), \quad [v]=H^\perp.\]
		Note that the map $H\mapsto H^\perp$ takes $\gamma_{3,2}$ to
		$\gamma_{3,1}$, by rotation invariance. Finally, applying Minkowski's inequality and
		\eqref{eq-141} gives
		\[
		\|{U_t\nu_H(P_Hz)}\|_{L^r(\dd\mu(z),\dd\gamma_{3,2}(H))}
		\lesssim C_F\|\mu\|^{1/r}
		\sum_{\theta}\theta^{1+1/r-t}.
		\]
		The series converges because $r<1/(t-1)$ and 
		proves \eqref{eq-137}.
		
	\end{proof}

	The following lemma identifies partial finite $(p,q)$-ranges in $\R^3$.
	
	\begin{lemma}\label{lem:potential-level-lifting}
		Let $1<s<2$, $c=2-s$, and let $\mu\in\mathbb{M}_s(\R^3)$ with constant $\CF$ and support
		in a fixed ball of $\R^3$.
		For $2<q\le p<\infty$, write $x=1/p$ and $y=1/q$. If
		\begin{equation}\label{eq-143}
			x+cy>c\quad \text{and} \quad x+2y>1,
		\end{equation}
		then the uniform estimate holds
		\begin{equation}\label{eq-142}
			\mathcal M_{p,q}^{3,1}(\mu)^q\lesssim_{s,p,q}\|\mu\|\CF^{q-1}.
		\end{equation}
	\end{lemma}
	
	\begin{proof}
		Since $x\le y$, condition \eqref{eq-143} implies
		\[q<\min\{3,1+1/c\}=u_*(s).\] 
		Set $t_0=2-x/(1-y)$.
		The two strict inequalities in \eqref{eq-143} also give respectively $t_0<s$ and
		$t_0<1/(1-y)=q/(q-1)$. Take $(t,r)$ such that
		\[\max\{1,t_0\}<t<\min\{s,q/(q-1)\} \text{ and } q-1<r<\min\{u_*(s)-1,1/(t-1)\}.\]
		The lower bound $t>t_0$ is exactly
		$1/p+(2-t)/q>2-t$.
		
		For $H\in\Gr(3,2)$, write $\nu_H=(P_H)_\#\mu$ and restrict it
		to the sets
		\[E_{H,0}=\{U_t\nu_H\le\CF\}, \quad 
		E_{H,j}=\{2^{j-1}\CF<U_t\nu_H\le2^j\CF\},~~ j\ge1.
		\]
		Denote these restrictions by $\nu_{H,j}$.
		Using Markov inequality and Lemma~\ref{lem:planar-projected-potentials} if $j\geq1$,
		\begin{equation}\label{eq-145}
			\int \|\nu_{H,0}\|\dd \gamma_{3,2}(H)\le \|\mu\|, \quad 
			\int \|\nu_{H,j}\|\dd \gamma_{3,2}(H)\lesssim \|\mu\|2^{-jr},~~j\ge1.
		\end{equation} 
		Moreover, for any ball $B(a_0,\rho)$, choose
		$a\in E_{H,j}\cap B(a_0,\rho)$ (assuming non-empty), then
		\[\nu_{H,j}(B(a_0,\rho))\le\nu_H(B(a,2\rho))\le(2\rho)^tU_t\nu_H(a)
		\le2^t2^j\CF\rho^t.\]
		For any measure $\eta\in\mathbb M(\R^3)$ and $H\in\Gr(3,2)$, recall \eqref{eq-linearspacenorm} for the notation $\mathcal M_{p,q}^{H,1}(\eta)$. 
		Since $1/p+(2-t)/q>2-t$ by our choice, we can choose $\beta<t$ close to $t$ such that
		\[\tau:=2+(q-2)(2-\beta)-\frac{q}{p}<t.\]
		By Lemma \ref{lem:isometry}, then using Liu's mixed-norm estimate \cite[Proposition 10.1]{LiLiu24} gives
		\begin{equation}\label{eq-144}
			\mathcal M_{p,q}^{H,1}(\nu_{H,j})^q\lesssim (2^jC_F)^{q-1}\|\nu_{H,j}\|.
		\end{equation}
		Therefore, using \eqref{eq-144} and \eqref{eq-145} yields
		\begin{equation}\label{eq-147}
			\int\mathcal M_{p,q}^{H,1}(\nu_{H,j})^q\dd \gamma_{3,2}(H)\lesssim \CF^{q-1}\int 2^{j(q-1)}\|\nu_{H,j}\|\dd\gamma_{3,2}(H)
			\lesssim \|\mu\|\CF^{q-1}2^{-j(r-q+1)}.
		\end{equation}
		For each $j$, the estimate above implies that for almost every $L\subset H$, the measure $(P_L)_\#(\nu_{H,j})$ has a nonnegative $L^p$-density $g_{H,L,j}$. For each large integer $n_0$, write \[g_{H,L}^{n_0}=\sum_{j=0}^{n_0}g_{H,L,j}. \]
		By applying Minkowski's ineuality twice and then using \eqref{eq-147}, we obtain
		\[\begin{split}
			\left(\int_{\Gr(3,2)} \int_{\Gr(H,1)}\|g_{H,L}^{n_0}\|_{L^p(L)}^q \right)^{1/q}&\leq \sum_{j=0}^{n_0} \left(\int\mathcal M_{p,q}^{H,1}(\nu_{H,j})^q\dd \gamma_{3,2}(H)\right)^{1/q}\\
			&\lesssim \|\mu\|^{1/q}\CF^{1-1/q}\sum_{j\ge0}2^{-j(r-q+1)/q}
			\lesssim \|\mu\|^{1/q}\CF^{1-1/q},
		\end{split}\]
		where we use $r>q-1$. Moreover, Lemma \ref{lem:planar-projected-potentials} ensures that
		$U_t\nu_H<\infty$ for $\nu_H$ a.e. $a\in\R^3$ and for $\gamma_{3,2}$ a.e. $H\in\operatorname{Gr}(3,2)$.
		Since the sets $E_{H,j}$ partition the set
		where $U_t\nu_H$ is finite, we obtain 
		\[\nu_H=\sum_{j\geq0}\nu_{H,j}, \quad \gamma_{3,2}~~a.e.~H\in\Gr(3,2).\]
		By positivity and Tonelli's theorem, we infer that $\sum_{j\geq0}g_{H,L,j}$ is the density of $(P_L)_\#\nu_H$ for almost all $L\in\Gr(H,1)$. Therefore, by monotone convergence theorem, 
		\[\left(\int\mathcal \int\|(P_L)_\#\nu_H\|_{L^p(L)}^q \dd\gamma_{H,1}(L)\dd \gamma_{3,2}(H)\right)^{1/q}\lesssim \|\mu\|^{1/q}\CF^{1-1/q}.\]
		Finally, since $P_LP_H=P_L$ whenever $L\subset H$,  we have $(P_L)_\#\nu_H=(P_L)_\#\mu$. Hence the left hand side is exactly $\mathcal M_{p,q}^{3,1}(\mu)$, completing the proof.
	\end{proof}

	\subsection{Lower case for arbitrary dimensions}
	
	We begin by restating the result as below. The proof consists of interpolation argument between different diagonal estimates, while one case will be treated by the same argument as in Lemma \ref{lem:potential-level-lifting} except that now we need to restrict $\mu$ to three-dimensional planes in order to use the result in Lemma \ref{lem:potential-level-lifting}. 
	
	\begin{proposition}\label{class-low-transfer}
		Let $d\ge3$, $1<s\leq2$, $c=2-s$, and let $\mu\in\mathbb{M}_s(\R^d)$ with constant $\CF$ and support in $B(0,1)$. Then, when $1<s<2$, $\mathcal M_{p,q}^{d,1}(\mu)\lesssim\CF$ whenever
		\begin{equation}\label{eq-149}
			x>c/2,\quad cx+y>c,\quad x+cy>c,\quad x+2y>1.
		\end{equation}
		When $s=2$, $\mathcal M_{p,q}^{d,1}(\mu)\lesssim\CF$ whenever \begin{equation}\label{eq-153}p<\infty,\quad x+2y>1.\end{equation}
	\end{proposition}
	
	\begin{proof}
		We first deal with the range $1<s<2$. The proof is organized in three cases.
		\medskip
		
		{\bf Case I: $p\le q$.}
		
		We start by applying Theorem \ref{ambsc-positive} with $k=\ell=1$, which gives
		\begin{equation}\label{eq-152}
			\mathcal{M}_{u,u}^{d,1}(\mu)^u\lesssim \|\mu\|C_F^{u-1},\quad 1\leq u<u_0=\min\{3, 1+1/(2-s)\}.
		\end{equation}
		The case $p=1$ is trivial since $\mathcal{M}_{1,q}(\mu)=\|\mu\|$. Note that $q=\infty$ is ruled out by condition \eqref{eq-149}. Hence it remains to consider $1<p\le q<\infty$. set \[x=\frac{\lambda}{u}+\frac{1-\lambda}{1}, \quad y=\frac{\lambda}{u},~~\lambda\in [0,1].\]
		When $p\le q$, condition \eqref{eq-149} is dominated by the two inequalities \[cx+y>c, \quad x+2y>1,\] which implies $u<u_0$.
		Interpolating \eqref{eq-152} with \eqref{eqq-701},
		we obtain (Lemma \ref{lem:interpolation})
		\[\mathcal{M}_{p,q}^{d,1}(\mu)\lesssim (\|\mu\|^{1/u}\CF^{1-1/u})^{uy}\|\mu\|^{1-uy}= \|\mu\|^{1/p}\CF^{1-1/p},\]
		as requred.

		\medskip
		
		{\bf Case II: $1\leq q\le2$.}
		
		In this case, $x>c/2$ dominates condition \eqref{eq-149}, which implies $p<2/c$. By decomposing the frequency, we can get
		\[\int_{\mathbb S^{d-1}}
		\|{\pi_e(\mu)}\|_{H^{(t-1)/2}(\R)}^2\dd e
		\lesssim_{d,t} \|\mu\|^2+I_t(\mu)\lesssim C_F\|\mu\|, \quad 1<t<s.\]
		When $2\leq p<2/c$, Sobolev embedding gives $\mathcal M_{p,q}(\mu)\lesssim(\|\mu\|\CF)^{1/2}$.
		The range $1\leq p<2$ follows from H\"older's inequality and bounded projected support.

		\medskip
		
		{\bf Case III: $2<q< p$.} We aim to extend the result in Lemma \ref{lem:potential-level-lifting} from $\R^3$ to $\R^d$.
		
		We first estimate the averaged projected potentials. For $V\in\Gr(d,3)$, write
		$\mu_V=(P_V)_\#\mu$. For $0<t<s$ and $1\leq a <3/t$, we claim that
		\begin{equation}\label{class-projected-potential}
			\int_{\Gr(d,3)}\int [U_t\mu_V(w)]^a\dd\mu_V(w)\dd \gamma_{d,3}(V)
			\lesssim \|\mu\|\CF^a.
		\end{equation}
		To prove this, fix $z\in\R^d$ and set
		$\dd\omega_z(w)=|z-w|^{-t}\dd\mu(w)$, then
		$\|\omega_z\|\lesssim\CF$. Applying H\"older's inequality gives
		\begin{equation}\label{eq-150}
			(U_t\mu_V(P_Vz))^a
			\le \|\omega_z\|^{a-1}\int
			\left(\frac{|P_V(z-w)|}{|z-w|}\right)^{-ta}
			\dd\omega_z(w).
		\end{equation}
		We now apply the estimate in \cite[(5.11)]{Mattila2015} or \cite[Lemma 3.11]{MattilaBook}. Namely, for any fixed $e\in\mathbb{S}^{d-1}$, we have
		\[\gamma_{d,3}(\{V\in\Gr(d,3):|P_V(e)|\leq \delta\})\lesssim \delta^3, \quad \delta>0.\]
		Since $a<3/t$, this then implies
		\[\begin{split}
			\int_{\Gr(d,3)}|P_V(e)|^{-ta}\dd\gamma_{d,3}(V)&=\int_0^\infty \gamma_{d,3}(\{V\in\Gr(d,3):|P_V(e)|^{-ta}\geq \tau\})\dd \tau\\
			&\lesssim 1+ta\int_0^{\delta_0}w^{-ta+2}\dd w\lesssim_t1.
		\end{split}\]
		By integrating \eqref{eq-150} over $V$, using the estimate above, and integrating
		against $\dd\mu(z)$,  we get \eqref{class-projected-potential}.

		We now prove mixed-norm estimates.
		Note that when $2<q< p$, condition \eqref{eq-149} is dominated by 
		\[x+cy>c, \quad x+2y>1.\]
		Since $x< y<1/2$, $x+2y>1$ implies $2<q<3$.
		Choose
		\begin{equation}\label{eq-151}
			\max\{1,2-x/(1-y)\}<t<\min\{s,2,3/(q-1)\},
			\quad q-1<a<3/t.
		\end{equation}
		If we set $t_0=2-x/(1-y)$, then
		$x+cy>c$ gives $t_0<s$; $x>0$ gives $t_0<2$;
		and $x+2y>1$ gives
		$t_0<1/(1-y)=q/(q-1)<3/(q-1)$.
		Hence such $t$ exists.
		
		We use the same trick as in the proof of Lemma \ref{lem:potential-level-lifting}. Namely, let $\mu_{V,0}$ and $\mu_{V,j}$ be the restrictions of $\mu_V$ respectively to sets
		\[\{U_t\nu_V\le\CF\} \quad \text{and}\quad \{2^{j-1}\CF<U_t\nu_V\le2^j\CF\}.\]
		As in the proof of Lemma \ref{lem:potential-level-lifting}, $\mu_{V,j}$ are $t$-Frostman measures with constants $O(2^j\CF)$. Moreover, by \eqref{class-projected-potential}, for $\gamma_{d,3}$ almost every $V\in\Gr(d,3)$ we have
		\[\mu_V=\mu_{V,0}+\sum_{j\geq1}\mu_{V,j}.\]
		Using Markov's inequality and \eqref{class-projected-potential} gives
		\begin{equation}\label{eq-151}\int_{\Gr(d,3)}\|\mu_{V,j}\|\dd \gamma_{d,3}(V)\lesssim \|\mu\|2^{-ja},
			\quad j\ge0.\end{equation}
		The condition $t>t_0$ is equivalent to
		$x+(2-t)y>2-t$.
		Thus, the hypotheses of Lemma~\ref{lem:potential-level-lifting} are satisfied. Recall \eqref{eq-linearspacenorm}. 
		Applying  Minkowski's inequality, then Lemma \ref{lem:isometry}, Lemma~\ref{lem:potential-level-lifting} and \eqref{eq-151}, we obtain
		\[\begin{split}
			\mathcal{M}_{p,q}^{d,1}(\mu)&=\left(\int\mathcal{M}_{p,q}^{V,1}(\mu)^q\gamma_{d,3}(V)\right)^{1/q}\leq \sum_{j\ge0}
			\left(\int\mathcal M_{p,q}^{3,1}(\mu_{V,j})^q\dd \gamma_{d,3}(V)\right)^{1/q}\\
			&\lesssim \|\mu\|^{1/q}\CF^{1-1/q}
			\sum_{j\ge0}2^{-j(a-q+1)/q}\lesssim \|\mu\|^{1/q}\CF^{1-1/q},
		\end{split}\]
		where we use $a>q-1$ for the last inequality.

		The case $s=2$ is trivial. Indeed, from {\bf Case II} we already know $\mathcal M_{p,q}^{d,1}(\mu)\lesssim\CF$ if 
		\[q\leq2, \quad p<\infty.\]
		For $q>2$, $p<\infty$ with $x+2y>1$, we can find $r\geq1$ such that
		\[\frac{1}{p}=\frac{1-2/q}{1}+\frac{2/q}{r}.\]
		Then applying Lemma \ref{lem:interpolation} gives
		\[\mathcal{M}_{p,q}^{d,1}(\mu)\lesssim (\mathcal{M}_{1,\infty}^{d,1}(\mu))^{1-2/q}(\mathcal{M}_{r,2}^{d,1}(\mu))^{2/q}\lesssim C_F.\]
		This completes the proof of Proposition \ref{class-low-transfer}.
	\end{proof}

\section{A rich-hyperplane estimate}\label{sec:full-incidence}
	
	In this section, we prove the following sharp rich-hyperplane estimate and use it to get a diagonal estimate of each annular piece. Recall Definition \ref{def:affinemetric} for affine hyperplane space and slabs. 
	
	\begin{theorem}[Rich hyperplane estimate]\label{ambinc-theorem}
		Let $\delta\in (0,1/2)$. Let $k\ge1$ and $d\ge k+1$ be integers, and assume that
		\begin{equation}\label{eq-200}0<\alpha<1/k,\quad t=k-1+\alpha,\quad r=1+1/\alpha.\end{equation}
		Let $\eta\in\mathbb{M}_t(\R^d)$ with
		Frostman constant $C_F\geq 1$ support in $B(0,1)$.
		For $b>0$, let
		\[\mathbb H_b\subset\{H\in\mathcal A(d,d-1):\eta(T_\delta(H))\ge b\}\]
		be a $\delta$-separated family of affine hyperplanes. Then for any $\epsilon\in (0,1)$,
		\begin{equation}\label{ambinc-rich-estimate}
			\#\mathbb H_b\lesssim_{d,k,\alpha,\epsilon} C_F^{r-1} \|\eta\| \frac{\delta^{k+1-d-\epsilon}}{b^r}. 
		\end{equation}
	\end{theorem}

	\subsection{Motivation and proof outline of Theorem~\ref{ambinc-theorem}}
	
	Before the discussion, we recall the singular value decomposition for real matrix, see for example \cite[Theorem 3.1.1-3.1.3]{HornJohnson1991}.
	
	\begin{lemma}[Singular value decomposition]\label{lem:svd}
		Let $B$ be a real $d\times k$ matrix with $d\ge k$. There exist
		orthonormal vectors $u_1,\ldots,u_k\in\R^d$, an orthogonal matrix
		$V\in O(k)$, and numbers
		\[\sigma_1\ge\cdots\ge\sigma_k\ge0\]
		such that
		\begin{equation}\label{eq-190}B=U\,\diag(\sigma_1,\ldots,\sigma_k)\,V^*,
			\quad U=[u_1,\ldots,u_k].\end{equation}
		The numbers $\sigma_1,\ldots,\sigma_k$ are the \emph{singular values}
		of $B$, and $u_1,\ldots,u_k$ are the corresponding
		\emph{left singular vectors}. Since the matrices considered here are
		real, $V^*=V^T$. Moreover, $\sigma_j^2$ are the eigenvalues of $B^*B$. In
		particular, the largest and smallest singular values satisfy
		\[\sigma_1=\max_{y\in \mathbb S^{k-1}}|By|, \quad \sigma_k=\min_{y\in \mathbb S^{k-1}}|By|.\]
		The decomposition in \eqref{eq-190} is known as the singular value decomposition (\emph{SVD}).
	\end{lemma}
	
	We begin by estimating the number of hyperplanes $H$ whose $O(\delta)$-neighborhoods contain a given $(k+1)$-tuple of points. Fix $\mathbf x=(x_0,\ldots,x_k)\in T_\delta(H)^{k+1}\subset(\R^d)^{k+1}$ where $H\in \mathcal{A}(d,d-1)$, and let \[B_{\mathbf x}=[x_1-x_0,\ldots,x_k-x_0],\]
	where $B_{\mathbf x}$ is a real $(d\times k)$-matrix, and let $\sigma_1(\mathbf x)\ge\cdots\ge\sigma_k(\mathbf x)\ge0$
	be the singular values of $B_{\mathbf x}$. If
	$\mathbf x\in T_\delta(H)^{k+1}$ with $H=H(e,t)$, we say $(e,t)$ are \emph{admissible}. By the triangle inequality, $|B_{\mathbf x}^Te|\lesssim_k\delta$. Let \[B_{\mathbf x}=U\diag\{\sigma_1(\mathbf x),\cdot, \sigma_k(\mathbf x)\}V^\ast\] be the \emph{SVD} of $B_\mathbf x$ where we write $U=[u_1,\ldots,u_k]$. Since (by using the \emph{SVD})
	\begin{equation}\label{eq-198}|B_{\mathbf x}^*e|^2=\sum_{j=1}^k\sigma_j(\mathbf x)^2
		|\langle e,u_j\rangle|^2\lesssim \delta^2,\end{equation}
	we have, for every $j$ with $\sigma_j(\mathbf x)>0$,
	\begin{equation}\label{eq-191}|\langle e,u_j\rangle|\lesssim
		\min\left\{1,\frac{\delta}{\sigma_j(\mathbf x)}\right\}=\frac{\delta}{\sigma_j(\mathbf x)\vee\delta}.\end{equation}
	Here $\sigma_j\vee a=\max\{\sigma_j,a\}$. If $\sigma_j(\mathbf x)=0$, the condition \eqref{eq-191} imposes no restriction on $e$. Now we claim that
	\begin{equation}\label{eq-keyin}
		\#\{H\in\mathbb H_b:\mathbf x\in [T_\delta(H)\cap\supp(\eta)]^{k+1}\}
		\lesssim\delta^{k+1-d}\prod_{j=1}^k(\sigma_j(\mathbf x)\vee\delta)^{-1}.
	\end{equation}
	To see this, we may assume by rotational invariance that $u_1,\ldots,u_k$ are the first $k$ coordinate directions. Thus the
	admissible normals $e=(e_1,\cdots,e_d)\in\mathbb S^{d-1}$ satisfy
	\[|e_j|:=|\langle e,u_j\rangle|\lesssim a_j,
	\quad \text{where} ~~a_j:=\min\left\{1,\frac{\delta}{\sigma_j(\mathbf x)}\right\},~~1\leq j \leq k.\]
	A standard estimate shows that
	\[
	|E_{\mathbf x}|=|\{e\in \mathbb S^{d-1}: |e_j|\lesssim a_j, 1\leq j\leq k\}|
	\lesssim
	\prod_{j=1}^k a_j
	=
	\prod_{j=1}^k
	\min\left\{1,\frac{\delta}{\sigma_j(\mathbf x)}\right\}.
	\]
	For each fixed admissible $e$, the condition
	$\mathbf x\in T_\delta(H(e,t))^{k+1}$ implies, in particular,
	\[
	|x_0\cdot e-t|\lesssim\delta.
	\]
	Hence the admissible $t$ form an interval of length
	$O(\delta)$. It follows that the admissible set of affine
	parameters $(e,t)$ has $\mathcal H^{d-1}\times \mathcal{L}^1$ measure at most
	\[|E_\mathbf{x}|\delta
	\lesssim
	\delta\prod_{j=1}^k a_j.
	\]
	Since $\mathbb H_b$ is $\delta$-separated, balls of radius
	$c\delta$ around its parameter points are disjoint for a sufficiently
	small constant $c>0$, and each has volume comparable to $\delta^d$.
	Consequently,
	\begin{equation}\label{eq-reduct}
		\begin{split}
			\#\{H\in\mathbb H_b:
			\mathbf x\in [T_\delta(H)\cap \supp(\eta)]^{k+1}\}
			&\lesssim
			\delta^{-d}\cdot\delta
			\prod_{j=1}^k a_j
			=\delta^{1-d}\prod_{j=1}^k\min\left\{1,\frac{\delta}{\sigma_j(\mathbf x)}\right\}\\
			&=\delta^{k+1-d}\prod_{j=1}^k(\sigma_j(\mathbf x)\vee\delta)^{-1},
		\end{split}
	\end{equation}
	which proves the claim.

	This suggests introducing the clipped simplex kernel
	\begin{equation}\label{eq-kernel}
		K_{a,k}(\mathbf x)=\prod_{j=1}^k(\sigma_j(\mathbf x)\vee a)^{-1}, \quad a>0.
	\end{equation}
	Integrating \eqref{eq-keyin} over $(\R^d)^{k+1}$ with respect to $\dd\eta^{\otimes(k+1)}(\mathbf x)=\prod_{j=0}^k\dd\eta(x_j)$, and using $b$-richness of $H\in\mathbb{H}_b$, we find
	\[
	\#\mathbb H_b\, b^{k+1}
	\lesssim
	\delta^{k+1-d}\mathcal E_{\delta,k}(\eta), \quad \mathcal E_{\delta,k}(\eta)=\int K_{\delta,k}(\mathbf x)\,\dd\eta^{\otimes(k+1)}(\mathbf x).
	\]
	In general, for any $a>0$ we define the \emph{clipped simplex energy} at scale $a$ by
	\begin{equation}\label{eq-energy}
		\mathcal E_{a,k}(\eta)=\int K_{a,k}(\mathbf x)\,\dd\eta^{\otimes(k+1)}(\mathbf x).
	\end{equation}
	This is the source of our motivation for the simplex energy estimate.

	Thus we need to control the clipped simplex energy. For $\gamma=k\alpha-1<0$,
	we will prove
	\begin{equation}\label{eq-energyest}
	\mathcal E_{a,k}(\eta)\lesssim
	\delta^{-\epsilon}C_F^k\|\eta\| a^{\gamma}, \quad \delta\le a\le1.
	\end{equation}
	The estimate will be derived from the projection coarea formula \eqref{eq-lem4.7} and the diagonal estimate in Theorem \ref{ambsc-positive}.
	
	Once we get the energy estimate \eqref{eq-energyest}, it remains to deduce the richness exponent
	$r=1+\frac1\alpha$.
	For large $b$, applying \eqref{eq-energyest} at scale $a=\delta$ does not directly give \eqref{ambinc-rich-estimate}. Instead, the Frostman condition allows us to choose $a\sim(b/C_F)^{1/\alpha}\gtrsim\delta$ such that a positive proportion of tuples in each rich slab satisfy $\sigma_k(\mathbf{x})\ge a$, so for such tuple $\mathbf{x}$
	\[K_{a,k}(\mathbf x)=K_{\delta,k}(\mathbf x).\]
	This enables us to apply the energy estimate at
	scale $a$, leading to the desired dependence on $b$
	and $C_F$:
	\[C_F^k(b/C_F)^{\gamma/\alpha}b^{-(k+1)}
	=C_F^{r-1}b^{-r}.\]
	For small $b$, we instead use the energy estimate at scale $\delta$.
	The inequality $b\lesssim C_F\delta^\alpha$, together with
	$r>k+1$, gives the same bound.

	\subsection{Rich-hyperplane estimate}
	We first use Lemma \ref{lem:BP} and Theorem \ref{ambsc-positive} to obtain the following clipped simplex energy estimate.
	
	\begin{proposition}\label{prop-aee}
		Let $k\ge1$ and $d\ge k+1$ be integers, and let
		\[t=k-1+\alpha,\quad0<\alpha<\frac1k,
		\quad\gamma=k\alpha-1<0.\]
		Let $\eta\in\mathbb{M}_t(\R^d)$ with Frostman constant $C_F$ and support in $B(0,1)\subset\R^d$. Then, for $0< a\le1$,
		\[\mathcal E_{a,k}(\eta)\lesssim_{d,k,\alpha,\epsilon} C_F^k \|\eta\| a^{\gamma-\epsilon}, \quad \epsilon\in (0,1).\]
	\end{proposition}

	\begin{proof}
		When $k=1$, we have $t=\alpha\in(0,1)$ and
		$\sigma_1(\mathbf x)=|x_1-x_0|$.
		Hence, by the Frostman condition and a dyadic
		decomposition,
		\begin{align*}
			\mathcal E_{a,1}(\eta)
			=\iint (|x-y|\vee a)^{-1}
			\dd\eta(x)\dd\eta(y)
			\lesssim \|\eta\|C_F
			\sum_{j\geq0}(2^ja)^{\alpha-1}
			\lesssim_\alpha \|\eta\|C_Fa^{\alpha-1}.
		\end{align*}
		Thus, it remains to consider the case $k\geq2$.
		
		Let $\phi\in C_c^\infty(B(0,1))$ be a nonnegative
		probability kernel and set $\eta_a=\eta*\phi_a$.
		For $\mathbf x,\mathbf y\in(\R^d)^{k+1}$ satisfying
		$|x_i-y_i|\leq a$ for all $0\leq i\leq k$, we have
		\[\|B_{\mathbf x}-B_{\mathbf y}\|
		\lesssim_k a.\]
		By \cite[Theorem 3.3.16 (c)]{HornJohnson1991}, $\sigma_j(\mathbf{y})\leq \sigma_j(\mathbf{x})+\sigma_1(\mathbf{y-x})\lesssim_k \sigma_j(\mathbf{x})+a$, thus
		\[\sigma_j(\mathbf y)
		\lesssim_k \sigma_j(\mathbf x)\vee a,
		\quad 1\leq j\leq k.\]
		Consequently,
		\[K_{a,k}(\mathbf x)\lesssim_k\prod_{j=1}^k\sigma_j(\mathbf y)^{-1}
		=\frac{1}{|(y_1-y_0)\wedge\cdots\wedge(y_k-y_0)|}.\]
		Here we use the identity
		\[|(y_1-y_0)\wedge\cdots\wedge(y_k-y_0)|
		=\det(B_{\mathbf y}^{T}B_{\mathbf y})^{1/2}
		=\prod_{j=1}^k\sigma_j(\mathbf y).\]
		Integrating against $\prod_{i=0}^k\phi_a(y_i-x_i)$
		in $\mathbf y$ and then against
		$\eta^{\otimes(k+1)}$ in $\mathbf x$, we obtain
		\begin{equation}\label{eq-energy11}
		\mathcal E_{a,k}(\eta)\lesssim_k
		\int\frac{\dd\eta_a^{\otimes(k+1)}(\mathbf y)}{|(y_1-y_0)\wedge\cdots\wedge(y_k-y_0)|}
		\sim_{d,k}\mathcal P_{k+1,1}(\eta_a),
		\end{equation}
		where the last step follows from
		the projection coarea formula \eqref{eq-lem4.7}.
		Write $\beta=1-\alpha$ and recall from \eqref{ambsc-threshold} that $M_1=\min\{k+1,1+(k-1)/\beta\}$.
		Note that
		\[\|\eta_a\|_\infty\lesssim C_Fa^{t-d}, \quad \|\eta_a\|= \|\eta\|.\]
		For every $k<u<M_1$, the estimate \eqref{eq-117} (with $n=k+1$) and Theorem~\ref{ambsc-positive} give
		\[\mathcal P_{k+1,1}(\eta_a)\lesssim\CF^{k+1-u}a^{-\beta(k+1-u)}\mathcal P_{u,1}(\eta_a)\lesssim
		\|\eta\|\CF^{k}a^{-\beta(k+1-u)}.\]
		Now choose $u<M_1$ sufficiently close to $M_1$ that $\beta(M_1-u)<\eps$.
		Since
		\[-\beta(k+1-M_1)=\min\{0,k\alpha-1\}=k\alpha-1,\]
		we obtain
		\begin{equation}\label{ambsc-positive-integer2}
			\mathcal P_{k+1,1}(\eta_a)\lesssim_\eps \|\eta\|\CF^{k}a^{k\alpha-1-\eps}.
		\end{equation}
		Substituting \eqref{ambsc-positive-integer2} into \eqref{eq-energy11} completes the proof.
	\end{proof}

	Now we use the energy estimate obtained in Proposition \ref{prop-aee} to prove Theorem~\ref{ambinc-theorem}. The key point is to show that a fixed positive proportion of tuples in each $b$-rich slab are quantitatively nondegenerate.

	\begin{proof}[Proof of Theorem~\ref{ambinc-theorem}]
		If $\mathbb H_b=\emptyset$, there is nothing to prove. In the sequel, we have
		\[\mathbb H_b \neq\emptyset,\qquad\gamma=k\alpha-1<0.\]
		By Proposition~\ref{prop-aee}, for any $\epsilon>0$ and $\delta\le a\le1$ we have
		\begin{equation}\label{eq-en11}
			\mathcal E_{a,k}(\eta)\lesssim \delta^{-\epsilon}\|\eta\|C_F^k a^\gamma.
		\end{equation}
		Recall that
		\[
		K_{a,k}(\mathbf x)
		=
		\prod_{j=1}^k
		(\sigma_j(\mathbf x)\vee a)^{-1}.
		\]
		We also recall from \eqref{eq-reduct} that
		\begin{equation}\label{ambinc-packing}
			\#\left\{
			H\in\mathbb H_b:
			\mathbf{x}\in T_\delta(H)^{k+1}
			\right\}
			\lesssim
			\delta^{k+1-d}K_{\delta,k}(\mathbf x).
		\end{equation}
		In the sequel, we consider two cases according to the value of $b$.
		
		\medskip
		\noindent
		{\bf{Low richness case.}}
		Suppose $b\le C_0C_F\delta^\alpha$ with $C_0$ a sufficiently large fixed constant. By integrating \eqref{ambinc-packing}, using $b$-richness and \eqref{eq-en11}, we get
		\[
		\# \mathbb H_b b^{k+1}
		\lesssim
		\delta^{k+1-d}
		\mathcal E_{\delta,k}(\eta)\lesssim
		\delta^{k+1-d-\epsilon}
		\|\eta\|C_F^k\delta^\gamma.
		\]
		Since
		\[r-k-1=\frac1\alpha-k>0, \quad \gamma+\alpha(r-k-1)=0,\]
		we obtain
		\begin{align*}
		\# \mathbb H_b b^r=\# \mathbb H_b b^{k+1}b^{r-k-1}\lesssim
		\delta^{k+1-d-\epsilon}\|\eta\|C_F^k\delta^\gamma
		(C_F\delta^\alpha)^{r-k-1}
		\lesssim\delta^{k+1-d-\epsilon}\|\eta\|C_F^{r-1}.
		\end{align*}

		\medskip
		\noindent
		{\bf{High richness case.}}
		Suppose $b>C_0C_F\delta^\alpha$. For each $H\in\mathbb H_b$, choose a measurable 
		\[X_H\subset T_\delta(H) \quad \text{so that} \quad\eta(X_H)=b.\]
		Let $c>0$ be a sufficiently small constant and set $a=c(b/C_F)^{1/\alpha}$. For an affine subspace $V\subset\R^d$ of dimension
		at most $k-1$, let 
		\[N_a(V):=\{x\in\R^d:\dist(x,V)<a\}.\]
		By a covering argument and the Frostman condition of $\eta$, we infer
		\begin{equation}\label{ambinc-flat-mass11}
			\eta(N_a(V))\lesssim C_Fa^\alpha.
		\end{equation}
		For $1\le j\le k$, let $B_{H,j}\subset X_H^{k+1}$ be the set of tuples $\mathbf{x}$ for which
		\[\dist\left(x_j-x_0,
		\spanop\{x_i-x_0:1\leq i\leq k, ~i\ne j\}
		\right)
		<a.
		\]
		Write
		$V_{\mathbf x,j}=x_0+\operatorname{span}\{x_i-x_0:1\le i\le k,\ i\neq j\}$,
		then $x_j\in N_a(V_{\mathbf x,j})$. Hence, by \eqref{ambinc-flat-mass11},
		\[
		\begin{aligned}
			\eta^{\otimes(k+1)}(B_{H,j})
			&=
			\int_{X_H^k}
			\left[
			\int_{X_H}
			\mathbf 1_{B_{H,j}}(\mathbf x)\,\dd\eta(x_j)
			\right]
			\dd\eta^{\otimes k}((x_i)_{i\neq j})\\
			&\lesssim
			C_Fa^\alpha\,\eta(X_H)^k=C_Fa^\alpha b^k=c^\alpha b^{k+1}.
		\end{aligned}
		\]
		By choosing $c>0$ sufficiently small, we eventually obtain
		\begin{equation}\label{eq-lb1}
			\eta^{\otimes(k+1)}(G_H)\gtrsim b^{k+1}, \quad \text{where}~~G_H=X_H^{k+1}\setminus\bigcup_{j=1}^k B_{H,j}.
		\end{equation}

		Now for every $\mathbf{x}\in G_H$, we claim that 
		\begin{equation}\label{eq-claim}
			\sigma_k(\mathbf x)\ge a':=\frac{a}{\sqrt{k}}=\frac{c(b/C_F)^{1/\alpha}}{\sqrt{k}}.
		\end{equation}
		To see this, write $B_{\mathbf{x}}=[v_1,\cdots, v_k]$ and take any $y\in\mathbb{S}^{k-1}$. Since there is $j$ such that $|y_j|\geq1/\sqrt{k}$, we infer
		\[|B_\mathbf{x}y|^2=|y_jv_j+\sum_{i\neq j}y_iv_i|^2\geq\dist(y_jv_j,W_j)^2\geq a^2/k,  \]
		where $W_j:=\operatorname{span}\{v_i:i\neq j\}$. Since $y$ is arbitrary, by Lemma \ref{lem:svd} we obtain
		\[\sigma_k(\mathbf{x})=\inf_{|y|=1}|B_\mathbf{x}y| \geq a/\sqrt{k}.\]

		Next, take $C_0$ (independent of $\delta$) large enough such that $a'>C_0^{1/\alpha}c/\sqrt{k}\delta\ge\delta$. Hence, for every $H\in \mathbb H_b$ and $\mathbf x\in G_H$,
		$K_{\delta,k}(\mathbf x)=K_{a',k}(\mathbf x)$.
		By \eqref{eq-lb1}, we infer
		\[\#\mathbb H_b\,b^{k+1}\lesssim\sum_{H\in\mathbb H_b}\eta^{\otimes(k+1)}(G_H)=\int
		\sum_{H\in\mathbb H_b}
		\mathbf 1_{G_H}(\mathbf x)\,
		\dd\eta^{\otimes(k+1)}(\mathbf x).\]
		If $\mathbf x\notin\bigcup_{H\in\mathbb H_b}G_H$,
		then $\sum_{H\in\mathbb H_b}1_{G_H}(\mathbf x)=0$.
		Otherwise, by \eqref{eq-claim},
		we have $\sigma_k(\mathbf x)\geq a'\geq\delta$,
		and hence $K_{\delta,k}(\mathbf x)=K_{a',k}(\mathbf x)$.
		Therefore, by \eqref{ambinc-packing}, for every $\mathbf x\in(\R^d)^{k+1}$,
		\[\sum_{H\in\mathbb H_b}\mathbf 1_{G_H}(\mathbf x)\lesssim\#\left\{H\in\mathbb H_b:\mathbf{x}\in T_\delta(H)^{k+1}\right\}
		\lesssim\delta^{k+1-d}K_{\delta,k}(\mathbf x)=\delta^{k+1-d}K_{a',k}(\mathbf x).\]
		Consequently, by using \eqref{eq-en11} at $a=a'$, we obtain
		\[\begin{aligned}
			\#\mathbb H_b\,b^{k+1}
			&\lesssim
			\delta^{k+1-d}
			\int
			K_{a',k}(\mathbf x)\,
			\dd\eta^{\otimes(k+1)}(\mathbf x)\\
			&=
			\delta^{k+1-d}
			\mathcal E_{a',k}(\eta)\lesssim
			\delta^{k+1-d-\epsilon}
			\|\eta\|C_F^k(b/C_F)^{\gamma/\alpha}.
		\end{aligned}\]
		Finally, after rearranging these factors, we conclude that
		\[\# \mathbb H_b \lesssim \|\eta\|C_F^{r-1}\frac{\delta^{k+1-d-\epsilon}}{b^r}.\]
		This proves Theorem~\ref{ambinc-theorem}.
	\end{proof}

	\subsection{Applications}
	
	Finally, we give two applications of Theorem \ref{ambinc-theorem}. The incidence application will not be used in this paper, so we put this result in Appendix \ref{appendix1}. The following fractional diagonal decay is the key estimate for the intermediate case in Section \ref{sec:intermediate}. 
	
	\begin{proposition}\label{ambinc-child}
		Let $\delta\in (0,1/2)$, $k\ge1$ and $d\ge k+1$ be integers, and let
		\[t=k-1+\alpha,\quad 0<\alpha<1/k,\quad  r=1+1/\alpha.\]
		Let $\eta\in\mathbb{M}_t(\R^d)$ with Frostman constant $C_F>0$ and supported in $B(0,1)$. Let $\psi\in C_c^\infty(\R^d)$ be any fixed
		nonnegative probability kernel on $\R^d$. Then for any $\epsilon\in (0,1)$,
		\begin{equation}\label{ambinc-child-estimate}
			\mathcal P_{r,1}^{d}(\eta*\psi_\delta)\lesssim_{d,k,\alpha,\psi,\epsilon}
			\|\eta\| C_F^{r-1}\delta^{k+1-r-\epsilon}.
		\end{equation}
	\end{proposition}
	
	\begin{remark}
	Since $\alpha<1/k$, our sharp diagonal projection estimates in Theorem \ref{thm-tool1} cannot be directly applied to $\eta*\psi_\delta$ noting that
	\[M_1=\min\Big\{k+1,1+\frac{k-1}{1-\alpha}\Big\}<k+1<1+1/\alpha=r.\]
	This also explains why we have negative decay in \eqref{ambinc-child-estimate}. However, if $t>1$, one can apply Theorem \ref{thm-tool1} at $u<M_1$ to $\eta*\psi_\delta$ and use $\|\pi_e(\eta*\psi_\delta)\|_\infty\lesssim C_F\delta^{-1}$, then we get
	\[\mathcal P_{r,1}^{d}(\eta*\psi_\delta)\lesssim (C_F\delta^{-1})^{r-u}\mathcal P_{u,1}^{d}(\eta*\psi_\delta)\lesssim \|\eta\|C_F^{r-1}\delta^{u-r}.\]
	As we can see, $r-u>r-(k+1)$ when $1\leq u<M_1$, hence Proposition \ref{ambinc-child} provides a strictly better power of $\delta$.
	\end{remark}

	\begin{proof}
		Write $g(e,u):=\pi_e(\eta*\psi_\delta)(u)$. Since $\psi$ is nonnegative and compactly supported,
		\begin{equation}\label{eq-lowbd}
			g(e,u)\lesssim\delta^{-1}\eta\{x:|e\cdot x-u|\le C_\psi\delta\}.
		\end{equation}
		Since $\eta*\psi_\delta$ has bounded support, $\supp g$ is bounded in the affine hyperplane parameter space. Let $\Lambda_\delta\subset\supp g$
		be a maximal $\delta$-separated subset with respect to the affine metric $d_{\mathrm{aff}}$ (Definition \ref{def:affinemetric}).
		For $\lambda>0$, set
		$E_\lambda:=\{(e,u)\in \mathbb S^{d-1}\times \R:g(e,u)>\lambda\}$
		and
		\[\Lambda_{\delta,\lambda}:=\left\{(e,u)\in\Lambda_\delta:B_{d_{\mathrm{aff}}}((e,u),\delta)\cap E_\lambda\neq\varnothing\right\}.\]
		By maximality of $\Lambda_\delta$,
		\[
		E_\lambda
		\subset
		\bigcup_{(e,u)\in\Lambda_{\delta,\lambda}}
		B_{d_{\mathrm{aff}}}((e,u),\delta).
		\]
		The affine hyperplane parameter space has dimension $d$, so
		a $d_{\mathrm{aff}}$-ball of radius $\delta$ has $(\mathcal{H}^{d-1}\times \mathcal{L}^1)$-measure
		$O_d(\delta^d)$. Hence 
		\begin{equation}
			|E_\lambda|
			\lesssim_d
			\delta^d\#\Lambda_{\delta,\lambda}.
			\label{ambinc-level-cover}
		\end{equation}
		
		We claim that the hyperplanes with parameters in
		$\Lambda_{\delta,\lambda}$ are $c\lambda\delta$-rich where $c>0$ is a small absolute constant. To see this, fix $(e_\ast,u_\ast)\in\Lambda_{\delta,\lambda}$, then there exists $(e,u)\in E_\lambda$ such that $d_{\mathrm{aff}}\bigl((e,u),(e_\ast,u_\ast)\bigr)<\delta$.
		We may assume
		\begin{equation}\label{eq-lmm1}
			|e-e_\ast|+|u-u_\ast|\lesssim\delta.
		\end{equation}
		Otherwise, we replace $(e_\ast,u_\ast)$ by $(-e_\ast,-u_\ast)$. Since $g(e,u)>\lambda$, \eqref{eq-lowbd} implies
		\[\eta\{x:|e\cdot x-u|\le C_\psi\delta\}
		\gtrsim\lambda\delta.\]
		For every $x\in\supp\eta$ with $|e\cdot x-u|\le C_\psi\delta$, it follows from \eqref{eq-lmm1} and triangle inequality
		\[\begin{aligned}|e_\ast\cdot x-u_\ast|\le|e\cdot x-u|+|(e_\ast-e)\cdot x|+|u_\ast-u|\lesssim\delta.
		\end{aligned}\]
		Thus, by choosing $C_1$ large enough, we get $\eta(T_{C_1\delta}(H_\ast))\gtrsim
		\lambda\delta$ for $H_\ast:=H(e_\ast,u_\ast)$. Set $b:=c\lambda\delta$ and
		\[\mathbb H_{\delta,\lambda}:=
		\{H_\ast(e_\ast,u_\ast):(e_\ast,u_\ast)\in\Lambda_{\delta,\lambda}\}.\]
		Since $\Lambda_{\delta,\lambda}\subset\Lambda_\delta$,
		the family $\mathbb H_{\delta,\lambda}$ is
		$\delta$-separated, and $\eta(T_{C_1\delta}(H_\ast))\ge b$ for every
		$H_\ast\in\mathbb H_{\delta,\lambda}$.
		Applying Theorem~\ref{ambinc-theorem} with $\epsilon$ replaced by $\epsilon/2$, we obtain
		\[\#\Lambda_{\delta,\lambda}=\#\mathbb H_{\delta,\lambda}\lesssim\delta^{k+1-d-\epsilon/2}
		\|\eta\|C_F^{r-1}(\lambda\delta)^{-r}.\]
		Combining this with \eqref{ambinc-level-cover}, we get
		\begin{equation}\label{eq-203}
			|E_\lambda|\lesssim\delta^d\delta^{k+1-d-\epsilon/2}
			\|\eta\|C_F^{r-1}(\lambda\delta)^{-r}
			=\|\eta\|C_F^{r-1}\delta^{k+1-r-\epsilon/2}\lambda^{-r}.
		\end{equation}
		
		To get \eqref{ambinc-child-estimate}, we aim to integrate this distribution estimate. Since
		$\psi_\delta$ is a probability kernel and $g\ge0$, we have the trivial bound
		\[\int_{S^{d-1}}\int_{\mathbb R}g(e,u)\,\dd u\,\dd e\lesssim_d\|\eta\|.\]
		This implies the second estimate:
		\begin{equation}\label{eq-204}
			|E_\lambda|\lesssim_d\frac{\|\eta\|}{\lambda}.	
		\end{equation}
		Also, the pointwise estimate \eqref{eq-lowbd} for $g$ gives $\lambda_{\max}:=\|g\|_\infty\lesssim\|\eta\|/\delta$.
		Let $\lambda_0:=C_2C_F$, where $C_2>0$ is a fixed constant. We have
		\[\mathcal P_{r,1}^{d}(\eta*\psi_\delta)=r\int_0^{\lambda_{\max}}
		\lambda^{r-1}|E_\lambda|\,\dd\lambda.\]
		For the small $\lambda$ part, using
		\eqref{eq-204},
		\[\begin{aligned}
			r\int_0^{\min\{\lambda_0,\lambda_{\max}\}}
			\lambda^{r-1}|E_\lambda|\,\dd\lambda
			&\lesssim
			\|\eta\|
			\int_0^{\lambda_0}\lambda^{r-2}\,\dd\lambda
			\lesssim_r
			\|\eta\|C_F^{r-1}.
		\end{aligned}\]
		If $\lambda_{\max}>\lambda_0$ (otherwise we only have low $\lambda$ part), then
		\eqref{eq-203} gives
		\[\begin{aligned}
			r\int_{\lambda_0}^{\lambda_{\max}}
			\lambda^{r-1}|E_\lambda|\,\dd\lambda
			&\lesssim
			\|\eta\|C_F^{r-1}
			\delta^{k+1-r-\epsilon/2}
			\int_{\lambda_0}^{\lambda_{\max}}
			\frac{\dd\lambda}{\lambda}\\
			&=
			\|\eta\|C_F^{r-1}
			\delta^{k+1-r-\epsilon/2}
			\log\frac{\lambda_{\max}}{\lambda_0}\lesssim_\epsilon\|\eta\|C_F^{r-1}
			\delta^{k+1-r-\epsilon}.
		\end{aligned}\]
		Since $r=1+\frac1\alpha>k+1$, the small $\lambda$ part can be absorbed into the desired bound, and we conclude
		\[\mathcal P_{r,1}^{d}(\eta*\psi_\delta)
		\lesssim_{d,k,\alpha,\psi,\epsilon}
		\|\eta\|C_F^{r-1}
		\delta^{k+1-r-\epsilon}.\]
		This proves \eqref{ambinc-child-estimate}.
	\end{proof}

\section{Intermediate case $s\in (2,d-1]$}\label{sec:intermediate}
	In this section, we deal with the intermediate case when $s\in(2,d-1]$ with integer $d\geq3$. Recall 
	\begin{equation}\label{eq-parameters}
		s=k+\alpha, ~\beta=1-\alpha,\quad \text{where}\quad k=\lfloor s\rfloor, ~\alpha\in [0,1).
	\end{equation}
	Write $x=1/p$ and $y=1/q$. Precisely, we will prove the following theorem. 
	
	\begin{theorem}\label{amb-main-intermediate}
		Let $s\in (2,d-1]$. For any $\mu\in\mathbb{M}_s(\R^d)$ with Frostman constant $C_F>0$ and support in $B(0,1)\subset\R^d$, the uniform strong estimate
		\begin{equation}\label{amb-mixed-bound}
			\mathcal M_{p,q}^{d,1}(\mu)\lesssim_{d,s,p,q}\CF
		\end{equation}
		holds precisely when $(p,q)=(1,\infty)$ or one of the conditions \nref{i}-\nref{ii} holds.
		\begin{itemize}
			\item [(i)] \phantomsection \label{i} If $2<s<d-1$ is noninteger, then
			\begin{equation}\label{eq-250}\beta x+ky>\beta,\quad x+(k-\alpha)y>\beta,\quad x+(k+1)y>1.\end{equation}
			
			\item [(ii)] \phantomsection \label{ii} If $s=j$ is an integer with $3\le j\le d-1$, then $x+jy>1$.
		\end{itemize}
	\end{theorem}

	\subsection{Sketch of the proof of Theorem \ref{amb-main-intermediate}}
	
	We use Littlewood--Paley decomposition (recall Subsection \ref{subsec2.2}) to reduce the desired
	mixed-norm bounds to estimates for individual annular pieces.
	The range $1\le q\le2$ follows directly from standard Fourier estimates and
	Bernstein's inequality. For $q>2$, we first derive
	diagonal estimates at the integer exponents $2$, $k+1$, and $k+2$ using mainly Theorem~\ref{ambsc-positive}.
	The non-trivial range is
	$1/(k+1)<\alpha<1/k$, which cannot be proved by simply interpolating the known diagonal estimates. Instead,
	we need an additional diagonal estimate at $r=1+1/\alpha$. It is this fractional estimate that needs the smoothed diagonal
	decay in Proposition \ref{ambinc-child}. We give the detailed proofs in Subsection \ref{amb-fractional-section}.

	\subsection{A planar annular Radon estimate}  
	
	In this part, $\chi$ is a smooth radial funtion with $\supp(\chi)\subset \{\xi\in\R^d: 1/2\leq |\xi|\leq2\}$. We recall the annular multiplier at scale $\delta\in(0,1/2)$ from Definition \ref{def:annular} that
	\begin{equation}\label{eq-mulipilier}
		\widehat{\Delta_\delta f}(\xi)=\chi(\delta\xi)\widehat f(\xi), \quad f\in\mathcal{S}(\mathbb{R}^d).
	\end{equation}
	We also write
	\begin{equation}\label{eq-Psi1}\Psi_\delta(x)=\delta^{-d}\widecheck{\chi}\big(\frac{x}{\delta}\big), \quad d\geq2.\end{equation}
	The following result is true for general signed measures.
	
	\begin{lemma}[Controlling line projections by plane projections]\label{lem:planar-annular}
		Let $2\le p<\infty$, let $\mu$ be a finite signed measure of total variation $W:=|\mu|(\R^d)$
		supported in a fixed ball in $\R^d$, then
		\begin{equation}\label{eq-220}
			\mathcal P_{p,1}^d(\Delta_\delta\mu)\lesssim_p
			\delta\,\mathcal P_{p,2}^d(\Delta_\delta\mu)+C_{N,p}W^p\delta^N, \quad \forall ~N>0.
		\end{equation}
	\end{lemma}
	
	\begin{proof}
		{\bf Step 1: two-dimensional case. } We first consider case $d=2$. Let $f_\delta=\nu*\Psi_\delta$. Then, for every $N>0$, we show that
		\begin{equation}\label{gendimsc-planar-gain}
			\int_{\Sph^1}\|\pi_e f_\delta\|_p^p\,\dd e
			\lesssim_p\delta\|f_\delta\|_{L^p(\R^2)}^p+C_{N,p}W^p\delta^N.
		\end{equation}
		For a function $g$ on $\R^2$, recall the planar Radon transform
		\[\mathcal Rg(e,t):=\int_{\{x\cdot e=t\}}g(x)\,\dd\mathcal H^1(x),\quad (e,t)\in\Sph^1\times\R.\]
		Thus $\mathcal Rg(e,\cdot)=\pi_e(g)$. Let $\chi$ be the annular multiplier defining $\Psi_\delta$. Choose a fixed radial function $\widetilde\chi\in C_c^\infty(\R^2\setminus\{0\})$
		such that
		\[\widetilde\chi\equiv1\quad\text{on a neighbourhood of }\supp\chi.\]
		Let $T_\delta$ be the Fourier multiplier $\widehat{T_\delta g}(\xi)=\widetilde\chi(\delta\xi)\widehat g(\xi)$. Since $\widehat{f_\delta}(\xi)=\chi(\delta\xi)\widehat\nu(\xi)$, we have $T_\delta f_\delta=f_\delta$. It would be useful to note that $\mathcal{R}(T_\delta g)(e,\cdot)=(\mathcal{F}^{-1}_\tau \widetilde{\chi}(\delta\tau e))\ast \mathcal{R}(g)(e,\cdot)$, where the convolution is taken in the $t$-variable..

		Let $\zeta\in C_c^\infty(\R^2)$ be a fixed spatial cutoff which is identically one on a neighbourhood of a ball containing $\supp\nu$. We first prove
		\begin{equation}\label{planar-localized-operator}
			\|\mathcal RT_\delta(\zeta g)\|_{L^p(\Sph^1\times\R)}
			\lesssim_p\delta^{1/p}\|g\|_{L^p(\R^2)},\quad 2\le p\le\infty.
		\end{equation}
		Although this estimate can be deduced from the classical $L^p$ regularity of Fourier integral operators, we provide an elementary proof. By density, we may assume that $g\in\mathcal S(\mathbb R^2)$. For $p=2$, 
		\[\|\mathcal RT_\delta(\zeta g)\|_2^2\sim\int_{\R^2}|\widetilde\chi(\delta\xi)|^2|\widehat{\zeta g}(\xi)|^2|\xi|^{-1}\,\dd\xi.\]
		Since $\widetilde\chi$ is supported in a fixed annulus, on the support of $\widetilde\chi(\delta\xi)$ one has $|\xi|\sim\delta^{-1}$. Hence
		\begin{equation}\label{eq-221}\|\mathcal RT_\delta(\zeta g)\|_2\lesssim\delta^{1/2}\|\zeta g\|_2\lesssim\delta^{1/2}\|g\|_2.\end{equation}
		For the $L^\infty$ endpoint, the spatial cutoff $\zeta$ is essential, as the Radon transform is not bounded on $L^\infty$ without spatial localization. Since every line intersects
		$\supp\zeta$ in a set of uniformly bounded length, we have		
		\[\|\mathcal R(\zeta g)\|_{L^\infty(\Sph^1\times\R)}\lesssim\|g\|_\infty.\]
		For each fixed $e\in\Sph^1$, the Fourier transform with respect to $t$-variable satisfies
		\[\mathcal F_t[\mathcal RT_\delta(\zeta g)(e,\cdot)](\tau)=\widetilde\chi(\delta\tau e)\,\mathcal F_t[\mathcal R(\zeta g)(e,\cdot)](\tau).\]
		Since $\widetilde\chi$ is radial, $\widetilde\chi(\delta\tau e)=\widetilde\chi(\delta|\tau|)$ and the $L^1(\R)$ norm of $\mathcal F_\tau^{-1}\bigl[\widetilde\chi(\delta\tau e)\bigr]$
		is bounded uniformly in $\delta$ and $e$. Young's convolution inequality therefore yields
		\begin{equation}\label{eq-222}\|\mathcal RT_\delta(\zeta g)\|_\infty\lesssim\|\mathcal R(\zeta g)\|_\infty\lesssim\|g\|_\infty.\end{equation}
		Applying the Riesz--Thorin interpolation theorem to \eqref{eq-221} and \eqref{eq-222} yields \eqref{planar-localized-operator}.
		
		Since $T_\delta f_\delta=f_\delta$, we write
		\[f_\delta=T_\delta(\zeta f_\delta)+T_\delta((1-\zeta)f_\delta).\]
		Applying \eqref{planar-localized-operator} with $g=f_\delta$, the first term satisfies
		\begin{equation}\label{eq-est1}
			\|\mathcal RT_\delta(\zeta f_\delta)\|_{L^p(\Sph^1\times\R)}
			\lesssim_p\delta^{1/p}\|f_\delta\|_p, \quad p\geq2.
		\end{equation}
		It remains to estimate the second term. Since $\nu$ is supported in the region where $\zeta=1$ and $\Psi_\delta$ is a Schwartz kernel (recall \eqref{eq-Psi1}), for every $L>0$,
		\[|(1-\zeta(z))f_\delta(z)|\le C_LW\delta^L(1+|z|)^{-L}.\]
		Indeed,
		\[f_\delta(z)=\int\Psi_\delta(z-y)\,\dd\nu(y),\]
		and for any $z\in\supp(1-\zeta)$ the distance $\dist(z,\supp\nu)\gtrsim1$. Since $\nu$ has bounded support, we infer $|z-y|\gtrsim 1+|z|$ for $y\in\supp \nu$. The claimed estimate therefore follows from the Schwartz decay of $\Psi_\delta$, after increasing the decay order if necessary. Consequently, for $L$ sufficiently large,
		\[|\mathcal R((1-\zeta)f_\delta)(e,t)|\lesssim_LW\delta^L(1+|t|)^{-L+1},\]
		uniformly in $e\in\Sph^1$, and hence
		\[\|\mathcal R((1-\zeta)f_\delta)\|_{L^p(\Sph^1\times\R)}\lesssim_{L,p}W\delta^L.\]
		Since the $L^1(\R)$ norm of $\mathcal F_\tau^{-1}\bigl[\widetilde\chi(\delta\tau e)\bigr]$
		is bounded uniformly in $\delta$ and $e$, we infer
		\begin{equation}\label{eq-est2}
			\|\mathcal RT_\delta((1-\zeta)f_\delta)\|_{L^p(\Sph^1\times\R)}\leq \|\mathcal F_\tau^{-1}[\widetilde\chi(\delta\tau e)]\|_1\cdot\|\mathcal R((1-\zeta)f_\delta)\|_p\lesssim_{L,p}W\delta^L.
		\end{equation}
		Combining \eqref{eq-est1} and \eqref{eq-est2}, we obtain
		\[\|\mathcal Rf_\delta\|_{L^p(\Sph^1\times\R)}\lesssim_p\delta^{1/p}\|f_\delta\|_p+C_{L,p}W\delta^L.\]
		Taking the $p$th power,
		\[\|\mathcal Rf_\delta\|_{L^p(\Sph^1\times\R)}^p \lesssim_p\delta\|f_\delta\|_p^p+C_{L,p}W^p\delta^{Lp}.\]
		Choosing $L$ so that $Lp\ge N$, this proves \eqref{gendimsc-planar-gain}.
		
		{\bf Step 2: higher-dimensional case. }
		For the higher-dimensional estimate \eqref{eq-220}, set
		\[\nu_H:=(P_H)_\#\mu, \quad H\in\Gr(d,2).\]
		Then $\nu_H$ is a finite signed measure on $H\simeq\mathbb R^2$,
		supported in a fixed ball in $H$, with total variation
		$|\nu_H|(H)\leq|\mu|(\R^d)=W$. Since the multiplier defining $\Delta_\delta$ is radial,
		\[(P_H)_\#(\Delta_\delta\mu)=\Delta_\delta^H\nu_H,\]
		where $\Delta_\delta^H$ denotes the annular multiplier restricted to $H$. Note that $P_L\circ P_H=P_L$ if $L\subset H$. Applying the planar estimate \eqref{gendimsc-planar-gain} inside $H$ gives
		\[\int_{\Gr(H,1)}\|(P_L)_\#(\Delta_\delta\mu)\|_p^p\,\dd\gamma_{H,1}(L)\lesssim_p\delta\|(P_H)_\#(\Delta_\delta\mu)\|_p^p+C_{N,p}W^p\delta^N.\]
		Finally, average over $H\in\Gr(d,2)$ and use Lemma \ref{lem:invariant-flag}, hence
		\[\mathcal P_{p,1}^d(\Delta_\delta\mu)\lesssim_p\delta\,\mathcal P_{p,2}^d(\Delta_\delta\mu)+C_{N,p}W^p\delta^N.\]
	\end{proof}

	\subsection{Integer diagonal estimates of annular pieces}\label{sub-integer}
	
	The following three integer diagonal projection estimates will mainly be used for the mixed-norm estimates when $\alpha\in(0,1/k)$.
	
	\begin{lemma}[Integer diagonal estimates]\label{ambsc-integer}
		Let $s,\alpha,k$ be as in \eqref{eq-parameters} and $\delta\in (0,1/2)$. Let $\mu\in\mathbb{M}_s(\R^d)$ with constant $C_F>0$ and support in $B(0,1)\subset\R^d$. Assume additionally $0<\alpha<1/k$. Then for any $\eps>0$ we have
		\begin{align}
			\mathcal P^d_{2,1}(\Delta_\delta\mu)&\lesssim \|\mu\|\CF\delta^{s-1},\label{ambsc-a2}\\
			\mathcal P^d_{k+1,1}(\Delta_\delta\mu)&\lesssim_{\eps}\|\mu\|\CF^k\delta^{k\alpha-\eps},\label{ambsc-ak1}\\
			\mathcal P^d_{k+2,1}(\Delta_\delta\mu)&\lesssim_{\eps}\|\mu\|\CF^{k+1}\delta^{\min\{0,(k+1)\alpha-1\}-\eps}.\label{ambsc-ak2}
		\end{align}
	\end{lemma}
	
	\begin{remark}\label{rmk-intgermoment}
		When $\alpha<1/(k+1)$, the powers of $\delta$ in the three estimates above lie on the same line $\gamma(u)=k+1-\alpha-\beta u$ by taking $u=2,k+1, k+2$.
	\end{remark}

	\begin{proof}
		First, \eqref{ambsc-a2} is exactly \eqref{eqq-702}. The remaining two estimates are corollaries of Theorem \ref{ambsc-positive}. Write $\beta=1-\alpha$, $n=k-\ell+3$ and recall from \eqref{ambsc-threshold} that $M_\ell=\min\{n,1+(n-2)/\beta\}$.
		Let $\phi$ be a fixed nonnegative smooth compactly supported probability kernel and put $\mu_\delta=\mu*\phi_\delta$. Note that
		\[\|\mu_\delta\|_\infty\lesssim C_F\delta^{s-d}, \quad \|\mu_\delta\|= \|\mu\|.\]
		For every $n-1<u<M_\ell$, the estimate \eqref{eq-117} and Theorem~\ref{ambsc-positive} give
		\[\mathcal P^d_{n,\ell}(\mu_\delta)\lesssim\CF^{n-u}\delta^{-\beta(n-u)}\mathcal P^d_{u,\ell}(\mu_\delta)\lesssim
		\|\mu\|\CF^{n-1}\delta^{-\beta(n-u)}.\]
		Now choose $u<M_\ell$ sufficiently close to $M_\ell$ that $\beta(M_\ell-u)<\eps$.
		Since
		\[-\beta(n-M_\ell)=\min\{0,(k-\ell+2)\alpha-1\},\]
		we obtain
		\begin{equation}\label{ambsc-positive-integer}
			\mathcal P^d_{n,\ell}(\mu_\delta)\lesssim_\eps \|\mu\|\CF^{n-1}\delta^{\min\{0,(k-\ell+2)\alpha-1\}-\eps}.
		\end{equation}
		Recall from \eqref{eq-mulipilier} that $\Delta_\delta \mu(x)=\mu\ast \Psi_\delta(x)$.
		Since $\Psi$ is a Schwarz function and $\mu$ is positive, we may control $|\Delta_\delta \mu|$ by a dyadic sum
		\[|\Delta_\delta \mu|\lesssim_N\sum_{j\geq0}2^{-jN}\mu\ast\phi_{c2^{j}\delta}.\]
		Therefore, use Minkowski inequality, apply \eqref{ambsc-positive-integer} to each $\mu\ast\phi_{c2^{j}\delta}$ and sum all the estimates, then we can get
		\begin{equation}\label{eq-230}
			\mathcal P^d_{n,\ell}(\Delta_\delta \mu)\lesssim_\eps \|\mu\|\CF^{n-1}\delta^{\min\{0,(k-\ell+2)\alpha-1\}-\eps}.
		\end{equation}
		
		Now we prove the integer diagonal estimates. For $\ell=1$ one has $n=k+2$, so \eqref{eq-230} gives
		\[\mathcal P^d_{k+2,1}(\Delta_\delta\mu)\lesssim_\eps \|\mu\|\CF^{k+1}\delta^{\min\{0,(k+1)\alpha-1\}-\eps},\]
		which proves \eqref{ambsc-ak2}. 
		For $\ell=2$ one has $n=k+1$. Since $\alpha<1/k$, \eqref{eq-230} gives
		\[
		\mathcal P^d_{k+1,2}(\Delta_\delta\mu)
		\lesssim_\eps
		\|\mu\|\CF^k\delta^{k\alpha-1-\eps}.
		\]
		Applying Lemma~\ref{lem:planar-annular} with $p=k+1$ yields
		\[
		\mathcal P^d_{k+1,1}(\Delta_\delta\mu)
		\lesssim
		\delta\,\mathcal P^d_{k+1,2}(\Delta_\delta\mu)
		+C_N\|\mu\|^{k+1}\delta^N.
		\]
		Finally, \eqref{ambsc-ak1} follows by choosing $N$ large and using $\|\mu\|\lesssim\CF$.
		
	\end{proof}

\subsection{A fractional annular diagonal estimate}\label{amb-fractional-section}

In this subsection we establish the fractional diagonal estimate needed in the case $1/(k+1)<\alpha<1/k$. We first control the smoothed line
projections of hyperplane slices of $\mu_\delta$ by decomposing the slices
according to their local Frostman coefficients. We then transfer this estimate
to the plane projections of $\Delta_\delta\mu$ and apply
Lemma~\ref{lem:planar-annular} to obtain the desired line projection estimate.

\begin{theorem}[Fractional diagonal decay]\label{amb-fractional-theorem}
	Let $\delta\in (0,1/2)$. Let $k\geq2$ and $d\geq k+2$ be integers, and let
	\[s=k+\alpha,\quad \frac1{k+1}<\alpha<\frac1k,
	\quad r=1+\frac1\alpha\in(k+1,k+2).\]
	Let $\mu\in\mathbb M_s(\R^d)$ have Frostman constant $C_F$ and support
	in $B(0,1)$. Then, for every $\epsilon\in(0,1)$,
	\begin{equation}\label{amb-fractional-target}
		\mathcal P^d_{r,1}(\Delta_\delta\mu)
		\lesssim_{d,k,\alpha,\epsilon}
		\|\mu\|C_F^{r-1}\delta^{k+2-r-\epsilon}.
	\end{equation}
	The implicit constant may also depend on the fixed annular multiplier.
\end{theorem}

In the sequel, $\mu_\delta=\mu*\phi_\delta$ is the positive regularisation, where $0\le\phi\in C_c^\infty(\R^d)$ is a fixed radial probability kernel with support in $B(0,1)\subset \R^d$. For $(e,a)\in\Sph^{d-1}\times\R$, write
\[H_{e,a}=e^\perp+ae,\quad \nu_{e,a}=\mu_\delta\,\mathcal H^{d-1}|_{H_{e,a}}.\]

\begin{lemma}[Averaged slice estimate]\label{fracsl-decomposition}
	Let $\delta\in(0,1/2)$. Let $\mu,s,k,\alpha,r$ be as in Theorem~\ref{amb-fractional-theorem}. Let $0\leq\psi\in C_c^\infty(\R^{d-1})$ be a fixed radial probability kernel
	supported in $B(0,1)\subset\R^{d-1}$. Then, for every $\epsilon\in(0,1)$,
	\begin{equation}\label{amb-slice-moment}
		\int_{\Sph^{d-1}}\int_\R
		\mathcal P_{r,1}^{d-1}(\nu_{e,a}*\psi_\delta)
		\,\dd a\,\dd\mathcal H^{d-1}(e)
		\lesssim_{d,k,\alpha,\phi,\psi,\epsilon}
		\|\mu\|C_F^{r-1}\delta^{k+1-r-\epsilon}.
	\end{equation}
	Here each affine hyperplane is identified isometrically with $\R^{d-1}$,
	and convolution is taken within that hyperplane.
\end{lemma}

\begin{proof}
	Set $t=s-1$. Since $\alpha>1/(k+1)$, we have
	\[
	r<M_1=\min\left\{k+2,1+\frac{k}{1-\alpha}\right\}=k+2.
	\]
	Let $\sigma$ be the restriction of $\mu$ to a ball of radius $R\le1$. We claim that
	\begin{equation}\label{ambsc-local-r}
		\mathcal P^d_{r,1}(\sigma)
		\lesssim \|\sigma\|C_F^{r-1}R^{t(r-1)}.
	\end{equation}
	Indeed, applying Theorem~\ref{ambsc-positive} with $(u,\ell)=(r,1)$ yields
	\begin{equation}\label{eq-233}\mathcal P^d_{r,1}(\mu)\lesssim \|\mu\| C_F^{r-1}.\end{equation}
	Now let $\sigma$ be supported in a ball $B(x_0,R)$, $R\le1$, and
	let $\widetilde\sigma$ be its pushforward under the map $x\mapsto ({x-x_0})/{R}$. 
	Then $\|\widetilde\sigma\|=\|\sigma\|$ and its Frostman constant is at most $\CF R^s$. Consequently, by applying \eqref{eq-233} to $\widetilde\sigma$, we get
	\[\mathcal P^d_{r,1}(\sigma)=R^{1-r}\mathcal P^d_{r,1}(\widetilde\sigma)
	\lesssim R^{1-r}\|\sigma\|(\CF R^s)^{r-1}=\|\sigma\|C_F^{r-1}R^{t(r-1)}.\]	
	
	The regularisation $\mu_\delta$ has mass $\|\mu\|$, is supported in a fixed
	ball, is $s$-Frostman with constant $O(C_F)$, and satisfies
	$\|\mu_\delta\|_\infty\lesssim C_F\delta^{s-d}$. For $x\in H_{e,a}$, set
	\[
	A_{e,a}(x):=C_F+\max_{\substack{R\text{ dyadic}\\\delta\leq R\leq R_0}}
	R^{-t}\nu_{e,a}(B(x,R)),
	\]
	where $R_0\geq1$ is a fixed dyadic radius larger than the diameter of $\supp\mu_\delta$. If $0<\rho<\delta$, 
	\[
	\rho^{-t}\nu_{e,a}(B(x,\rho))
	\lesssim C_F\delta^{s-d}\rho^{d-1-t}
	=C_F(\rho/\delta)^{d-s}\leq C_F.
	\]
	For larger radii $\rho\ge\delta$, dyadic rounding and bounded support give the same bound
	with $C_F$ replaced by $A_{e,a}(x)$, up to a constant. Thus, for
	$x\in\supp\nu_{e,a}$ and $\rho>0$,
	\begin{equation}\label{eq:slice-local-frostman}
		\nu_{e,a}(B(x,\rho))\lesssim A_{e,a}(x)\rho^t.
	\end{equation}
	
	We estimate the average of $A_{e,a}^{r-1}$ over the slices. Fix a dyadic
	$R\in[\delta,1]$. For each $Q\in\mathcal D_R(\R^d)$, let $Q^*$ be a fixed
	enlargement such that $B(x,R)\subset Q^*$ whenever $x\in Q$, and set
	$\sigma_Q=\mu_\delta\mathbf1_{Q^*}$. By definition,
	$\nu_{e,a}(Q^*)=\pi_e(\sigma_Q(a))$.
	Writing $\dd e=\dd\mathcal H^{d-1}(e)$, we infer
	\begin{align*}
		&\int_{\Sph^{d-1}}\int_\R\int
		[R^{-t}\nu_{e,a}(B(x,R))]^{r-1}
		\dd\nu_{e,a}(x)\dd a\dd e\\
		&\quad\leq R^{-t(r-1)}\int_{\Sph^{d-1}}\int_\R
		\sum_Q\nu_{e,a}(Q)\nu_{e,a}(Q^*)^{r-1}\dd a\dd e\\
		&\quad\lesssim R^{-t(r-1)}\sum_Q\mathcal P^d_{r,1}(\sigma_Q)
		\lesssim C_F^{r-1}\sum_Q\|\sigma_Q\|
		\lesssim \|\mu\|C_F^{r-1},
	\end{align*}
	where we used $Q\subset Q^*$, \eqref{ambsc-local-r}, and bounded overlap
	of the enlarged cubes. Since the maximum in $A_{e,a}$ involves only
	$O(|\log\delta|)$ scales, and 
	$\int_\R\|\nu_{e,a}\|\dd a=\|\mu\|$, it follows that
	\begin{equation}\label{amb-local-frostman-moment}
		\int_{\Sph^{d-1}}\int_\R\int A_{e,a}(x)^{r-1}
		\,\dd\nu_{e,a}(x)\dd a\dd e
		\lesssim |\log\delta|\|\mu\|C_F^{r-1}.
	\end{equation}
	
	For each $(e,a)$, decompose $\nu_{e,a}=\sum_{j\geq0}\nu_{e,a,j}$, where
	$\nu_{e,a,j}$ is the restriction of $\nu_{e,a}$ to
	\[\{x:2^jC_F\leq A_{e,a}(x)<2^{j+1}C_F\}. \]
	By \eqref{eq:slice-local-frostman}, each $\nu_{e,a,j}$ is $t$-Frostman with
	constant $C_j\sim 2^jC_F$: if $\nu_{e,a,j}(B(z,\rho))>0$, choose a point
	$x$ of the corresponding level in $B(z,\rho)\cap\supp\nu_{e,a}$ to obtain
	\[
	\nu_{e,a,j}(B(z,\rho))\leq\nu_{e,a}(B(x,2\rho))
	\lesssim 2^jC_F\rho^t.
	\]
	Since $\|\mu_\delta\|_\infty\lesssim C_F\delta^{s-d}$,
	we have
	\[
	R^{-t}\nu_{e,a}(B(x,R))
	\lesssim C_F\delta^{s-d}R^{d-s}
	\lesssim C_F\delta^{s-d}.
	\]
	Consequently, $A_{e,a}(x)\lesssim C_F\delta^{s-d}$, thus
	$j\lesssim|\log\delta|$. Moreover,
	\[
	\sum_j\|\nu_{e,a,j}\|C_j^{r-1}
	\lesssim\int A_{e,a}(x)^{r-1}\,\dd\nu_{e,a}(x).
	\]
	
	Since $d-1\geq k+1$ and $t=k-1+\alpha$, Proposition~\ref{ambinc-child}
	applies to each $\nu_{e,a,j}$ after identifying $H_{e,a}$ with $\R^{d-1}$.
	Using that proposition
	with $\epsilon/2$ in place of $\epsilon$ and H\"older's inequality
	for the sum of projected densities gives
	\begin{align*}
		\mathcal P_{r,1}^{d-1}(\nu_{e,a}*\psi_\delta)
		&\lesssim |\log\delta|^{r-1}
		\sum_j\mathcal P_{r,1}^{d-1}(\nu_{e,a,j}*\psi_\delta)\\
		&\lesssim_\epsilon |\log\delta|^{r-1}\delta^{k+1-r-\epsilon/2}
		\sum_j\|\nu_{e,a,j}\|C_j^{r-1}\\
		&\lesssim_\epsilon |\log\delta|^{r-1}\delta^{k+1-r-\epsilon/2}
		\int A_{e,a}(x)^{r-1}\,\dd\nu_{e,a}(x).
	\end{align*}
	Integrating in $(e,a)$ and applying \eqref{amb-local-frostman-moment}, we obtain
	\eqref{amb-slice-moment}, since
	$|\log\delta|^r\lesssim_\epsilon\delta^{-\epsilon/2}$.
\end{proof}

\begin{proof}[Proof of Theorem~\ref{amb-fractional-theorem}]
	Recall $\mu_\delta=\mu\ast\phi_\delta$ and $\widehat{\Delta_\delta\mu}(\xi)=\chi(\delta\xi)\widehat\mu(\xi)$, where $\supp\chi \subset \{1/2\le |\xi|<2\}$.
	Let $\psi$ be as in Lemma~\ref{fracsl-decomposition}, and let
	\[\varphi=\pi_\omega(\psi), \quad \omega\in\mathbb S^{d-2}.\]
	By using Lemma \ref{lem:projection-density} and radiality of $\psi$, we know $\varphi$ is independent of $\omega$.
	Since $\widehat\phi(0)=\widehat\varphi(0)=1$,
	by continuity we may choose a fixed $c\in(0,1)$
	sufficiently small that
	\[
	|\widehat\phi(c\xi)|\geq 1/2
	\quad\text{and}\quad
	|\widehat\varphi(c\tau)|\geq 1/2
	\]
	for all $\xi\in B(0,2)\subset\R^d$
	and $\tau\in[-2,2]$, respectively. Set $h=c\delta$ and take
	$\nu_{e,a}$ to be the slices of $\mu_h$ as in Lemma~\ref{fracsl-decomposition}
	with $h$ in place of $\delta$.
	
	Fix an orthonormal pair $(e,\omega)$ in $\R^d$ and set
	$V=\operatorname{span}\{e,\omega\}$. For $(a,b)\in\R^2$, write
	\[g_{e,\omega}(a,b)=\pi_\omega(\nu_{e,a}*\psi_h)(b),\]
	where the projection is taken within the hyperplane $H_{e,a}$. Moreover, Since $\pi_\omega\nu_{e,a}(b)=(\mu_h)_V(ae+b\omega)$
	and $\pi_\omega\psi_h=\varphi_h$, we have
	\[
	g_{e,\omega}(a,b)
	=\int_\R(\mu_h)_V(ae+(b-v)\omega)
	\varphi_h(v)\dd v.
	\]
	For fixed $(e,\omega)$, write $F(a,b):=(P_V)_\#(\mu_h)(ae+b\omega)$. Since
	$\{e,\omega\}$ is an orthonormal basis of $V$,
	by a change of variables, we have
	\[
	\begin{aligned}
	\widehat F(\tau_1,\tau_2)&=\int_{\R^2}(\mu_h)_V(ae+b\omega)
	e^{-2\pi i(a\tau_1+b\tau_2)}\dd a\dd b\\
	&=\int_V(\mu_h)_V(x)e^{-2\pi i x\cdot(\tau_1e+\tau_2\omega)}\dd\mathcal H^2(x)\\
	&=\widehat{(\mu_h)_V}(\tau_1e+\tau_2\omega)=\widehat\mu(\tau_1e+\tau_2\omega)
	\widehat\phi(h(\tau_1e+\tau_2\omega)).
	\end{aligned}
	\]
	Since $g_{e,\omega}(a,b)=F(a,\cdot)\ast\varphi_h(b)$ (convolution w.r.t. variable $b$), the identity above implies
	\[
	\widehat g_{e,\omega}(\tau_1,\tau_2)
	=\widehat\mu(\tau_1e+\tau_2\omega)
	\widehat\phi(h(\tau_1e+\tau_2\omega))
	\widehat\varphi(h\tau_2).
	\]
	By the choice of $c$, the multiplier
	\[
	m(\tau_1,\tau_2):=
	\frac{\chi(\tau_1,\tau_2,0,\ldots,0)}
	{\widehat\phi(c\tau_1,c\tau_2,0,\ldots,0)
		\widehat\varphi(c\tau_2)}
	\]
	belongs to $C_c^\infty(\R^2)$ with support on $B(0,2)\subset\R^2$.

	Since $h=c\delta$, by the radiality of $\chi$ and $\phi$
	and the Fourier-slicing identity, we have
	\[\begin{aligned}
	m(\delta\tau_1,\delta\tau_2)\widehat g_{e,\omega}(\tau_1,\tau_2)
	=\chi(\delta(\tau_1e+\tau_2\omega))\widehat\mu(\tau_1e+\tau_2\omega)
	=\widehat{(\Delta_\delta\mu)_V}(\tau_1e+\tau_2\omega).\end{aligned}\]
	Taking the inverse Fourier transform gives
	\[(\Delta_\delta\mu)_V(ae+b\omega)=\big[(\widecheck m)_\delta*g_{e,\omega}\big](a,b),\]
	where the convolution is taken in $\R^2$ and
	$(\widecheck m)_\delta(a,b)
	=\delta^{-2}\widecheck m(a/\delta,b/\delta)$.
	Since
	\[\|(\widecheck m)_\delta\|_{L^1(\R^2)}=\|\widecheck m\|_{L^1(\R^2)}<\infty,\]
	Young's convolution inequality yields
	\[\|(\Delta_\delta\mu)_V\|_{L^r(V)}^r\lesssim
	\int_\R\int_\R |g_{e,\omega}(a,b)|^r\dd b\dd a.\]
	Averaging over $e\in\Sph^{d-1}$ and
	$\omega\in e^\perp\cap\Sph^{d-1}$, and using
	rotation invariance, we obtain
	\[\mathcal P^d_{r,2}(\Delta_\delta\mu)\lesssim\int_{\Sph^{d-1}}\int_\R
	\mathcal P_{r,1}^{d-1}(\nu_{e,a}*\psi_h)\dd a\dd\mathcal H^{d-1}(e).\]
	Applying \eqref{amb-slice-moment} at scale $h=c\delta$ gives
	\begin{equation}\label{eq:annular-rank-two}
		\mathcal P^d_{r,2}(\Delta_\delta\mu)
		\lesssim_\epsilon
		\|\mu\|C_F^{r-1}\delta^{k+1-r-\epsilon}.
	\end{equation}
	Finally, Lemma~\ref{lem:planar-annular} with $p=r$
	yields
	\[\begin{aligned}
	\mathcal P^d_{r,1}(\Delta_\delta\mu)\lesssim\delta\mathcal P_{r,2}(\Delta_\delta\mu)
	+C_N\|\mu\|^r\delta^N \stackrel{\eqref{eq:annular-rank-two}}{\lesssim_\epsilon}
	\|\mu\|C_F^{r-1}\delta^{k+2-r-\epsilon},\end{aligned}\]
	where we used $\|\mu\|\lesssim C_F$ and chose $N>k+2-r$.
	This proves \eqref{amb-fractional-target}.
\end{proof}

\subsection{Finite mixed-norm ranges for the intermediate case}
	
	We are ready to give the full characterization of finite $(p,q)$-ranges for the case $s\in(2,d-1]$ with integer $d\geq3$. Recall 
	\[k=\lfloor s\rfloor\in [2,d-2], \quad s=k+\alpha, ~\beta=1-\alpha.\]

\subsection*{Proof of Theorem \ref{amb-main-intermediate}}
	For $(e,t)\in\mathbb S^{d-1}\times \R$, write
	$g_\delta(e,t):=\pi_e(\Delta_\delta\mu)(t)$. 
	We first dispose of the range $1\le q\le2$, which is independent
	of the value of $\alpha$. Indeed,
	spatial interpolation between \eqref{eqq-707} and $\mathcal{M}^{d,1}_{1,1}(\mu)=\|\mu\|$ directly yields
	\begin{equation}\label{class-small-q-mass}
		\mathcal M^{d,1}_{p,q}(\mu)
		\lesssim
		\|\mu\|^{(1+1/p)/2}
		\CF^{(1-1/p)/2},
		\qquad 1\le q\le2,~~1\leq p\leq \infty.
	\end{equation}
	Hence it remains to consider $q>2$. Note that the conditions in \eqref{eq-250} are the first two inequalities when $0<\alpha\le1/(k+1)$, the last two when
	$1/(k+1)<\alpha<1/k$, and just the last when $1/k\le\alpha<1$. Therefore, in the sequel, we split the proof according to the value of $\alpha$ in {\bf Case 1-3}. Also, by Lemma \ref{lem:annular-reduction}, it suffices to show positive decay for every annular pieces $\Delta_\delta\mu$ of $\mu$.
	
	\medskip
	\noindent
	{\bf{Case 1: $0<\alpha\leq1/(k+1)$.}}
	
	By Remark \ref{rmk-intgermoment}, the three integer estimates in Proposition~\ref{ambsc-integer} lie on the same affine line in this case, i.e., the power of $\delta$ can be expressed as
	\[\gamma(u)=(k+1-\alpha)-\beta u, \quad u=2, ~k+1, ~k+2.\]
	Interpolation or H\"older's inequality therefore gives, for $2\le u\le k+2$,
	\begin{equation}\label{amb-scalar-lower}
		\mathcal P_{u,1}^d(\Delta_\delta\mu)
		\lesssim_\eps
		\|\mu\|\CF^{u-1}
		\delta^{k+1-\alpha-\beta u-\eps}.
	\end{equation}
	For $1<u<2$, interpolation between $\mathcal{P}_{2,1}^d(\Delta_\delta\mu)$ with $\mathcal{P}^d_{1,1}(\Delta_\delta\mu)$ (\eqref{eqq-701}) gives 
	\begin{equation}\label{eq-caseu12}
		\mathcal P^d_{u,1}(\Delta_\delta\mu)\lesssim\|\mu\|C_F^{u-1}\delta^{(s-1)(u-1)}, \quad u\in (1,2).
	\end{equation}
	Note that the power of $\delta$ is positive when $1<u<m_1$, where $m_1:=1+k/\beta\leq k+2$.

	Suppose first that $2\le q\le p\le\infty$, so $x\le y$. Since
	\[(x+(k-\alpha)y-\beta)-(\beta x+ky-\beta)=\alpha(x-y)\le0,\]
	condition \eqref{eq-250} is dominated by $x+(k-\alpha)y>\beta$. One-dimensional Bernstein inequality and \eqref{amb-scalar-lower} give
	\[\int_{\Sph^{d-1}}\|g_\delta(e,\cdot)\|_p^q\dd e\lesssim \delta^{q/p-1}\mathcal{P}^d_{q,1}(\Delta_\delta\mu) \lesssim_\eps\|\mu\|\CF^{q-1}\delta^{k-\alpha-\beta q+q/p-\eps}.\]
	The exponent is positive by using the condition $x+(k-\alpha)y>\beta$ and choosing $\epsilon$ small enough. Notice that, since $x\le y$ and $x+(k-\alpha)y>\beta$ imply $q<m_1$, the diagonal estimate used above lies within its proved range.
	
	Now suppose $1<p\le q<\infty$, so $x\ge y$. Then also condition \eqref{eq-250} is dominated by 
	\[\beta x+ky>\beta.\]
	Put $u=1+(1-x)/y$ and $\lambda=uy$. Then $\lambda\le1$ and
	\[(x,y)=(1-\lambda)(1,0)+\lambda(1/u,1/u).\]
	Since $\beta x+ky>\beta$, we have $u<m_1$. Interpolating $\mathcal{M}^{d,1}_{1,\infty}(\Delta_\delta\mu)$ with $\mathcal{P}^d_{u,1}(\Delta_\delta\mu)$ (\eqref{amb-scalar-lower} when $u\geq2$ and \eqref{eq-caseu12} when $1<u<2$) and choosing $\epsilon$ small enough gives positive decay for $\mathcal{M}^{d,1}_{p,q}(\Delta_\delta\mu)$.

	\medskip
	\noindent
	{\bf{Case 2: $1/(k+1)<\alpha<1/k$.}}
	
	In this case, the power of $\delta$ in \eqref{ambsc-ak2} becomes $-\epsilon$. Recall $r=1+1/\alpha\in (k+1,k+2)$. 
	We first interpolate \eqref{ambsc-a2} with the fractional estimate
	\eqref{amb-fractional-target} at $u=r$, then interpolate \eqref{ambsc-ak2} with \eqref{amb-fractional-target} at $u=r$. This gives us
	\begin{equation}\label{amb-scalar-middle}
		\mathcal P^d_{u,1}(\Delta_\delta\mu)
		\lesssim_\eps
		\|\mu\|\CF^{u-1}
		\delta^{\gamma_0(u)-\eps},
		\qquad 2\le u\le k+2,
	\end{equation}
	where
	\[\gamma_0(u)=\begin{cases}k+1-\alpha-\beta u,
		& 2\le u\le r,\\[2mm]
		k+2-u,
		& r\le u\le k+2.\end{cases}\]
	Note that the two affine functions meet exactly at $r=1+1/\alpha$. Together with the estimate \eqref{eq-caseu12} for $1<u<2$, this gives positive $\delta$-decay for every $1<u<k+2$.
	
	Suppose first that $2\le q\le p\le\infty$, so $x\le y$.
	Bernstein and \eqref{amb-scalar-middle} give
	\[\int_{\Sph^{d-1}}\|g_\delta(e,\cdot)\|_p^q\dd e\lesssim \delta^{q/p-1}\mathcal{P}^d_{q,1}(\Delta_\delta\mu)
	\lesssim_\eps
	\|\mu\|\CF^{q-1}
	\delta^{
		\min\{
		k+1-q+q/p,\,
		k-\alpha-\beta q+q/p
		\}
		-\eps}.
	\]
	The annular gain is positive precisely when
	\[x+(k+1)y>1\quad \text{and} \quad x+(k-\alpha)y>\beta.\]
	The first inequality and $x\le y$ also imply $q<k+2$, so again only proved diagonal estimates are used.
	
	Now suppose $1<p< q<\infty$ (note \eqref{eq-250} rules out $q=\infty$), so $x> y$, and define
	$u=1+({1-x})/{y}$. 
	Since $x+(k+1)y>1$, $u<k+2$. 
	Interpolating \eqref{eqq-701} with \eqref{amb-scalar-middle} when
	$u\ge2$, and with the preceding diagonal estimate \eqref{eq-caseu12} when
	$1<u<2$, gives positive decay for $\mathcal{M}^{d,1}_{p,q}(\Delta_\delta\mu)$,
	after choosing $\epsilon>0$ sufficiently small. Note that we only need the inequality $x+(k+1)y>1$ as it dominates condition \eqref{eq-250} in this case.

	\medskip
	\noindent
	{\bf{Case 3: $1/k\le\alpha<1$.}} 
	
	In this case, condition \eqref{eq-250} is dominated by $x+(k+1)y>1$. Now we choose $\alpha'$ close to $1/k$ such that
	\[\frac1{k+1}<\alpha'<\frac1k\leq \alpha.\]
	At the limiting value $\alpha'=1/k$,
	\[x+\left(k-\frac1k\right)y-\left(1-\frac1k\right)=\frac{k-1}{k}[x+(k+1)y-1]+\frac{x}{k}>0.\]
	Hence, for $\alpha'<1/k$ sufficiently close to $1/k$, this inequality also remains strict if replacing $1/k$ by $\alpha'$. Since an $s$-Frostman measure on a
	fixed bounded set is also $(k+\alpha')$-Frostman with Frostman constant $O(C_F)$, {\bf Case 2} applies
	with $\alpha'$ in place of $\alpha$. We conclude that every
	pair satisfying $x+(k+1)y>1$ is admissible when $1/k\le\alpha<1$. 
	
	\medskip
	\noindent
	{\bf{Case 4: $s\in (2,d-1]$ is an integer.}} 
	
	This follows from the same argument as {\bf Case 3}. For $s=j$ with $3\le j\le d-1$, set $k'=j-1$
	and choose $\alpha'<1/k'$ sufficiently close to $1/k'$.
	Since $\mu$ is also a $(k'+\alpha')$-Frostman measure
	with Frostman constant $O(C_F)$, we may again apply
	{\bf Case 2}. Indeed, the first inequality is $x+jy>1$,
	while the second inequality follows from
	\[
	x+\left(k'-\frac1{k'}\right)y
	-\left(1-\frac1{k'}\right)
	=
	\frac{k'-1}{k'}[x+jy-1]+\frac{x}{k'}>0.
	\]
	Thus both conditions remain strict for $\alpha'$
	sufficiently close to $1/k'$, proving the integer case and also finishing the proof of Theorem \ref{amb-main-intermediate}.

	\section{Upper case $s\in (d-1,d)$}\label{sec:upper-case}
	
	In this part, we will prove the following characterization result for the upper case.
	
	\begin{proposition}[Finite $(p,q)$-norm ranges for upper case]\label{pro-uppercase}
		Let $d\ge3$, $s\in(d-1,d)$, and write $b=d-s$, $x=1/p$ and $y=1/q$ with $1/\infty=0$. Then the uniform estimate \[\mathcal M^{d,1}_{p,q}(\mu)\lesssim_{d,s,p,q}\CF\]
		holds for every $\mu\in\mathbb{M}_s(\R^d)$ with constant $C_F$ and support in $B(0,1)\subset\R^d$ if  
		\begin{equation}\label{eq-160}
			bx+(d-1)y>b,\quad x+(d-2+b)y>b.
		\end{equation}
	\end{proposition}
	
	\begin{proof}	
		Note that $b=d-s\in(0,1)$. \cite[Theorem 1.2]{DOV} already gave 
		\[\mathcal{P}^d_{u,1}(\mu)<\infty \quad \text{if}\quad 1\le u<1+(d-1)/b.\]
		But we need to record a mass-dependence version, so instead we apply \cite[Proposition~10.1]{Liu}. Indeed, for $2\leq u <1+(d-1)/b$, choose
		$\beta_0<s$ sufficiently close to $s$ such that
		$\tau=1+(u-2)(d-\beta_0)<s$, then Liu's estimate gives
		\begin{equation}\label{eq-161}\mathcal P^d_{u,1}(\mu)\lesssim I_\tau(\mu) \sup_x U_{\beta_0}(\mu)(x)^{u-2}\lesssim \|\mu\|\CF^{u-1}.\end{equation}
		For $1\le u<2$, interpolating case $u=2$ in \eqref{eq-161} with \eqref{eqq-705} gives the same estimate.

		When $p\le q$, \eqref{eq-160} is dominated by $bx+(d-1)y>b$. Let 
		\[\frac{1}{p}=\frac{1-\theta}{1}+\frac{\theta}{u}, \quad \frac{1}{q}=\frac{\theta}{u}, ~~\text{where} ~~ u<1+(d-1)/b.\]
		Note that $u<1+(d-1)/b$ is equivalent to $bx+(d-1)y>b$. 
		Hence interpolation between $\mathcal{M}^{d,1}_{u,u}(\mu)$ (where $1\le u<1+(d-1)/b$) and $\mathcal{M}^{d,1}_{1,\infty}(\mu)$ gives the desired estimate.

		When $2\le q< p\leq\infty$, \eqref{eq-160} is dominated by $x+(d-2+b)y>b$.
		Under this restriction, \cite[Proposition~10.1]{Liu} gives
		\begin{equation}\label{class-liu}
			\mathcal M^{d,1}_{p,q}(\mu)^q
			\lesssim I_\tau(\mu) \sup_x U_{\beta_0}(\mu)(x)^{u-2}\lesssim \|\mu\|C_F^{q-1},
		\end{equation}
		where we choose $\beta_0<s$ sufficiently close to $s$ so that
		\[\tau=2+(q-2)(d-\beta_0)-q/p<s.\]
		The limiting condition $\tau<s$ is exactly $x+(d-2+b)y>b$.

		When $q\le2$, \eqref{class-small-q-mass} which is independent of $\alpha$ gives the desired estimate, noting that $q\leq 2$ implies condition \eqref{eq-160}.
		
	\end{proof}

	\section{Necessity of Theorem \ref{thm-main2}}\label{sec:sharpness}
	In this part, we show that if $(p,q)\neq (1,\infty)$ and none of {\bf Condition (i)-(iv)} in Theorem \ref{thm-main2} holds, then special measures can be constructed such that $\mathcal M_{p,q}^{d,1}(\mu)=\infty$.
	
	\subsection{Three basic examples}\label{amb-sharp-outer}
	
	We introduce three basic examples that will be used repeatedly in proving the necessity part of Theorem \ref{thm-main2}. This allows us to avoid repeating similar constructions and calculations in the subsequent cases.

	\begin{ex}[\bf Cylinder example]\label{ex-cylinder}
		Let $\ell\geq0$ be an integer and let $\alpha\in (0,1)$. In the sequel, we take $1\leq q<\infty$ and write $x=1/p$, $y=1/q$. 
		Let $\nu_\alpha$ be an $\alpha$-Ahlfors regular measure on an $\alpha$-Ahlfors regular set $K\subset [-1/10,1/10]$, and let
		\[\mathbf{C}(r,\phi,z)=(r\cos\phi,r\sin\phi,z),\quad (r,\phi,z)\in \R\times \R\times \R^\ell.\]
		Now we define the measure
		\[\mu_{C,\ell,\alpha}=\mathbf{C}_\#(\mathcal{L}^1|_{[1,2]} \otimes \nu_\alpha \otimes \mathcal{L}^\ell|_{[0,1]^\ell})\]
		Then $\mu_{C,\ell,\alpha}$ is $(1+\alpha+\ell)$-Ahlfors regular in $\R^{\ell+2}$. We claim that
		\begin{equation}\label{eq-181}
			\mathcal{M}_{p,q}^{\ell+2,1}(\mu_{C,\ell,\alpha})=\infty \quad \text{if} \quad x+(\ell+1-\alpha)y\leq 1-\alpha,~y>0.
		\end{equation}
		To see this, for each small scale $\rho\in (0,1)$ we choose a set of bad directions
		\[E_\rho:=\{e=e(\psi,v)\in \mathbb S^{\ell+1}: \dist(\psi, K+\pi/2)\lesssim \rho, |v|\lesssim \rho\},\]
		where \[e(\psi,v)=\frac{(\cos\psi,\sin\psi,v)}{\sqrt{1+|v|^2}}, \quad v\in \R^\ell.\]
		By Ahlfors regularity of $K$, the length $|(K+\pi/2)_\rho|\sim \rho^{1-\alpha}$. Since the Jacobian of $e(\psi,v)$ is $\sim1$, we infer by area formula 
		\begin{equation}\label{eq-182} 
		\mathcal{H}^{\ell+1}(E_\rho)\gtrsim \int_{(K+\pi/2)_\rho}\int_{|v|\le \rho} J_e(\psi,v) \dd v \dd\psi\gtrsim \rho^{\ell+1-\alpha}. 
		\end{equation}
		Moreover, for each $e=e(\psi,v)\in E_\rho$, take $\phi_0\in K$ such that $|\psi-\phi_0-\pi/2|\lesssim\rho$. Since
		\[\pi_e(\mathbf{C}(r,\phi,z))=\frac{r\cos(\phi-\psi)+v\cdot z}{\sqrt{1+|v|^2}},\]
		$\pi_e(\supp \mu_{C,\ell,\alpha})$ is contained in an interval of length $O(\rho)$ whenever
		$\phi\in [\phi_0-\rho,\phi_0+\rho]$. 
		Note that $\nu_\alpha([\phi_0-\rho,\phi_0+\rho])\sim \rho^\alpha$. Therefore, using H\"older's inequality gives
		\begin{equation}\label{eq-184}
			\|\pi_e(\mu_{C,\ell,\alpha})\|_p\ge c_0 \rho^{1/p-1+\alpha}.
		\end{equation}
		Set $\lambda=c_0/2\cdot\rho^{1/p-1+\alpha}$ which is $\geq\lambda_0$ for some $\lambda_0>0$, then \eqref{eq-182} and \eqref{eq-184} implies
		\[|\{e:\|\pi_e\mu_{C,\ell,\alpha}\|_p>\lambda\}|\gtrsim\lambda^{-(\ell+1-\alpha)/(1-\alpha-x)}.\]
		Finally, we obtain
		\[\mathcal{M}_{p,q}^{\ell+2,1}(\mu_{C,\ell,\alpha})^q\gtrsim q\int_{\lambda_0}^\infty \lambda^{q-1-(\ell+1-\alpha)/(1-\alpha-x)} d\lambda,\]
		which diverges if $x+(\ell+1-\alpha)y\leq 1-\alpha$, proving \eqref{eq-181}.
		The same argument also holds when $\ell=0$ with $z$-variable absent.
		
	\end{ex}

	\begin{ex}[\bf Product example]\label{ex-product}
		Let $\alpha\in (0,1)$, $\beta=1-\alpha$ and $m\geq1$. Let $\nu_\alpha$ be an $\alpha$-Ahlfors regular measure on an $\alpha$-Ahlfors regular set $K\subset [-1/10,1/10]$. Define the measure 
		\[\mu_P=\mu_P^{m,\alpha}:=\mathcal L^m|_{[0,1]^m}\otimes\nu_\alpha.\]
		We claim that 
		\begin{itemize}
			\item [(i)] $\mathcal{M}_{p,q}^{m+1,1}(\mu_P)=\infty$ if $\beta x+my\leq \beta$ with $1\leq q<\infty$;
			\item [(ii)] $\mathcal{M}_{p,\infty}^{m+1,1}(\mu_P)=\infty$ if $p>1$.
		\end{itemize}
		
		To prove (i), we first choose a set of bad directions for each scale $\rho\in (0,1]$:
		\[E_{P,\rho}=\Big\{(u,1)/\sqrt{1+|u|^2}\in \mathbb S^{m}: \rho\leq |u|\leq 2\rho \text{ and } u_1\gtrsim \rho\Big\}, \quad u=(u_1,\cdots,u_m).\]
		We readily see that
		$\mathcal{H}^{m}(E_{P,\rho})\gtrsim \rho^m$. 
		Moreover, for each $\theta\in E_{P,\rho}$, $\supp(\pi_\theta(\mu_P))$ is contained in a
		$O(\rho)$-neighborhood of $K$, hence has length $O(\rho^\beta)$. Therefore, applying H\"older's inequality gives 
		\begin{equation}\label{eq-170-1}\|\pi_\theta\mu_P\|_p\gtrsim\rho^{-\beta(1-1/p)}.\end{equation} This also holds for $p=\infty$ since $1\lesssim |\supp(\pi_\theta(\mu_P))|\|\pi_\theta(\mu_P)\|_\infty$.
		Then we infer
		\begin{equation}\label{eq-171-1}\mathcal{M}_{p,q}^{m+1,1}(\mu_P)^q \gtrsim \mathcal{H}^{m}(E_{P,\rho})\rho^{-q\beta(1-1/p)}\gtrsim \rho^{m-\beta q (1-1/p)}.\end{equation}
		By choosing a sequence $\{\rho_j\}$ so that $\{E_{P,\rho_j}\}$ are disjoint and sum the lower bound in \eqref{eq-171-1}, we conclude that
		$\mathcal{M}_{p,q}^{m+1,1}(\mu_P)=\infty$
		whenever $\beta x+my\leq \beta$. This establishes (i).
		
		Property (ii) is trivial. Indeed, the right hand side in \eqref{eq-170-1} tends to $\infty$ as $\rho\to0$ since $1-1/p>0$. This means $\|\pi_\theta(\mu_P)\|_\infty=\infty$, hence (ii) holds.

	\end{ex}

	The third basic example actually holds for general finite positive measures, so instead we state it as a lemma.
	
	\begin{lemma}[\bf Supporting-plane obstruction]\label{lem:supporting}
		Let $1\leq m\leq d-1$ and $(p,q)\in [1,\infty]\times [1,\infty)$. Write $x=1/p$ and $y=1/q$ with the convention $1/\infty=0$. For any finite positive $\mu\in \mathbb{M}(\R^d)$, if $\supp(\mu)\subset \R^m\times \{0\}^{d-m}$, then
		\begin{itemize}
			\item [(i)] $\mathcal{M}_{p,q}^{d,1}(\mu)=\infty$ if $x+my\leq1$ and $1\leq q<\infty$;
			\item [(ii)] $\mathcal{M}_{p,\infty}^{d,1}(\mu)=\infty$ if $p>1$.
		\end{itemize}
	\end{lemma}
	\begin{proof}
		By restricting $\mu$ to a ball, we may assume that $\mu$ has bounded support. For each small scale $\rho$, take a set of bad directions \[E_{\rho}=\left\{e\in\mathbb S^{d-1}: |P_{\R^m}e|\in [\rho,2\rho]\right\}.\]
		Using area formula, we see that $\mathcal{H}^{d-1}(E_\rho)\sim \rho^{m}$ for $0<\rho<1/4$. Now for any $e\in E_{\rho}$ and $x\in \supp(\mu)\subset \R^{m}\times \{0\}^{d-m}$, since
		$\pi_e(x)=x\cdot e=x\cdot P_{\R^{m}}(e)$ 
		and $\supp(\mu)$ is bounded, we infer that the length
		$|\supp(\pi_e(\mu))|\lesssim \rho$. 
		We only need to consider the case when the density of $\pi_e(\mu)$ exists. Using this upper bound and H\"older's inequality, we get
		\begin{equation}\label{eq-176}\|\pi_e(\mu)\|_p\gtrsim \rho^{-1+1/p},\end{equation}
		which then implies
		\[\mathcal{M}^{d,1}_{p,q}(\mu)^q\gtrsim \int_{E_\rho}\|\pi_e(\mu)\|_p^q \dd\mathcal{H}^{d-1}(e)\gtrsim \rho^{m+q(-1+1/p)}, \quad q<\infty.\]
		By choosing a sequence $\{\rho_j\}$ so that $\{E_{\rho_j}\}$ are disjoint and sum the lower bound, we conclude that
		$\mathcal{M}^{d,1}_{p,q}(\mu)=\infty$
		whenever $m+q(-1+1/p)\leq 0$ (with $q<\infty$), i.e., $x+my\leq1$.
		
		Moreover, when $p>1$, \eqref{eq-176} also implies
		$\mathcal{M}^{d,1}_{p,\infty}(\mu)=\infty$,
		excluding all pairs $(p,\infty)$ with $p>1$. This proves Lemma \ref{lem:supporting}.

	\end{proof}

	\subsection{Necessity for case $s\in (1,2]$}
	We show that if $(p,q)\neq (1,\infty)$ and none of conditions \eqref{eq-149} and \eqref{eq-153} hold, then special $s$-Frostman measures can be found such that
	\[\mathcal{M}_{p,q}^{d,1}(\mu)=\infty.\]
	In the sequel, we also write $x=\frac{1}{p}$ and $y=\frac{1}{q}$. 
	Moreover, let $\iota:\R^2\to \R^d$ be the embedding
	\[\iota(x_1,x_2)=(x_1,x_2,0,\cdots,0), \quad (x_1,x_2)\in \R^2.\]

	\begin{ex}\label{ex-8.10}
		
		\textup{(i)} {\bf (Case $s\in (1,2)$).} Take $\ell=0$ and $\alpha=s-1$ in the cylinder example and let $\mu_1=\mu_{C,0,\alpha}$.
		Take $m=1$ and $\alpha=s-1$ in the product example and call the measure $\mu_2$.
		Let $\mu_3$ be the measure given in \cite[Subsection 3.3]{Yi2026}. 
		Define three embedded measures
		\[\widetilde{\mu}_j=\iota_\#\mu_j, \quad j=1,2,3.\]
		Write $c=2-s$. If \eqref{eq-149} fails and $(p,q)\neq (1,\infty)$, the following holds.
		\begin{itemize}
			\item $\mathcal{M}_{p,q}^{d,1}(\widetilde{\mu}_1)\gtrsim \mathcal{M}_{p,q}^{2,1}(\mu_1)=\infty$ if $x+cy\le c$ and $y>0$. Moreover, by Lemma \ref{lem:supporting} with $m=2$, we also have $\mathcal{M}_{p,q}^{d,1}(\widetilde{\mu}_1)=\infty$ if $x+2y\leq1$ except $(x,y)=(1,0)$.
			
			\item $\mathcal{M}_{p,q}^{d,1}(\widetilde{\mu}_2)\gtrsim \mathcal{M}_{p,q}^{2,1}(\mu_2)=\infty$ if $cx+y\leq c$~except $(x,y)=(1,0)$;
			
			\item $\mathcal{M}_{p,q}^{d,1}(\widetilde{\mu}_3)\gtrsim \mathcal{M}_{p,q}^{2,1}(\mu_3)=\infty$ if $x\le c/2$.
		\end{itemize}
		Therefore, combining the three measures above completes the necessity part when $s\in (1,2)$. We only justify the inequality below for
		$\widetilde\mu_1$, the other cases being analogous.
		Write $V=\R^2\times\{0\}^{d-2}$. For almost every
		$e\in\Sph^{d-1}$, set $a=|P_Ve|$ and
		$\theta=P_Ve/|P_Ve|$. Since $\widetilde\mu_1$ is
		supported on $V$, a change of variables gives
		\[
		\|\pi_e\widetilde\mu_1\|_p
		=a^{1/p-1}\|\pi_\theta\mu_1\|_p
		\geq\|\pi_\theta\mu_1\|_p.
		\]
		By rotation invariance, the map $e\mapsto\theta$
		pushes forward the normalized surface measure on
		$\Sph^{d-1}$ to that on $\Sph^1$. Consequently,
		\[
		\mathcal M_{p,q}^{d,1}(\widetilde\mu_1)
		\gtrsim\mathcal M_{p,q}^{2,1}(\mu_1).
		\]

		\textup{(ii)} {\bf (Case $s=2$).} The measure $\widetilde{\mu}_1$ in (i) already rules out the case when $x+2y\leq1$ and $(x,y)\neq (1,0)$. To exclude $p=\infty$ for every $q\in [1,\infty]$, define the measure
		\[\bar{\mu}=F_\#(\mathcal L^2|_{[-1,1]^2}),
		\quad F(u,v)=(u,v,uv,0,\cdots,0).\]
		The map $F$ is bi-Lipschitz on $[-1,1]^2$, so $\bar{\mu}$ is
		$2$-Ahlfors regular. Choose the direction set
		\[\Omega=\{e=(e_1,\cdots,e_d)\in\mathbb S^{d-1}: |e_1|, |e_2|<e_3/4 \text{ and } e_3>0\}.\]
		For each $e\in\Omega$, $\pi_e(F(u,v))=e_1u+e_2v+e_3uv$. 
		We aim to identify the density of $\pi_e(\bar{\mu})$. By definition, for any nongenative Borel function $f$,
		\[\int f(t)\dd\pi_e(\bar{\mu})(t)=\int_{-1}^1\int_{-1}^1f(e_1u+e_2v+e_3uv)\dd u\dd v.\]
		Using change of variables $(u,v)=(u, (t-e_1u)/(e_2+e_3u))$, we get
		\[\int f(t)\dd\pi_e(\bar{\mu})(t)=\int_{-1}^1f(t)\left(\int_{\{|t-e_1 u|\leq |e_2+e_3u|\}}\frac{\dd u}{|e_2+e_3u|}\right)\dd t\]
		Since $e_3>0$, we let $a=e_1/e_3$ and $b=e_2/e_3$. Then
		\[\begin{split}\pi_e(\bar{\mu})(t)&=\frac{1}{e_3}\int_{\{|t/e_3-au|\leq|b+u|\}}\frac{\dd u}{|b+u|}\geq \frac{1}{e_3}\int_{\{2|t/e_3+ab|\leq|b+u|\leq 1/2\}}\frac{\dd u}{|b+u|}\\
			&=\frac{2}{e_3}\int_{2|t/e_3+ab|}^{1/2}\frac{\dd u}{u}=\frac{2}{e_3} \log\frac{1}{4|t/e_3+ab|}
		\end{split}.\]
		Hence $\|\pi_e(\bar{\mu})\|_\infty=\infty$ for every $e\in \Omega$. Since $\mathcal{H}^{d-1}(\Omega)>0$, we conclude
		\[\mathcal M_{\infty,q}^{d,1}(\bar{\mu})=\infty, \quad 1\le q\le\infty.\]
		
	\end{ex}

	\subsection{Necessity for case $s\in (2,d-1]$}
	
	In this part, we prove that if $(p,q)\neq (1,\infty)$ and one of the inequalities in {\bf Condition (iii)} in Theorem \ref{thm-main2} fails, we can find special $s$-Frostman measures such that $\mathcal M_{p,q}^{d,1}(\mu)=\infty$.

	\subsection*{Non-integer case}\label{amb-sharp-single-section}
	We consider $s\in (2,d-1)$ such that
	\[s=k+\alpha, \quad \text{where} \quad k\ge2, ~0<\alpha<1\]
	We also write $\beta=1-\alpha$. Let $\iota:\R^{k+1}\to\R^d$ be the standard embedding
	\[\iota(z)=(z,0,\cdots,0), \quad z\in \R^{k+1}.\]
	Take $\ell=k-1$ and $\alpha=s-k$ in Example \ref{ex-cylinder}, then write
	$\widetilde{\nu}_1=\iota_\#(\mu_{C,k-1,\alpha})$.
	Take $m=k$ and $\alpha=s-k$ in Example \ref{ex-product}, then write
	$\widetilde{\nu}_2=\iota_\#(\mu_P^{k,\alpha})$.
	We have
	\begin{itemize}
		\item $\mathcal{M}_{p,q}^{d,1}(\widetilde{\nu}_1)=\infty$ if $x+(k-\alpha)y\leq \beta$ and $y>0$;
		
		\item $\mathcal{M}_{p,q}^{d,1}(\widetilde{\nu}_2)=\infty$ if $\beta x+ky\leq \beta$ except $(p,q)=(1,\infty)$.
	\end{itemize}
	Moreover, applying Lemma \ref{lem:supporting} with $m=k+1$ rules out $x+(k+1)y\leq1$ except $(p,q)=(1,\infty)$. In conclusion, the necessity for the non-integer case is done.

	\subsection*{Integer case}
	Let $s=j\in [3,d-1]$ be an integer. By Lemma \ref{lem:supporting} with $m=j$, we can rule out the inequality
	$x+jy\leq1$,
	except $(p,q)=(1,\infty)$. This proves the necessity for integer case.

	\subsection{Necessity for case $s\in (d-1,d)$}
	Recall $b=d-s$. We aim to rule out the inequality
	\[bx+(d-1)y\leq b\quad \text{or} \quad x+(d-2+b)y\leq b\]
	with additional requirement $(p,q)\neq(1,\infty)$. This is straightforward by our auxiliary examples. Indeed, take $\ell=d-2$ in Example \ref{ex-cylinder}, we rule out
	\[x+(d-2+b)y\leq b, ~~y>0.\]
	Take $m=d-1$ in Example \ref{ex-product}, we then rule out
	\[bx+(d-1)y\leq b, \quad (p,q)\neq(1,\infty).\]
	Since $bx+(d-1)y\leq b$ whenever $y=0$,
	all the required cases are covered. Therefore, we have finished the proof for the necessity part of Theorem \ref{thm-main2}.

	\appendix
	\section{Approximate incidence estimates}\label{appendix1}
	
	This part is the incidence application of Theorem \ref{ambinc-theorem}. The incidence estimates given here belong to $\delta$-discretised or approximate point-hyperplane incidences. 
	
	\begin{definition}
		Let $\delta\in(0,1)$, $d\geq2$ and $s\in (0,d)$. Let ${P}\subset [-1,1]^d$ be a finite set of points and let $\mathbb{H}\subset \mathcal{A}(d,d-1)$ be a finite set of hyperplanes. The incidences  between ${P}$ and $\mathbb{H}$ are
		\[\mathcal{I}_\delta(P,\mathbb H)=\{(z,H)\in P\times\mathbb H:z\in T_\delta(H)\}.\]
	\end{definition}
	
	Without any further conditions, the incidence above could be rather irregular, hence we introduce	
	the following two spacing conditions.
	
	\begin{definition}\label{def:spacingcondition}
		Let $(X,d)$ be a metric space. Let $\delta\in (0,1]$ and $s\geq 0$. We say a bounded subset $P\subset X$ is a $(\delta,s,C)$-set if
		\begin{equation}\label{eq:spacing-condition}
			|P\cap B(x,r)|_\delta\leq Cr^s |P|_\delta, \qquad x \in X, \, \delta \leq r \leq 1. 
		\end{equation}
		We say a bounded subset $P\subset X$ is a Katz-Tao $(\delta,s,C)$-set if
		\begin{equation}\label{eq:KT-condition}
			|P\cap B(x,r)|_\delta\leq C\left(\tfrac{r}{\delta}\right)^s, \qquad x \in X, \, \delta \leq r \leq 1. 
		\end{equation}
		Here $B(x,r)$ refers to a ball in $(X,d)$. We omit the constant $C > 0$ when it is irrelevant. 
	\end{definition}

	Now we state the incidence estimates.	
	
	\begin{thm}\label{thm-appendix}
		Let $k\geq1$, $d\geq k+1$ be integers and let $\delta\in (0,1/2)$. Let 
		\[s=k-1+\alpha, \quad 0<\alpha<1/k, \quad r=1+1/\alpha.\]
		Let $\mathbb{H}\subset\mathcal{A}(d,d-1)$ and $P\subset [-1,1]^d$ be finite $\delta$-separated subsets. Then for any $\epsilon\in (0,1)$:
		\begin{itemize}
			\item [(i)] If $P$ is a $(\delta,s,A)$-set, we have
			\begin{equation}\label{eq-ktestimate}
				\#\mathcal{I}_\delta(P,\mathbb H)\lesssim_{d,k,\alpha,\epsilon} A^{1-1/r}\#P(\#\mathbb{H})^{1-1/r}\delta^{(k+1-d)/r-\epsilon}.
			\end{equation}
			\item [(ii)] If $P$ is a $(\delta,s,A)$-KT set, we have
			\begin{equation}\label{eq-Frostmanestimate}
				\#\mathcal{I}_\delta(P,\mathbb H)\lesssim_{d,k,\alpha,\epsilon} A^{1-1/r}(\#P)^{1/r}(\#\mathbb{H})^{1-1/r}\delta^{(k+1-d-s(r-1))/r-\epsilon}.
			\end{equation}
		\end{itemize}
	\end{thm}
	
	\begin{proof}
		We may assume that both $P$ and $\mathbb H$ are nonempty. Let 
		\[N=\sup_{x\in\R^d, \rho\in [\delta,1]}\rho^{-s}\#(P\cap B(x,\rho)).\]
		To prove \eqref{eq-Frostmanestimate} and \eqref{eq-ktestimate}, it suffices to prove
		\begin{equation}\label{eq-maines1}
			\#\mathcal{I}_\delta(P,\mathbb H)\lesssim_{d,k,\alpha,\epsilon} N^{1-1/r}(\#P)^{1/r}(\#\mathbb{H})^{1-1/r}\delta^{(k+1-d)/r-\epsilon}.
		\end{equation}
		Take a nonnegative radial $\varphi\in C_c^\infty(\R^d)$ such that $\|\varphi\|_{L^1}=1$ and $\supp(\varphi)$ is contained in $B(0,1/10)$. Define a measure
		\[\eta=\sum_{z\in P} \varphi_\delta(\cdot-z)dx, \quad \varphi_\delta(y)=\delta^{-d}\varphi(y/\delta).\]
		Then it can be verified that $\eta$ is an $s$-Frostman measure with Frostman constant $O(N)$ and $\|\eta\|=\#P$. Moreover, for any $H\in\mathbb H$, write
		$m_H:=\#(P\cap T_\delta(H))$. 
		Fix $H=H(e,t)\in\mathbb H$ and $x\in T_\delta(H)$.
		Without loss of generality, assume that
		$x\cdot e-t\geq0$. Since $\varphi$ is radial and
		supported in $B(0,1/10)$, we have
		\[\int_{T_\delta(H)}\varphi_\delta(z-x)dz=\int_{\{z: x+z\in T_\delta(H)\}}\varphi_\delta(z)dz\geq \int_{\{z\cdot e\leq 0\}}\varphi_\delta(z)dz=1/2.\]
		Consequently, 
		$\eta(T_\delta(H))\geq m_H/2$. 
		For $b>0$, let $\mathbb{H}_b=\{H\in\mathbb H:m_H>b\}$, then applying Theorem \ref{ambinc-theorem} (after a fixed rescaling) gives
		\begin{equation}\label{eq-210}
			\#\mathbb{H}_b\leq \#\{H\in\mathbb H:\eta(T_\delta(H))>b/2\}\lesssim_{\epsilon} N^{r-1}\#P\delta^{k+1-d-\epsilon}b^{-r}=:\lambda b^{-r}.
		\end{equation}
		Using \eqref{eq-210} and $\#\mathbb{H}_b\leq\#\mathbb H$, we infer
		\[\begin{split}
			\#\mathcal{I}_\delta(P,\mathbb H)&=\sum_{H\in\mathbb H}m_H=\int_0^\infty \#\mathbb H_b \dd b\lesssim \int_0^\infty \min\{\#\mathbb H, \lambda b^{-r}\}\dd b\\
			&=\frac{r}{r-1} \#\mathbb H^{1-1/r}\lambda^{1/r}.
		\end{split}\]
		After substituting $\lambda=N^{r-1}\#P\delta^{k+1-d-\epsilon}$ into above estimate, we conclude \eqref{eq-maines1}.
		
		Finally, when $P$ is a $(\delta,s,A)$-set, $N\lesssim A\#P$; when $P$ is a $(\delta,s,A)$-KT set, $N\lesssim A\delta^{-s}$. Using these upper bounds in \eqref{eq-maines1}, we get the desired estimates \eqref{eq-ktestimate}, \eqref{eq-Frostmanestimate} and complete the proof.

	\end{proof}

	\begin{remark}
		We compare Theorem \ref{thm-appendix} with \cite[Theorem 1.12]{DOV}. First, Theorem \ref{thm-appendix} does not cover the case when the number $s$ is integer or the case when $s\in (d-1,d)$, while \cite[Theorem 1.12]{DOV} with $n=d-1$ does not cover the case when $s\in (0,1)$. Second, in the overlapping ranges, the two estimates have different exponents, and neither uniformly dominates the other. Moreover, incidence estimates under non-concentration conditions on both the point and hyperplane families can be found in \cite{PST2025}. 
	\end{remark}

	\enlargethispage{3\baselineskip}
	\bibliographystyle{plain}
	\bibliography{references}
	
\end{document}